\documentclass[11pt,a4paper]{article}
\usepackage[T1]{fontenc}
\usepackage[utf8]{inputenc}
\usepackage{lmodern}
\usepackage[margin=28mm]{geometry}
\usepackage{amsmath,amssymb,amsthm,mathtools,microtype}
\usepackage{esint}
\usepackage[colorlinks,linkcolor=blue,citecolor=blue,urlcolor=blue]{hyperref}

\hypersetup{pdftitle={Moduli of Continuity for the Linearized
Complex Monge--Amp\`ere Equation on Compact K\"ahler Manifolds},pdfauthor={Junhao Tian, Kai Zheng},pdfdisplaydoctitle=true,bookmarksnumbered=true,bookmarksdepth=2}
\allowdisplaybreaks[3]
\numberwithin{equation}{section}
\newtheorem{theorem}{Theorem}[section]
\newtheorem{claim}[theorem]{Claim}
\newtheorem{proposition}[theorem]{Proposition}
\newtheorem{lemma}[theorem]{Lemma}
\newtheorem{corollary}[theorem]{Corollary}

\theoremstyle{definition}
\newtheorem{definition}[theorem]{Definition}
\newtheorem{remark}[theorem]{Remark}

\DeclareMathOperator{\Ric}{Ric}

\DeclareMathOperator{\tr}{tr}
\DeclareMathOperator{\osc}{osc}

\DeclareMathOperator{\Aut}{Aut}
\newcommand{\ddc}{dd^c}
\newcommand{\omref}{{\omega_0}}
\newcommand{\R}{\mathbb R}
\newcommand{\C}{\mathbb C}
\title{Moduli of Continuity for the Linearized
Complex Monge--Amp\`ere Equation
on Compact K\"ahler Manifolds}
\author{Junhao Tian \and Kai Zheng}
\date{}
\begin{document}
\maketitle

\begin{abstract}
We establish uniform estimates for the modulus of continuity of weak
solutions $u$ of the linearized complex Monge--Amp\`ere equation on compact
K\"ahler manifolds under two-sided bounds on the volume ratio. We characterize boundedness, continuity and H\"older continuity of \(u\) in terms of the size and decay of the approximation quantity
\[
E_f(t)=\|u-(I-tL_\omega)^{-1}u\|_\infty,
\]
where \(L_\omega\) is the linearization of the volume ratio.
\end{abstract}
\section{Introduction}\label{sec:introduction}

Let \((M,\omref)\) be a compact connected K\"ahler manifold of complex
dimension \(n\). We study the boundedness, continuity and H\"older
continuity of weak solutions of the linearized complex Monge--Amp\`ere
equation (LCMA). Our estimates are uniform under two-sided bounds on
the volume ratio. For a smooth K\"ahler potential \(\varphi\), we write the K\"ahler metric and the volume ratio
\begin{subequations}
\begin{align}
 \omega=\omega_\varphi=\omega_0+\ddc\varphi>0,\qquad
 \rho=\frac{\omega^n}{\omega_0^n}.\label{eq:metric-density}
\end{align}
We normalize the background volume and write
\begin{align}
 V=\int_M\omega_0^n=1,\qquad
 d\nu=\frac{\omega_0^n}{V},\qquad
 \nu(v)=\int_M v\,d\nu.\label{eq:background-measure}
\end{align}
Our conventions for the differential operators are
\begin{align} 
d^c=\frac{\sqrt{-1}}2(\bar\partial-\partial),\quad
 \ddc=\sqrt{-1}\partial\bar\partial,\quad
 \Delta_\varphi u=\tr_\omega\ddc u,\quad
 \Delta_{\rm Riem,\omega}u=2\Delta_\varphi u.\label{eq:laplacians}
\end{align}
\end{subequations}
We use the \(L^p(\nu)\) norms \(\|\cdot\|_p\) and the distance $d_{\omega_0}$ of
\(\omega_0\). For a continuous function \(u\), we write the modulus of continuity of \(u\) with respect to the background metric \(\omega_0\) as
\[
 \Omega_u(r)=\sup_{d_{\omega_0}(x,y)\le r}|u(x)-u(y)|.
\]
We write \(C^\beta\) for the H\"older space of exponent \(0<\beta<1\)
and use the Lipschitz norm at \(\beta=1\).

\begin{definition}\label{fLCMA}
Let \(f\in L^1(M,\omega^n)\) be real with \(\int_M f\,\omega^n=0\).
We consider a normalized weak solution \(u\in W^{1,2}(M,\R)\) of the
linearized complex Monge--Amp\`ere equation
\[
 \Delta_\varphi u=f,\qquad \nu(u)=0 .
\]
\end{definition}

\begin{definition}\label{auxiliary function}
The linearization of the volume ratio $\rho$ at \(\varphi\) is
\begin{subequations}
\begin{equation}\label{eq:linearized-operator}
 L_\omega=\rho\Delta_\varphi .
\end{equation}
With \(H=-\rho f\), the LCMA equation in Definition~\ref{fLCMA} becomes
\begin{equation}\label{eq:linearized-equation}
 -L_\omega u=H,\qquad \nu(H)=\nu(u)=0 .
\end{equation}
\end{subequations}
In particular, \(H\in W^{-1,2}(M)\) since \(u\in W^{1,2}(M)\).
\end{definition}

\begin{definition}\label{def:resolvent-error}
For \(t>0\), we define
\[
 \mathcal R_t=(I-tL_\omega)^{-1},\qquad v_t=\mathcal R_tu .
\]
For \(0<t\le1\), according to the Lax--Milgram theorem, there exists a unique weak solution
\(z_t\in W^{1,2}(M)\) of \((t^{-1}-L_\omega)z_t=H\).
By \eqref{eq:linearized-equation},
\[
 z_t=u-v_t,\qquad E_f(t)=\|z_t\|_\infty
                      =\|u-\mathcal R_tu\|_\infty\in[0,\infty].
\]
\end{definition}

\subsection*{Uniform estimates for the LCMA equation}
The size of \(E_f(1)\) controls boundedness, and the decay of \(E_f(t)\)
as \(t\downarrow0\) determines continuity. For continuous \(u\), we
compare \(E_f(t)\) with \(\Omega_u\) at two scales in the background metric.

\begin{theorem}\label{thm:linear}\label{prop:continuity-criterion}
Let \(f,u\) be as in Definition~\ref{fLCMA} and suppose that
\begin{equation}\label{eq:window}
 0<\lambda\le\rho\le\Lambda .
\end{equation}
There exist \(\alpha,\eta\in(0,1)\) and \(C>0\), depending only on
the fixed data \((M,\omega_0)\), \(\lambda\) and \(\Lambda\), such that
the following estimates hold for \(0<t\le1\).

\noindent\textup{\textbf{Approximation estimates.}}
With the notation of Definition~\ref{def:resolvent-error},
\begin{subequations}
\begin{align}
 \|\mathcal R_tu\|_{C^\alpha(\omega_0)}
 &\le Ct^{-1}E_f(t) &&\text{if }E_f(t)<\infty,
 \label{eq:aux-holder}\\
 \|\mathcal R_t v-v\|_\infty
 &\le C\Omega_v(t^{\eta/2}) &&\text{for every }v\in C^0(M).
 \label{eq:aux-approximation}
\end{align}
\end{subequations}

\noindent\textup{\textbf{Estimates for the solution.}}
\begin{itemize}
\begin{subequations}
\item \textup{\(L^\infty\) estimate.}
\begin{equation}\label{eq:main-sup}
 C^{-1}E_f(1)\le\|u\|_\infty\le CE_f(1).
\end{equation}
\item \textup{Continuity.} \(u\) is continuous if and only if
\(E_f(t)\to0\) as \(t\downarrow0\). In this case,
\begin{equation}\label{eq:main-modulus}
 C^{-1}\Omega_u(t^{1/\alpha})\le E_f(t)
 \le C\Omega_u(t^{\eta/2}).
\end{equation}
\item \textup{H\"older estimate.} For \(0<\sigma\le1\) and \(A\ge0\),
\begin{equation}\label{eq:main-power}
 E_f(t)\le At^\sigma\quad(0<t\le1)
 \quad\Longrightarrow\quad
 \|u\|_{C^{\alpha\sigma}(\omega_0)}\le CA .
\end{equation}
In particular,
\begin{equation}\label{eq:main-holder-equiv}
 u\text{ is H\"older continuous}
 \quad\Longleftrightarrow\quad
 E_f(t)=O(t^\sigma)\text{ as }t\downarrow0\text{ for some }\sigma>0.
\end{equation}
\end{subequations}
\end{itemize}
\end{theorem}

\begin{corollary}[Pointwise bounds]\label{cor:pointwise-data}\label{item:pointwise}
Let \(\omega,f,u,\alpha,\eta\) be as in Theorem~\ref{thm:linear}.
For every \(K\ge0\),
\begin{subequations}
\begin{align}
 |f|\le K\quad\text{a.e.}
 &\quad\Longrightarrow\quad
 \|u\|_{C^\alpha(\omref)}\le CK,\label{eq:main-volume}\\
 |f|\le K\tr_{\omega}\omref\quad\text{a.e.}
 &\quad\Longrightarrow\quad
 \|u\|_{C^{\alpha\eta}(\omref)}\le CK.\label{eq:main-trace}
\end{align}
\end{subequations}
The corresponding bounds on \(E_f(t)\) are \(CKt\) and \(CKt^\eta\), respectively.
\end{corollary}


\subsection*{Sufficient conditions for regularity}\label{sec:intro-auxiliary}
The LCMA equation has the equivalent form
\[f\,\omega^n=n\,\ddc u\wedge\omega^{n-1}.\]
\begin{definition}\label{defn:source-bound}
For \(a,K\ge0\) and a measurable function \(g\), we consider the bound
\begin{equation}\label{eq:source-bound}
 |f|\le a+K\tr_\omega\omega_0+|g|\qquad\text{a.e. on }M.
\end{equation}
\end{definition}

We denote by
\(\operatorname{PSH}(M,\omega_0)\) the space of \(\omega_0\)-plurisubharmonic
functions and set \(\omega_\psi=\omega_0+i\partial\bar\partial\psi\).
We combine Theorem~\ref{thm:linear} with the trace estimate
\eqref{1.4bAZ} to treat the case in which a mixed Monge--Amp\`ere
measure dominates \(|g|\,\omega^n\).

\begin{theorem}\label{thm:capacity-data}
Let \(\omega,f,u,\alpha,\eta\) be as in Theorem~\ref{thm:linear}.
Suppose that \eqref{eq:source-bound} holds and that, for some \(B\ge0\)
and a bounded \(\psi\in\operatorname{PSH}(M,\omega_0)\), we have
\[
 |g|\,\omega^n\le nB\,\omega_\psi\wedge\omega^{n-1}
 =B\bigl(\tr_\omega\omega_0+\Delta_\varphi\psi\bigr)\,\omega^n
\]
as measures on \(M\).
Then we have the following estimates.
\begin{itemize}
\begin{subequations}
\item \textup{\(L^\infty\) estimate.}
\begin{equation}\label{eq:capacity-sup}
 \|u\|_\infty\le C\big[a+K+B(1+\osc_M\psi)\big].
\end{equation}
\item \textup{Continuity.} If \(\psi\) is continuous, then \(u\) is continuous
and, for \(0<t,d\le1\),
\begin{align}
 E_f(t)&\le C\left[at+(K+B)t^\eta
             +B\,\Omega_\psi(t^{\eta/2})\right],\label{eq:aux-error}\\
 \Omega_u(d)&\le C\left[a d^\alpha+(K+B)d^{\alpha\eta}
             +B\,\Omega_\psi(d^{\alpha\eta/2})\right],\label{eq:capacity-modulus}
\end{align}
\end{subequations}
\item \textup{H\"older estimate.} If \(\psi\in C^\gamma(M)\) with \(0<\gamma\le1\),
then \(u\in C^{\alpha\eta\gamma/2}(M)\).
\end{itemize}
\end{theorem}

Parts~\textup{(\ref{cor:aux-potential})} and~\textup{(\ref{cor:kol-condition-a})}
of Corollary~\ref{cor:source-data} follow from Theorem~\ref{thm:capacity-data}.
For part~\textup{(\ref{cor:lp-data})}, we use \eqref{eq:aux-reduction}
from its proof to derive the truncation estimate in
Claim~\ref{cl:integrable-error}, then apply \eqref{eq:main-power}.
For part~\textup{(\ref{prop:log-data})}, we apply Theorem~\ref{thm:linear}
after estimating \(E_f(t)\) via the heat kernel of \(L_\omega\).
For \(n\ge2\), the key estimate is \eqref{eq:integrated-heat}
in Lemma~\ref{lem:integrated-heat}.

\pagebreak[3]
\begin{corollary}\label{cor:source-data}
Let \(\omega,f,u,\alpha,\eta\) be as in Theorem~\ref{thm:linear}.
\renewcommand{\theenumi}{\roman{enumi}}
\renewcommand{\labelenumi}{\textup{(\theenumi)}}
\begin{enumerate}
\setlength{\itemsep}{0.25em}
\item\label{cor:aux-potential}\textup{\textbf{Auxiliary Monge--Amp\`ere potential.}}
Assume \eqref{eq:source-bound}. The conclusions of
Theorem~\ref{thm:capacity-data} hold if, for some \(B\ge0\) and a
bounded \(\psi\in\operatorname{PSH}(M,\omega_0)\),
\begin{equation}\label{eq:aux-domination}
 |g|^n\,d\nu\le B^n\omega_\psi^n .
\end{equation}

\item\label{cor:kol-condition-a}\textup{\textbf{Ko{\l}odziej's Condition~(A).}}
Suppose that \eqref{eq:source-bound} holds with \(a=0\), that
\(0<\|g\|_n<\infty\) and that \(F=|g|^n/\|g\|_n^n\) satisfies
Condition~(A) of Definition~\ref{Condition A}. Then \(u\) is continuous and
\[
 \|u\|_\infty\le C(K+\|g\|_n),
\]
where \(C\) depends only on the fixed data and the data in
Condition~(A).
We use Condition~(A) only to obtain a continuous solution of
\(\omega_\psi^n=F\,d\nu\) with uniformly bounded oscillation.
The oscillation bound alone yields the \(L^\infty\) estimate
(see Remark~\ref{rem:condition-a-alternatives}).
\item\label{cor:lp-data}\textup{\textbf{\(L^p\) bounds.}}
For \(n<p<\infty\), we set
\[
 \alpha_p=\frac{\alpha}{2}\left(1-\frac np\right),\qquad
 \beta_p=\min\{\alpha_p,\alpha\eta\}.
\]
 \begin{itemize}
 \begin{subequations}
      \item If \(f\in L^p(\nu)\), then
\begin{equation}\label{eq:lp-volume}
 \|u\|_{C^{\alpha_p}(\omega_0)}\le C_p\|f\|_p .
\end{equation}
      \item If \eqref{eq:source-bound} holds with \(a=0\)
and \(g\in L^p(\nu)\), then
\begin{equation}\label{eq:lp-mixed}
 \|u\|_{C^{\beta_p}(\omega_0)}\le C_p(K+\|g\|_p).
\end{equation}
\end{subequations}
    \end{itemize}
Here \(C_p\) depends only on the fixed data and \(p\).
By Step~3 of Section~\ref{sec:lp-proof}, \eqref{eq:lp-volume} holds
with any \(0<\gamma<\alpha(1-n/p)\) in place of \(\alpha_p\)
and with constant \(C_{p,\gamma}\).

\item\label{prop:log-data}\textup{\textbf{Logarithmic integrability.}}
For \(n\ge2\), let \(m>n-1\) and set \(\delta=(m-n+1)/n\).
For \(n=1\), let \(m>1\) and set \(\delta=m-1\).
\begin{subequations}
If
\begin{equation}\label{eq:log-data}
 \int_M |f|^n\log^m(e+|f|)\,d\nu\le K ,
\end{equation}
then \(u\) is continuous and satisfies
\begin{equation}\label{eq:log-modulus}
 \|u\|_\infty+\sup_{0<d\le1}
 \big(\log(e/d)\big)^\delta\Omega_u(d)\le C .
\end{equation}
Here \(C\) depends only on the fixed data, \(K\) and \(m\).
For \(n\ge2\), both the threshold and the exponent are sharp
even on a flat complex torus (Proposition~\ref{prop:log-sharpness}).
For \(n=1\), the endpoint \(m=1\) still implies continuity
(Remark~\ref{rem:log-one-endpoint}).
\end{subequations}
\end{enumerate}
\end{corollary}

For the real linearized Monge--Amp\`ere equation, Caffarelli and
Guti\'errez \cite[Theorem~5]{CG} proved the interior Harnack inequality
on sections of convex functions. Le \cite[Theorem~2.1]{MR3660234}
established a boundary Harnack inequality. For inhomogeneous equations,
Le and Savin \cite{LeSavin2013} obtained boundary gradient estimates, and Le and
Nguyen \cite{LeNguyen2017} proved global $W^{1,p}$ estimates.

For LCMA on compact K\"ahler manifolds, Xu
\cite[Corollary~1.8]{Xu} established a H\"older estimate for
$
 \Delta_\varphi u=n-\tr_\omega\omega_0
$
when \(\|\rho-1\|_\infty\) is sufficiently small.
Chen, Cheng and Xu
\cite[Corollary~8.3(i), (8.6)]{ChenChengXu} proved estimates of the form
\eqref{eq:lp-volume} and \eqref{eq:lp-mixed} for smooth data.
But our Corollary~\ref{cor:source-data}\textup{(\ref{cor:lp-data})} further gives
explicit exponents in terms of \(p,n,\alpha\) and \(\eta\) for weak
solutions. Both proofs use the auxiliary metrics of Section~\ref{sec:layer}
and an oscillation argument. We construct the distance barrier using
weighted Bergman densities and H\"ormander's \(L^2\) estimate, then
compare balls at different scales by applying the Li--Yau inequality
to heat averages of the truncated barriers.

\subsection*{Strategy of the proof of Theorem~\ref{thm:linear}}
We prove Theorem~\ref{thm:linear} and Corollary~\ref{cor:pointwise-data}
in Section~\ref{sec:criterion}. 
By Definition~\ref{def:resolvent-error} and \eqref{eq:linearized-equation},
\[
 u=v_t+z_t,\qquad v_t=\mathcal R_tu,\qquad
 -L_\omega v_t=t^{-1}z_t,\qquad \|z_t\|_\infty=E_f(t).
\]
Thus, whenever \(E_f(t)<\infty\), the equation for \(v_t\) has a
bounded right-hand side even if \(f\) is unbounded. We first control
the oscillation of \(v_t\) in terms of \(E_f(t)\). We then estimate
the approximation term \(E_f(t)\) in terms of the modulus of \(u\).
We describe the argument for \(n\ge2\), when \eqref{eq:window} alone
does not give uniform ellipticity. In dimension one,
\(L_\omega=\Delta_{\omega_0}\).

\medskip
\noindent\textbf{H\"older estimate for \(v_t\) in \eqref{eq:aux-holder}.}
To prove \eqref{eq:aux-holder}, we fix \(t\) and vary a separate
geometric scale \(r\). In Section~\ref{sec:layer} we solve \eqref{eq:implicit}
for \(\psi_r\) and obtain the auxiliary K\"ahler metric
\(B_r=\omega_0+\ddc\psi_r\). Lemma~\ref{lem:inverse} gives the Lipschitz
estimate \eqref{eq:inverse} comparing the inverse operators \(\mathcal G_{B_r}=(-L_{B_r})^{-1}\)
and \(\mathcal G_\omega=(-L_\omega)^{-1}\) on \(L^2_0(\nu)\).
The rescaled metric \(\widehat B_r=B_r/r\) has a uniform lower Ricci curvature bound.
We write \(d_r\) for its distance, \(D_r(q,R)\) for its balls and
\(V_r(q)=\nu(D_r(q,1))\) for the volume of its unit ball.
We collect the geometric estimates in
Sections~\ref{Improved bounds for the auxiliary metric by finite averaging}
and~\ref{Geometric estimates}.

In Section~\ref{sec:hol} we construct a smooth distance barrier on
a fixed background ball about each \(q\in M\), satisfying
\[
 G_{r,q}\ge d_r(q,\cdot),\qquad G_{r,q}(q)\le C_0,\qquad
 \ddc G_{r,q}\le \frac{C_0}{r}\omega .
\]
The key estimate is the lower bound in Lemma~\ref{lemstep5pole} for
the weighted \(b\)-Bergman density of Definition~\ref{weighted Bergman},
\begin{align}\label{introduction Bergman lower}
V_r(q)w_{0,b}(q)\ge c
\end{align}
for a suitable \(b=b(r)\in(0,1/2]\), uniformly in \(q\) and \(r\).

To prove \eqref{introduction Bergman lower}, we rescale the metric by
\(g_j=2^j\widehat B_r\). The second variation of the extremal problem
\eqref{eq:hol-infimum} and H\"ormander's \(L^2\) estimate for singular weights provide a
weighted Poincar\'e inequality. The resulting concentration of the
\(g_j\)-distance and a comparison of the minimizers at successive
scales yield the iteration
\eqref{eq:hol-contraction}. Starting with the Ohsawa--Takegoshi
extension estimate at a fine scale, we iterate back to \(j=0\).

The barrier \(G_{r,q}\) has two roles in the proof of Theorem~\ref{thm:linear}.
First, in Section~\ref{sec:heat-comparison} we use it to compare the volumes
of unit balls at different scales. We truncate \(G_{r,q}\) as in
Definition~\ref{defn:truncated barrier}. Claim~\ref{eq:heat-drift}
bounds how much heat averaging can increase the truncated barrier.
Combining this bound with the Li--Yau parabolic
Harnack inequality \cite[Theorem~2.3]{LiYau1986}, we prove the rough ball
comparison of Claim~\ref{eq:heat-adjacent-balls},
\[
 D_a(q,R)\subset D_r(q,K(R))
 \qquad (0<r\le\delta_R,\quad 0<a\le\min\{1,2r\}).
\]
Applying this inclusion with \(R=1\) and using the volume growth
bound in Claim~\ref{eq:growth}, we obtain the volume comparison
\eqref{eq:comparevol} by dyadic iteration.

Second, in Section~\ref{sec:entropy}, the barrier localizes a
truncation of a supersolution. In Section~\ref{sec:spectral-components}
we use the spectrum of \(-\Delta_{\widehat B_r}\) to split a test
function \(z\) into its low and high spectral components, defined
in \eqref{eq:spectral-low} and \eqref{eq:spectral-high}, respectively.
For \(z\) with sufficiently small support, the local spectral bound
\eqref{eq:local-spectral-bound} yields \eqref{eq:spectral-low-bound}.
The inverse comparison \eqref{eq:inverse} gives the energy estimate
\eqref{eq:spectral-high-bound} for the high spectral component.
Together with the volume comparison \eqref{eq:comparevol}, these
estimates yield the relative Faber--Krahn inequality \eqref{eq:fk}.
A logarithmic energy estimate then leads to the oscillation decay
\eqref{eq:osc}.

The outer radius \(K(R)\) in the rough ball comparison
depends on \(R\). To iterate \eqref{eq:osc}, we need a uniform outer radius.
In Section~\ref{sec:scale-comparison} we prove the uniform ball
comparison of Lemma~\ref{lem:nesting},
\[
 D_s(x,R)\subset D_t(x,2R_0)
 \qquad (0<t\le t_R,\quad 0<s\le a_Rt).
\]
Here \(R_0\) is independent of \(R\), while \(t_R\) and \(a_R\)
may depend on \(R\). We fix the normalized truncated barriers
\(u_x,u_y\) at scale \(t\) and compose heat averages
at dyadic scales \(r_j=2^js\le t\). As in
Definition~\ref{eq:heat-average-sum}, let \(E_j\) be the sum of
the heat averages of \((1-u_x)^2\) at \(x\) and \((1-u_y)^2\) at \(y\).
If \(d_s(x,y)<R\) but \(d_t(x,y)\ge 2R_0\), the Li--Yau
inequality yields the increment estimate \eqref{eq:heat-increment}
\[
 E_{j+1}-E_j\ge c_R-\frac{4C_1r_j}{At}.
\]
Since \(\sum_{j=1}^N r_j\le2t\) whenever \(2^Ns\le t\), summing
this estimate contradicts \(0\le E_j\le2\) for sufficiently small \(s/t\).

In Section~\ref{sec:criterion} we use the uniform ball comparison
to iterate \eqref{eq:osc} for \(v_t\). Using the metric estimates \eqref{sec3.3balls}
and the global Poincar\'e inequality \eqref{eq:global-poincare},
we prove \eqref{eq:aux-holder}.

\medskip
\noindent\textbf{Approximation of continuous functions in \eqref{eq:aux-approximation}.}
With the lower bound of the Laplacian estimate \(B_t\ge ct^{1-\eta}\omega_0\) in \eqref{eq:metric},
we apply the maximum principle to the barrier in \eqref{eq:reaction-data}
to obtain the trace estimate \eqref{1.4bAZ}. This estimate implies the squared distance bound \eqref{eq:approx-distance-squared}, which proves \eqref{eq:aux-approximation}
at the distance scale \(t^{\eta/2}\).

\medskip
\noindent\textbf{Estimates for \(u\) in \eqref{eq:main-sup}--\eqref{eq:main-holder-equiv}.}
In Step~5 of Section~\ref{sec:criterion}, we obtain \eqref{eq:main-sup}
from \eqref{eq:aux-holder} at \(t=1\) and
\(\|\mathcal R_1u\|_\infty\le\|u\|_\infty\) by \eqref{eq:resolvent-order}.
If \(E_f(t)\to0\), uniform approximation by the continuous functions
\(v_t\) proves continuity of \(u\). The converse and the upper
bound in \eqref{eq:main-modulus} follow from \eqref{eq:aux-approximation}.
Taking \(t=d^\alpha\) in \eqref{eq:aux-holder}, we have the lower bound
\(\Omega_u(d)\le CE_f(d^\alpha)\), which together with
\eqref{eq:main-sup} yields \eqref{eq:main-power}.
The two bounds in \eqref{eq:main-modulus} give \eqref{eq:main-holder-equiv}.
In particular, \(u\in C^\gamma(M)\) implies \(E_f(t)=O(t^{\gamma\eta/2})\)
for \(0<\gamma\le1\).

\subsection*{Proof strategy for Theorem~\ref{thm:capacity-data} and Corollary~\ref{cor:source-data}}
\noindent\textbf{Mixed measure domination.}
In Section~\ref{sec:cap-data} we bound \(\|u\|_\infty\) in terms of
\(\osc_M\psi\) in \eqref{eq:capacity-sup} and, for continuous \(\psi\),
\(\Omega_u\) in terms of \(\Omega_\psi\) in \eqref{eq:capacity-modulus}.
In particular, \(\psi\in C^\gamma\) implies \(u\in C^{\alpha\eta\gamma/2}\).
The key estimate \eqref{eq:aux-reduction} for \(E_f(t)\) follows
from the mixed measure identity \eqref{eq:mixed-test-At} and the
trace estimate \eqref{1.4bAZ}.
Proposition~\ref{prop:approx-trace} shows that the trace estimate,
the approximation estimate \eqref{eq:aux-approximation} and its
restriction to background distance functions are equivalent, even
without the volume ratio bound \eqref{eq:window}.

In Corollary~\ref{cor:source-data}\textup{(\ref{cor:aux-potential})},
\eqref{eq:aux-domination} implies mixed measure domination by
\eqref{eq:aux-mixed}. For \(n\ge2\), the converse fails even on a
flat complex torus with Lipschitz \(u\) and \(f\notin L^n(\nu)\)
(Section~\ref{sec:mixed-strict}).

In Corollary~\ref{cor:source-data}\textup{(\ref{cor:kol-condition-a})}, any hypothesis yielding
a continuous auxiliary potential with uniformly bounded oscillation
can replace Ko{\l}odziej's Condition~(A)
(Remark~\ref{rem:condition-a-alternatives}).

\medskip
\noindent\textbf{\(L^p\) estimates.}
In Section~\ref{sec:lp-proof}, we apply the truncation estimate of
Claim~\ref{cl:integrable-error} to prove
\eqref{eq:lp-volume} and \eqref{eq:lp-mixed} in Corollary~\ref{cor:source-data}\textup{(\ref{cor:lp-data})}.
For \(f\in L^p(\nu)\), \(n<p<\infty\), varying \(q\in(n,p)\) in
\eqref{eq:lp-inverse} gives every H\"older exponent
\(0<\gamma<\alpha(1-n/p)\).

\medskip
\noindent\textbf{Logarithmic integrability.}
To prove Corollary~\ref{cor:source-data}\textup{(\ref{prop:log-data})},
we estimate \(E_f(t)\) in Section~\ref{sec:log-data}.
For \(n\ge2\), the key is the critical \(L^{p_*}(\nu)\) estimate
\eqref{eq:integrated-heat} for the time integral of the heat kernel
\(H_s\) of \(L_\omega\), where \(p_*=n/(n-1)\).
Applying the diagonal bound
\eqref{eq:linear-heat-diagonal} in Lemma~\ref{lem:integrated-heat} and the averaged volume estimate
\eqref{eq:averaged-volume} in Lemma~\ref{lem:averaged-volume}, we obtain
\[
 \left\|\int_{r_J}^{r_0}H_s(x,\cdot)\,ds\right\|_{p_*}^{p_*}
 \le C\sum_{j=0}^{J-1}
 \left(\frac{r_j^n}{V_{r_j}(x)}\right)^{1/(n-1)}
 \le CJ,\qquad r_j=a^jr_0 .
\]
The averaged estimate suffices here without a lower bound
\(V_{r_j}(x)\ge c r_j^n\) at every scale. To prove it, we use
Bedford--Taylor capacity in the projected coordinates \(z'\in\C^{n-1}\)
to construct nested hyperconvex domains
(Claims~\ref{cl:av-fiber-cap} and~\ref{cl:av-domain}) and sum the
increment inequality \eqref{eq:av-increment}.

The exponent \(p_*\) is critical even in Euclidean space, where
the \(p_*\)-th power of the Green function singularity
\(|y|^{2-2n}\) is \(|y|^{-2n}\). Its integral diverges logarithmically
at the origin. Since \(J=\log(r_0/r_J)/|\log a|\), the heat kernel estimate
\eqref{eq:integrated-heat} provides the corresponding logarithmic upper
bound uniformly in \(x\) and \(\omega\) under the volume ratio bound \eqref{eq:window}.

For \(n\ge2\) and \(m>n-1\), we apply a dyadic argument, by summing the estimates of
Claim~\ref{cl:log-band} over the dyadic decomposition in Claim~\ref{eq:log-sum}
to get the decay estimate \eqref{eq:log-tail} for \(E_f(t)\).
Theorem~\ref{thm:linear} then yields \eqref{eq:log-modulus}.

\subsection*{The linearized super-potential}
In Section~\ref{sec:lcma-source-tests}, Proposition~\ref{prop:lcma-source-tests}
compares \(E_f(t)\) with the modulus \(D_f\) of the linearized
super-potential \(F_f\) in Definition~\ref{def:linearized-superpotential}.
By \eqref{eq:lcma-test-res} we have
\[
 E_f(t)\le D_f(2t)\le4E_f(t),\qquad 0<t\le1 .
\]
Corollary~\ref{cor:superpotential-criteria} characterizes boundedness
and continuity of \(u\) by boundedness and uniform continuity of \(F_f\),
respectively, for the \(L^1(\nu)\) distance.
Moreover, \(u\) is H\"older continuous if and only if \(F_f\) is
H\"older continuous for this distance, possibly with a different exponent.
For a prescribed \(0<\gamma\le1\), Remark~\ref{rem:lcma-fixed-exponent}
identifies \([u]_{C^\gamma(\omega_0)}\) with the Lipschitz constant
of \(F_f\) for the distance \(d_{\omega,\gamma}\).

\subsection*{Applications}
Li, Wang and Zheng \cite{LiWangZheng20262a} established a global
$C^{2,\alpha}$ estimate for the complex Monge--Amp\`ere equation
with a positive $C^\alpha$ right-hand side.
Combined with \eqref{eq:main-trace}, their result immediately yields
a $C^{2,\alpha\eta}$ estimate for the normalized K\"ahler potential
of a constant scalar curvature K\"ahler metric, provided that
the logarithmic volume ratio is uniformly bounded.

Shortly after the work of Chen and Cheng \cite{CC1,CC} on the cscK
problem, Cheng pointed out to us that a uniform modulus of continuity
for the pressure \(P\) in \eqref{eq:P} would be a key step towards
Chen's conjectures on the long-time existence and convergence of the
pseudo-Calabi flow. Cheng and the first author developed this approach
in \cite{CT}, as part of the first author's Ph.D. thesis. In \cite{TZ}
we obtained such a modulus of continuity on toric manifolds.

Chen, Cheng and Xu \cite[Theorems~1.1 and~1.2]{ChenChengXu}
proved Chen's conjectures for the pseudo-Calabi flow.
In Section~\ref{sec:applications} we give another proof.
Using the plurisubharmonic envelopes of \(A\varphi\pm P\), we extend
the toric exponential integrability estimate of Tian and Zheng
\cite[Proposition~4.12]{TZ} to arbitrary compact K\"ahler manifolds
in a weighted form. This gives the \(L^p\) estimates for the volume
ratio in Theorem~\ref{flow:lp}. We apply \eqref{eq:main-trace} to
the pressure to prove long-time existence (Theorem~\ref{thm:existence}).
Comparing the weighted integrals under successive automorphisms
also yields convergence when the K-energy is proper modulo
automorphisms (Theorem~\ref{thm:convergence}).

For the fourth-order Calabi flow, Chru\'sciel \cite{Chrusciel1991},
Chen \cite{Chen2001} and Struwe \cite{Struwe} established long-time
existence on compact Riemann surfaces. Chen \cite{ChenHe2008}
conjectured that it also holds in higher dimensions. Building on
earlier work \cite{LiWangZheng2018,LiWangZheng2026,LiWangZhengOrbifold,LiWangZhengPolarized,LiWangZhengCone},
Chen, Li, Wang and Zheng \cite{ChenLiWangZheng} verified Chen's
conjecture on K\"ahler surfaces and established the convergence
results predicted by Donaldson \cite{DonConj}.

\medskip
\noindent\textbf{Acknowledgments.}
The authors thank Professors Xiuxiong Chen and Jingrui Cheng for
many helpful discussions and for their encouragement.
The first author began studying this problem with them as their
Ph.D. student. About a week before we completed our proof, Chen,
Cheng and Xu \cite{ChenChengXu} proved long-time existence and convergence of the pseudo-Calabi flow under the corresponding hypotheses by a
different argument. At the time, neither group knew that the other
was working on the problem.
The first author is especially grateful to his advisors for the
ideas they so generously shared with him in their early discussions.
Most of the ideas in this paper can be traced back to those
conversations. Without their guidance and generosity from the
outset, he could not have obtained this result.

\section{LCMA: inverse operators}\label{sec:layer}

Fix a metric \(\omega=\omega_\varphi\) satisfying \eqref{eq:window}
and normalize \(\varphi\) by \(\nu(\varphi)=0\).
In the proof of Theorem~\ref{thm:linear}, \(t\) denotes a scale
parameter independent of the flow time.
We assume \(n\ge2\) in Sections~\ref{sec:layer}--\ref{sec:entropy}
and~\ref{sec:scale-comparison}. We treat \(n=1\) directly in
Section~\ref{sec:criterion}.

\subsection{Lipschitz stability of the inverse operators and the global Poincar\'e inequality}

For a K\"ahler metric \(B\) in \([\omega_0]\) we put
\begin{subequations}
\begin{equation}\label{eq:metric-operator}
 \rho_B=\frac{B^n}{\omega_0^n},\quad
 L_B=\rho_B\Delta_B.
\end{equation}
The operator \(L_\omega\) is symmetric in \(L^2(\nu)\). We have the Dirichlet form
\begin{equation}\label{eq:form}
 \begin{aligned}
 q_\omega(v,w)
 =-\int_M v L_\omega w\,d\nu
 =\frac nV\int_M dv\wedge d^cw\wedge\omega^{n-1},
 \end{aligned}
\end{equation}
for smooth real functions \(v,w\). In particular,
\begin{equation}\label{eq:dirichlet-energy}
 q_\omega(v)
 =q_\omega(v,v)
 =\int_M|\partial v|_\omega^2\rho\,d\nu .
\end{equation}
We denote the inverse operator by
\begin{equation}\label{eq:green-inverse}
 \mathcal G_\omega=(-L_\omega)^{-1}
\end{equation}
\end{subequations}
on the orthogonal complement \(L^2_0(\nu)\) of the
constants. This inverse is bounded and
self-adjoint. 

\begin{lemma}\label{lem:inverse}
Let \(\varphi_i\in\mathcal H\) and  $\omega_i=\omega_0+dd^c\varphi_i$, $i=1,2$. Suppose that for some
\(\lambda>0\),
\[
 \frac{\omega_i^n}{\omega_0^n}\ge\lambda
 \qquad (i=1,2).
\]
Then
\begin{subequations}
\begin{equation}\label{eq:inverse}
     \|\mathcal G_{\omega_1}-\mathcal G_{\omega_2}\|_{L^2_0(\nu)\to L^2_0(\nu)}
                    \le 2\lambda^{-1}\|\varphi_2-\varphi_1\|_\infty .
\end{equation}
In particular, if \(\omega_1\) satisfies \eqref{eq:window}, then we have a global Poincar\'e inequality
\begin{equation}\label{eq:global-poincare}
 \begin{aligned}
  \|\mathcal G_{\omega_1}\|_{2\to2}\le C,\quad
  \|u-\nu(u)\|_{2,\nu}^2\le C q_{\omega_1}(u).
 \end{aligned}
\end{equation}
\end{subequations}
\end{lemma}

\begin{proof}
Set \(b=\varphi_2-\varphi_1\). For \(0\le l\le1\), let
$C_l=(1-l)\omega_1+l\omega_2,\quad \rho_{C_l}=C_l^n/\omref^n.$
By the fundamental inequality of the determinant,
\[
 \rho_{C_l}^{1/n}
 \ge (1-l)\rho_{\omega_1}^{1/n}+l\rho_{\omega_2}^{1/n}
 \ge \lambda^{1/n}.
\]
Fix a smooth \(H\in L^2_0(\nu)\). For each \(l\), let \(u_l=\mathcal G_{C_l}H\)
be the unique solution of
\begin{align}\label{q_{C_l} pde}
        -L_{C_l}u_l=-\rho_{C_l}\Delta_{C_l}u_l=H,\qquad \nu(u_l)=0 .
\end{align}
For a smooth
test function \(w\) independent of \(l\), the weak equation is
\begin{align}\label{q_{C_l} weak}
 q_{C_l}(u_l,w)=\frac nV\int_M du_l\wedge d^cw\wedge C_l^{n-1}
                =\int_M Hw\,d\nu .
\end{align}

Writing \(\dot u_l=du_l/dl\) and using \(dC_l/dl=\ddc b\),
we differentiate \eqref{q_{C_l} weak} to obtain
\begin{align}\label{q_{C_l} diff}
 q_{C_l}(\dot u_l,w)
 +\frac{n(n-1)}{V}\int_M du_l\wedge d^cw\wedge\ddc b\wedge C_l^{n-2}=0 .
\end{align}
Taking \(w=\dot u_l\) in \eqref{q_{C_l} weak} and using symmetry, we obtain
\[
 q_{C_l}(\dot u_l,u_l)=q_{C_l}(u_l,\dot u_l)
     =\int_M H\dot u_l\,d\nu=\frac{d}{dl}\int_M Hu_l\,d\nu .
\]
Taking \(w=u_l\) in \eqref{q_{C_l} diff} at fixed \(l\) and substituting this identity, we get
\begin{align*}
 \frac{d}{dl}\int_M H u_l\,d\nu
   &=-\frac{n(n-1)}{V}\int_M
           du_l\wedge d^cu_l\wedge\ddc b\wedge C_l^{n-2}\\
   &=\frac{n(n-1)}{V}\int_M b\,(\ddc u_l)^2\wedge C_l^{n-2}\\
   &=\frac1V\int_M b\big[(\Delta_{C_l}u_l)^2-
                       |\ddc u_l|_{C_l}^2\big]C_l^n .
\end{align*}
The second equality follows from integration by parts and
$\ddc(du_l\wedge d^cu_l)=-(\ddc u_l)^2.$
We use \(\|b\|_\infty\) to obtain
\begin{align*}
 \left|\frac{d}{dl}\int_M H u_l\,d\nu\right|
   &\leq \frac{\|b\|_\infty}{V}\left[\int_M (\Delta_{C_l}u_l)^2C_l^n+\int_M
                       |\ddc u_l|_{C_l}^2C_l^n \right].
\end{align*}
Since
\begin{align*}
 \big[(\Delta_{C_l}u_l)^2-|\ddc u_l|_{C_l}^2\big]C_l^n
  & =n(n-1)\,\ddc u_l\wedge\ddc u_l\wedge C_l^{n-2}\\
   &=n(n-1)\,d(d^cu_l\wedge\ddc u_l\wedge C_l^{n-2}),
\end{align*} we have
\[\frac{1}{V}\int_M (\Delta_{C_l}u_l)^2C_l^n=\frac{1}{V}\int_M
                       |\ddc u_l|_{C_l}^2C_l^n.\]
By \eqref{q_{C_l} pde}, both normalized integrals equal
\[\frac{1}{V}\int_M H^2/\rho^2_{C_l}\,C_l^n=\int_M H^2/\rho_{C_l}\,d\nu\le\lambda^{-1}\|H\|_{2,\nu}^2.\]
Since \(u_0=\mathcal G_{\omega_1}H\)
and \(u_1=\mathcal G_{\omega_2} H\), integration from \(l=0\) to \(l=1\),
\begin{align*}
 \big|\langle H,(\mathcal G_{\omega_2}-\mathcal G_{\omega_1})H\rangle_{L^2(\nu)}\big|
& =\left|\int_M H(u_1-u_0)\,d\nu\right|\\
& \le \int_0^1\left|\frac{d}{dl}\int_M Hu_l\,d\nu\right|\,dl
 \le 2\lambda^{-1}\|b\|_\infty\|H\|_{2,\nu}^2 .
\end{align*}
Since the inverses in \eqref{eq:green-inverse} are bounded for the two
fixed metrics and smooth functions of zero \(\nu\)-mean are dense in \(L^2_0(\nu)\), the preceding inequality extends to every \(H\in L^2_0(\nu)\).
By self-adjointness,
\[
 \|\mathcal G_{\omega_2}-\mathcal G_{\omega_1}\|_{2\to2}
 =\sup_{\substack{H\in L^2_0(\nu)\\ \|H\|_{2,\nu}=1}}
       \big|\langle H,(\mathcal G_{\omega_2}-\mathcal G_{\omega_1})H\rangle_{L^2(\nu)}\big|
 \le 2\lambda^{-1}\|b\|_\infty ,
\]
which proves \eqref{eq:inverse}.

If \(\omega_1\) satisfies \eqref{eq:window}, choose \(\nu(\varphi_1)=0\).
Ko{\l}odziej's $L^\infty$-estimate for the complex
Monge--Amp\`ere equation \cite{Kol98,Kol} implies
\begin{align}\label{lem3.1Linfty}
\|\varphi_1\|_\infty\le C.
\end{align}
Since \(\nu(\omega_1^n/\omref^n)=1\), we have \(\lambda\le1\).
Take \(\varphi_2=0\), so that \(\omega_2=\omref\) and $\omega_2^n/\omref^n=1\geq\lambda$. Applying \eqref{eq:inverse} with this lower bound,
$b=-\varphi_1$ and \eqref{lem3.1Linfty}, we obtain
\[
 \|\mathcal G_{\omega_1}\|_{2\to2}
 \le \|\mathcal G_{\omref}\|_{2\to2}
      +\|\mathcal G_{\omega_1}-\mathcal G_{\omref}\|_{2\to2}
 \le \|\mathcal G_{\omref}\|_{2\to2}
      +\frac{2}{\lambda}\|\varphi_1\|_\infty
 \le C .
\]

Let \(\lambda_1\) be the first positive eigenvalue of \(-L_{\omega_1}\).
Then
\[
 \lambda_1\|u-\nu(u)\|_{2,\nu}^2\le q_{\omega_1}(u-\nu(u))=q_{\omega_1}(u),
\]
which gives the stated
Poincar\'e inequality by using \(\lambda_1^{-1}=\|\mathcal G_{\omega_1}\|_{2\to2}\le C\).
\end{proof}

Estimate \eqref{eq:inverse} controls the difference of the inverse
operators in terms of the \(C^0\)-distance between the K\"ahler potentials,
even when the metrics are not uniformly equivalent. We use this estimate
in the proof of Lemma~\ref{lem:entropy-averages}.

\subsection{Improved bounds for the auxiliary metric by finite averaging}
\label{Improved bounds for the auxiliary metric by finite averaging}
We consider the auxiliary equation
\begin{equation}\label{eq:implicit}
 \begin{aligned}
  B_t=\omega_0+dd^c\psi_t>0,\quad
  B_t^n=e^{f_t}\omega_0^n,\quad
  f_t=\frac{\psi_t-\varphi}{t},\quad
  0<t\le1.
 \end{aligned}
\end{equation}
Applying \(-dd^c\) to the logarithm of the volume ratio in \eqref{eq:implicit} gives
\begin{align}\label{Ricci bound}
 \Ric(B_t)=\Ric(\omref)+\frac{\omega-B_t}{t} \ge -C\omref-\frac1t B_t .
\end{align}
Here \(g'\), \(\Delta'\) and \({R'}^{i\bar j}\) denote the metric tensor,
Laplacian and Ricci tensor with both indices raised for \(B_t\), respectively. Thus $B_t$ solves a smooth twisted K\"ahler--Einstein equation with Einstein
constant $-1/t$ and twisting form $\Ric(\omref)+t^{-1}\omega$.

\begin{lemma}\label{lem:layer}
There exists a uniform constant \(\eta\in(0,1)\) such that, with
\begin{subequations}
\begin{equation}\label{eq:metric-exponent}
 b_*=(n-1)(1-\eta),
\end{equation}
we have the weighted Laplacian estimate
\begin{equation}\label{eq:metric}
 \begin{gathered}
  c t^{1-\eta}\omega_0\le B_t\le C t^{-b_*}\omega_0,\quad
  \Ric(B_t)\ge-\frac Ct B_t .
 \end{gathered}
\end{equation}
\end{subequations}
\end{lemma}

\begin{proof}
The proof has four steps. We first obtain a rough Laplacian estimate in
Claim~\ref{lem3.2atBt} and then improve the exponent of \(t\) by
iteration to obtain \eqref{lem3.2atBtbetter}.
\subsubsection{Step 1. Solve the auxiliary equation and \texorpdfstring{\(L^\infty\)}{supremum} estimates.}
We apply \cite[Theorem~4]{Yau} with \(G(x,r)=(r-\varphi(x))/t\).
Since \(\partial_r G=1/t>0\), the monotonicity hypothesis holds.
For the volume condition, take \(v=\varphi\). Then \(G(x,v(x))=0\), so
\[
 \int_M e^{G(x,v(x))}\,d\nu=\int_M 1\,d\nu=1.
\]
The theorem gives a smooth solution \(\psi_t\) of \eqref{eq:implicit},
and any two solutions differ by a constant \(c\). Substituting
\(\psi_t+c\) into \eqref{eq:implicit} gives \(e^{c/t}=1\), hence \(c=0\).

At a maximum $p_1$ of \(\psi_t-\varphi\), we have \(dd^c(\psi_t-\varphi)\le0\), so \(B_t\le\omega_\varphi\). The equation gives
\[
 e^{(\psi_t-\varphi)/t} =\frac{B_t^n}{\omega_0^n} \le\frac{\omega_\varphi^n}{\omega_0^n}\le\Lambda, \text{ at }p_1.
\]
 At a minimum, \(B_t\ge\omega_\varphi\), so the same ratio is at least \(\lambda\). Thus everywhere on \(M\),
\begin{subequations}
\begin{equation}\label{lem3.2F}
\begin{aligned}
 t\log\lambda&\le\psi_t-\varphi\le t\log\Lambda,\\
 t\|f_t\|_\infty&=\|\psi_t-\varphi\|_\infty\le t C_{\lambda,\Lambda},
 \quad C_{\lambda,\Lambda}=\max\{1,|\log\lambda|,|\log\Lambda|\}.
\end{aligned}
\end{equation}
Moreover, by the normalization of \(\varphi\) and the
$L^\infty$-estimate \cite{Kol98},
\begin{align}\label{lem3.3psi}
\|\psi_t\|_\infty\le C.
\end{align}
\end{subequations}

\subsubsection{Step 2. Rough Laplacian estimate and the Ricci lower bound.}
\begin{claim}\label{lem3.2atBt}
Set
$
 T_t=\tr_{B_t}\omega_0,\quad
 a_t=t T_t .
$ Then
\begin{align*}
  \Ric(B_t)\ge-\frac Ct B_t ,\qquad  0<a_t\le C,\qquad
 t\Delta_{B_t}\log a_t\ge-C .
\end{align*}
\end{claim}
\begin{proof}
This is the standard Chern--Lu formula with $\Omega'=B_t$
and $\Omega=\omega_0$. Let \(g\) and \(R\) denote the metric and curvature
tensors of \(\omega_0\), respectively. We compute
in holomorphic normal coordinates for \(\omega_0\) in which \(B_t\)
is diagonal at the point in question.
\begin{align}\label{lem_3_interior_laplacian_estimate}
 \Delta' (\tr_{\Omega '}\Omega)=
{R'}^{i\bar j}g_{i\bar j} - {g'}^{i\bar j}{g'}^{k\bar l}R_{i\bar j k \bar l}
+\mathcal Q,\quad
\mathcal Q=
g'^{k\bar l}g'^{i\bar j}
g'^{p\bar b}g_{a\bar b}g'^{a\bar q}
\partial_{\bar l}g'_{p\bar j}
\partial_k g'_{i\bar q} .
\end{align}
The Cauchy--Schwarz inequality implies
\begin{align}\label{la sch}
g'^{k\bar l}(\partial_kg'^{i\bar j}g_{i\bar j})(\partial_{\bar l}g'^{p\bar q}
g_{p\bar q})
\leq
\mathcal Q(g'^{i\bar j}g_{i\bar j})=\mathcal Q\tr_{\Omega'}\Omega.
\end{align}
Thus, we have
\begin{align*}
\Delta'[\log \tr_{\Omega'}\Omega]
=\frac{\Delta'(\tr_{\Omega'}\Omega)}{\tr_{\Omega'}\Omega}-
\frac{g'^{k\bar l}(\partial_kg'^{i\bar j}g_{i\bar j})(\partial_{\bar l}g'^{p\bar q}
g_{p\bar q})}{(\tr_{\Omega'}\Omega)^2}
\geq\frac{R'^{i\bar j}g_{i\bar j}-g'^{i\bar j}g'^{k\bar l}R_{i\bar j k\bar l}}{\tr_{\Omega'}\Omega}.
\end{align*}
Using \eqref{Ricci bound} and the uniform upper bound for the holomorphic
bisectional curvature of \(\omega_0\), including the diagonal terms, we obtain
$
 \Delta_{B_t}\log T_t \ge -1/t-C T_t .
$
Since \(\Delta_{B_t}\psi_t=n-T_t\),
\[
\Delta_{B_t}(\log T_t-K_0\psi_t) \ge (K_0-C)T_t-K_0n-1/t .
\]
Fix \(K_0>C+1\) and let \(x_t\) be a maximum point of
$
 \log T_t-K_0\psi_t .
$
At \(x_t\), the maximum principle gives
\begin{align*}
 0\ge\Delta_{B_t}(\log T_t-K_0\psi_t)
  \ge (K_0-C)T_t-K_0n-1/t .
\end{align*}
By maximality and the uniform $L^\infty$-estimate \eqref{lem3.3psi} for \(\psi_t\),
\begin{align*}
 T_t(x)\le T_t(x_t)\exp(K_0\osc_M\psi_t)
       \le \frac Ct .
\end{align*}
Substituting
$
 \omega_0\le T_t B_t
$
into the formula \eqref{Ricci bound} for \(\Ric(B_t)\) proves the Ricci lower bound
in \eqref{eq:metric}.
Since \(a_t=tT_t\), we also have \(0<a_t\le C\) and
\(t\Delta_{B_t}\log a_t\ge-1-Ca_t\ge-C\).
This proves Claim~\ref{lem3.2atBt}.
\end{proof}

\subsubsection{Step 3. Compare Laplacian estimates at different scales.}
Fix \(0<r\le1\). For the given metric \(\omega\) and a constant \(\delta>0\) to be chosen, we set
\begin{align}\label{lem3.2Ut}
 U_t=\delta\log\frac{a_t}{S(r)}\le0,\quad ( 0<t\le r ),\qquad  S(r)=\sup_{0<t\le r}\max_M a_t \leq C.
\end{align}
We then use Claim~\ref{lem3.2atBt} to obtain
\begin{align}\label{lem3.2DeltaUv}
t\Delta_{B_t}U_t
=\delta t\Delta_{B_t}\log a_t
\ge-C\delta.
\end{align}

For a finite nonempty set \(I\subset(0,r]\) define
\begin{align}\label{lem3.2FUM}
 F_I=\frac1{|I|}\sum_{t\in I}f_t,\qquad
 U_I=\frac1{|I|}\sum_{t\in I}U_t,\qquad
 M(I)=\max_M(F_I+U_I).
\end{align}
\begin{claim}\label{eq:gain}
There are uniform constants \(\delta>0\), \(Q>2\) and \(\kappa>0\)
such that, with this choice of \(\delta\) in \eqref{lem3.2Ut}, we have for every such \(I\)
\begin{equation*}
 \max_M(F_I+U_v)\le M(I)-\kappa,
 \qquad 0<v\le\frac{\min I}{Q}.
\end{equation*}
\end{claim}
\begin{proof}
For such a scale \(v\), put
\begin{align}\label{lem3.2beta}
 \beta=\frac1{|I|}\sum_{t\in I}\frac vt\le\frac1Q.
\end{align}

For each \(t\in I\), by \eqref{eq:implicit}, we compare different scales
\[
 f_t-\frac vt f_v=\frac{\psi_t-\psi_v}{t}.
\]
Taking the \(B_v\)-trace of the inequality
$
 \omega_0\le T_t B_t,
$
we obtain
$
 T_v\le T_t\operatorname{tr}_{B_v}B_t.
$
Consequently,
\begin{align*}
 v\Delta_{B_v}\left(f_t-\frac vt f_v\right)
 =\frac vt\left(\operatorname{tr}_{B_v}B_t-n\right)
 \ge\frac vt\frac{T_v}{T_t}-\frac{nv}{t}
 =\frac{a_v}{a_t}-\frac{nv}{t}.
\end{align*}
Averaging the preceding inequality over \(t\in I\) and using \eqref{lem3.2beta}, we get
\[
\begin{aligned}
v\Delta_{B_v}(F_I-\beta f_v)
=\frac1{|I|}\sum_{t\in I}
v\Delta_{B_v}\left(f_t-\frac vt f_v\right)
\ge\frac1{|I|}\sum_{t\in I}\frac{a_v}{a_t}
-n\beta
\ge\frac1{|I|}\sum_{t\in I}\frac{a_v}{a_t}
-\frac nQ.
\end{aligned}
\]

Combining the preceding inequality with \eqref{lem3.2DeltaUv} at \(t=v\) and letting \(y\) be a maximum point of
$
 F_I-\beta f_v+U_v 
$:
\[
\begin{aligned}
0\ge v\Delta_{B_v}(F_I-\beta f_v+U_v)(y)
\ge\frac1{|I|}\sum_{t\in I}\frac{a_v(y)}{a_t(y)}
-\frac nQ-C\delta.
\end{aligned}
\]
Choose \(\delta\) sufficiently small and then \(Q\) sufficiently large
so that
\begin{align}\label{lem3.2deltaQkappa}
 C\delta+\frac nQ\le\frac12,\quad
 \kappa=\delta\log2-\frac{2C_{\lambda,\Lambda}}{Q}>0 .
\end{align}
Then
\[
\begin{aligned}
\frac{1}{2}\ge\frac1{|I|}\sum_{t\in I}\frac{a_v(y)}{a_t(y)}.
\end{aligned}
\]

By Jensen's inequality,
\begin{align*}
 U_v(y)-U_I(y)
 =\frac{\delta}{|I|}\sum_{t\in I}\log\frac{a_v(y)}{a_t(y)}
 \le\delta\log\left(\frac1{|I|}\sum_{t\in I}\frac{a_v(y)}{a_t(y)}\right)
 \le-\delta\log2 .
\end{align*}
By the choice of \(y\) and the bounds \eqref{lem3.2beta} and \eqref{lem3.2F} for \(\beta f_v\),
\begin{align*}
 \max_M(F_I+U_v)
 \le F_I(y)+U_v(y)+\frac{2C_{\lambda,\Lambda}}{Q}
 \le F_I(y)+U_I(y)-\kappa
 \le M(I)-\kappa .
\end{align*}
This proves Claim~\ref{eq:gain}.
\end{proof}

\subsubsection{Step 4. Improve the power of \texorpdfstring{\(t\)}{t} in weighted Laplacian estimate.}
\begin{claim}\label{lem3.2iteration}
For $S(r)$ in \eqref{lem3.2Ut}, there is a uniform positive integer \(N\) such that
\begin{align*}
 S(rQ^{-N})\le\frac12 S(r),
 \qquad 0<r\le1.
\end{align*}
\end{claim}
\begin{proof}
If the claim fails for this \(N= k^m\) for some $k$ to be determined, then by \eqref{lem3.2Ut} there exist
\(0<r\le1\), \(p\in M\) and \(0<s\le rQ^{-N}\) such that
\begin{align}\label{lem3.2cs}
 a_s(p)>\frac12 S(r).
\end{align}
Consider the decreasing list of scales
$
 r,\ \frac rQ,\ \ldots,\ \frac{r}{Q^{N-1}} .
$
Let \(I\) be any nonempty consecutive block of this list, say
\[
I=\{rQ^{-j}:i\le j\le j_*\},
\text{ where }
0\le i\le j_*\le N-1.
\]
Then
\[
s\le rQ^{-N}\le\frac{\min I}{Q}.
\]
Applying Claim~\ref{eq:gain} with \(v=s\), we obtain
\[
\begin{aligned}
M(I)
\ge\max_M(F_I+U_s)+\kappa
\ge F_I(p)+U_s(p)+\kappa
\ge-C_{\lambda,\Lambda}-\delta\log2+\kappa.
\end{aligned}
\]
Here we used the contradiction assumption \eqref{lem3.2cs},
which implies
\[
U_s(p)>-\delta\log2.
\]
Since \(U_I\le0\) by \eqref{lem3.2Ut}, \eqref{lem3.2F} gives
\(M(I)\le C_{\lambda,\Lambda}\).
Consequently, using $\kappa>0$ from \eqref{lem3.2deltaQkappa},
\begin{align}\label{lem3.2tildeF}
-\widetilde C\le M(I)\le C_{\lambda,\Lambda},\qquad \widetilde C=C_{\lambda,\Lambda}+\delta\log 2.
\end{align}

If \(|I|=k\ell\) for a positive integer \(\ell\), write
\[
I=\{rQ^{-i},rQ^{-(i+1)},\ldots,rQ^{-(i+k\ell-1)}\}.
\]
We divide \(I\) into \(k\) consecutive blocks by setting
\[
I_j=\{rQ^{-a}:i+(j-1)\ell\le a<i+j\ell\},\quad 1\le j\le k.
\]
Then
$
 I=\bigsqcup_{j=1}^k I_j,
|I_j|=\ell.
$
Moreover, for \(1\le j<k\), we have
\[
 \max I_{j+1}=\frac{\min I_j}{Q}.
\]

Thus, for every \(v\in I_{j+1}\), we may apply
Claim~\ref{eq:gain} to \(I_j\) and obtain
\[
 \max_M(F_{I_j}+U_v)\le M(I_j)-\kappa.
\]
Set \(I_{k+1}=I_1\). For \(j<k\), we average the preceding bound
over \(v\in I_{j+1}\). For \(j=k\), we use only
\(F_{I_k}+U_{I_1}\le C_{\lambda,\Lambda}\). By \eqref{lem3.2FUM},
\begin{align*}
 M(I)
 &=\max_M(F_I+U_I)
 =\max_M\frac1k\sum_{j=1}^k(F_{I_j}+U_{I_{j+1}})
 \le\frac1k\sum_{j=1}^k\max_M(F_{I_j}+U_{I_{j+1}})\\
 &\le\frac1k\left(\sum_{j<k}(M(I_j)-\kappa)+C_{\lambda,\Lambda}\right)\\
 &\le \max_{1\le j\le k}M(I_j)-\kappa
     +\frac{C_{\lambda,\Lambda}+\widetilde C+\kappa}{k}
 \le\max_{1\le j\le k}M(I_j)-\frac{\kappa}{2}.
\end{align*}
Here, we choose the integer \(k\) such that
\[
 k\ge\frac{2(C_{\lambda,\Lambda}+ \widetilde C+\kappa)}{\kappa}.
\]

Since \(N=k^m\), we can repeat this procedure exactly \(m\) times, obtaining nested consecutive blocks
$
I^{(0)}\supset I^{(1)}\supset\cdots\supset I^{(m)}
,\quad
|I^{(j)}|=k^{m-j}
$
and
\[
M(I^{(j+1)})\ge M(I^{(j)})+\frac{\kappa}{2}.
\]
Iteration gives
\[
M(I^{(m)})\ge M(I^{(0)})+\frac{m\kappa}{2}.
\]

We apply \eqref{lem3.2tildeF} to
every \(I^{(j)}\). Thus
\[
 -\widetilde C\le M(I^{(j)})\le C_{\lambda,\Lambda},
 \qquad 0\le j\le m.
\]
Furthermore, we have
\[
\begin{aligned}
C_{\lambda,\Lambda}
\ge M(I^{(m)})
\ge M(I^{(0)})+\frac{m\kappa}{2}
\ge-\widetilde C+\frac{m\kappa}{2}
>C_{\lambda,\Lambda},
\end{aligned}
\]
where the last inequality follows from the choice of constants as following.
We also choose a positive integer \(m\) and then \(N=k^m\) so that
\begin{align}\label{lem3.2mf}
 \frac{m\kappa}{2}&>C_{\lambda,\Lambda}+ \widetilde C .
\end{align}
This is the desired contradiction.
\end{proof}

Now we finish the proof of Lemma~\ref{lem:layer}.
Taking successively \(r=1,Q^{-N},Q^{-2N},\ldots\), we obtain from Claim~\ref{lem3.2iteration}
\[
S(Q^{-N})\le\frac12 S(1),\quad
S(Q^{-2N})\le\frac12 S(Q^{-N})
\le\frac1{2^2}S(1).
\]
By induction,
\[
S(Q^{-jN})\le 2^{-j}S(1).
\]

For any \(0<t\le1\), choose an integer \(j\ge0\) such that
\begin{align}\label{lem3.2Qj}
Q^{-(j+1)N}<t\le Q^{-jN}.
\end{align}
Since \(S(r)\), defined in \eqref{lem3.2Ut}, is nondecreasing in \(r\), we have
\begin{align}\label{lem3.2atbound}
a_t(x)\le S(t)\le S(Q^{-jN})
\le 2^{-j}S(1).
\end{align}

Set
$
\eta=\frac{\log2}{N\log Q}.
$
Then
$
Q^{-N\eta}=\frac12.
$
By \eqref{lem3.2Qj},
\[
t^\eta>Q^{-(j+1)N\eta}=2^{-(j+1)}.
\]
Consequently,
$
2^{-j}<2t^\eta.
$
Substituting it and \(S(1)\le C\) into \eqref{lem3.2atbound} gives
\begin{align}\label{lem3.2atBtbetter}
a_t(x)\le 2S(1)t^\eta\le Ct^\eta.
\end{align}
Recalling that \(a_t=tT_t\) and using \(\omega_0\le T_tB_t\),
we have
\begin{align*}
 T_t\le Ct^{-1+\eta},\quad
 B_t\ge c t^{1-\eta}\omega_0 .
\end{align*}
Since the determinant of \(B_t\) relative to
\(\omega_0\) is at most \(\Lambda\), the lower bound for the other
\(n-1\) eigenvalues gives
\[
 B_t\le C t^{-(n-1)(1-\eta)}\omega_0 .
\]
This completes the proof of the bounds in \eqref{eq:metric}.
\end{proof}
Our strategy of first deriving a rough second-order estimate
by the Chern--Lu inequality and subsequently improving it
is similar in spirit to that of Yao \cite[Section~3]{MR3368100}
in the study of conical K\"ahler--Einstein metrics.
In our setting, the improvement is achieved by comparing
the auxiliary metrics at different scales through a finite
averaging argument.

\subsection{Geometric estimates}\label{Geometric estimates}
\subsubsection{Rescaled metrics}
For \(0<t\le1\), we set
\begin{subequations}
\begin{equation}\label{eq:rescaled-geometry}
 \widehat B_t=\frac{B_t}{t},\qquad
 d_t=d_{\widehat B_t}=t^{-1/2}d_{B_t},\qquad
 D_t(x,R)=\{y\in M:d_t(x,y)<R\}.
\end{equation}
By Lemma~\ref{lem:layer},
\begin{align}\label{sec3.3Ric bt}
\operatorname{Ric}(\widehat B_t)
=\operatorname{Ric}(B_t)
\ge-C\widehat B_t.
\end{align}
The normalized volume measure of \(\widehat B_t\) is
\begin{equation}\label{eq:normalized-aux-volume}
 d\mu_t
 =\frac{\widehat B_t^n}{\int_M\widehat B_t^n}
 =\frac{B_t^n}{V}
 =e^{f_t}d\nu .
\end{equation}
Combining \eqref{eq:normalized-aux-volume} with \eqref{eq:implicit}
and \eqref{lem3.2F}, we obtain
\begin{align}\label{sec3.3volumeratio}
\lambda\,d\nu\le d\mu_t\le\Lambda\,d\nu.
\end{align}
By \eqref{eq:metric} from Lemma~\ref{lem:layer}, we have
\begin{align}\label{sec3.3balls}
 d_{\omega_0}\le Ct^{\eta/2}d_t,\quad
 B_{\omega_0}\big(x,ct^{(1+b_*)/2}\big)\subset D_t(x,1).
\end{align}
\end{subequations}

\subsubsection{Volume comparison}
\begin{claim}\label{eq:growth}
Set
\begin{equation}\label{eq:unit-volume}
 V_t(x)=\nu(D_t(x,1)),\qquad N_0=n(1+b_*).
\end{equation}
Then \(V_t(x)\ge ct^{N_0}\) and, for \(R\ge1\),
\[
 \nu(D_t(x,R))\le Ce^{CR}V_t(x),\qquad
 V_t(x)\le Ce^{C d_t(x,y)}V_t(y).
\]
\end{claim}
\begin{proof}
Since \(\omega_0\) is fixed,
\begin{subequations}
\begin{equation}\label{eq:background-ball-volume}
 \nu(B_{\omega_0}(x,r))\ge cr^{2n}\qquad(0<r\le1).
\end{equation}
The lower bound follows from \eqref{sec3.3balls}. By
\eqref{sec3.3Ric bt}, for some uniform \(K_1>0\),
\begin{equation}\label{eq:ricci-model}
 \Ric(\widehat B_t)\ge-(2n-1)K_1\widehat B_t.
\end{equation}
\end{subequations}
Relative volume comparison at radii \(1,R\)
\cite[Theorem~5.6.4]{SaloffCoste2002} and
\eqref{sec3.3volumeratio} give the exponential growth bound.
The last assertion follows from
\(D_t(x,1)\subset D_t(y,1+d_t(x,y))\).
\end{proof}

\subsubsection{Local volume doubling}
Write
\begin{equation}\label{eq:dilated-balls}
 D=D_t(x,R),\qquad jD=D_t(x,jR).
\end{equation}
\begin{claim}\label{local volume doubling}
For \(0<R\le R_0\), we have \(\nu(2D)\le C_{R_0}\nu(D)\).
\end{claim}
\begin{proof}
By Bishop--Gromov comparison and \eqref{sec3.3volumeratio},
\begin{equation}\label{eq:doubling-ratio}
 \frac{\nu(2D)}{\nu(D)}
 \le\frac{\Lambda}{\lambda}
 \frac{V_{-K_1}(2R)}{V_{-K_1}(R)}\le C_{R_0},
\end{equation}
where \(V_{-K_1}(r)\) is the volume of a radius-\(r\) ball in the
\(2n\)-dimensional simply connected space form of curvature \(-K_1\).
\end{proof}

\subsubsection{Local Poincar\'e inequality}
\begin{claim}\label{cl:local-poincare}
For \(p=1,2\) and \(z\in W^{1,p}(3D,\mathbb R)\), 
\begin{equation}\label{eq:nu-ball-average}
 \int_D |z-z_D|^p\,d\nu
 \le C_R t^{p/2}\int_{3D}|\partial z|_{B_t}^p\,d\nu,\quad z_D=\frac1{\nu(D)}\int_D z\,d\nu.
\end{equation}
\end{claim}
\begin{proof}
Let \(m\) be the \(\mu_t\)-average of \(z\) on \(D\).
By \eqref{eq:ricci-model}, the local Poincar\'e inequality
\cite[Theorem~5.6.6, pp.~177--178]{SaloffCoste2002}
applies to \(\widehat B_t\) for both \(p=1\) and \(p=2\).
Thus Jensen's inequality and \eqref{sec3.3volumeratio} give
\[
 \int_D |z-z_D|^p\,d\nu
 \le \frac{2^p}{\lambda}\int_D |z-m|^p\,d\mu_t
 \le C_R\int_{2D}|\nabla^{\mathrm{Riem}}z|_{\widehat B_t}^p\,d\nu .
\]
Here one first multiply \(z\) by a smooth cutoff supported in
\(3D\) and equal to one near \(\overline{2D}\), then use smooth approximation.
The result follows from
\begin{equation}\label{eq:rescaled-gradient}
 |\nabla^{\mathrm{Riem}}z|_{\widehat B_t}^2
 =t|\nabla^{\mathrm{Riem}}z|_{B_t}^2=2t|\partial z|_{B_t}^2 .
 \qedhere
\end{equation}
\end{proof}

\subsubsection{Mixed volume estimate}
We establish a scale-invariant version of the
Chern--Levine--Nirenberg inequality
\cite[(2.2)]{Dem} on the auxiliary geodesic balls.
The following mixed volume estimate follows from
\cite[Proposition~2.16]{Vu2026}.
Related energy inequalities for bounded plurisubharmonic
functions go back to Okada \cite{Okada1982} and
Fukushima--Okada \cite[(2.4)]{FukushimaOkada1987}.

The argument requires only a gradient bound for the
cutoff function. We record a complete proof here for readers' convenience.
\begin{claim}\label{eq:mixed}
We have the mixed volume estimate
\begin{equation*}
 \frac1V\int_D\omega^j\wedge B_t^{n-j}
 \le C_R\nu(D),\qquad 0\le j\le n.
\end{equation*}
\end{claim}
\begin{proof}
We choose a Lipschitz function
\begin{subequations}
\begin{equation}\label{eq:cutoff-profile}
\chi_0(s)=
\begin{cases}
1,&0\le s\le1,\\
3-2s,&1<s<3/2,\\
0,&s\ge3/2.
\end{cases}
\end{equation}
Using $d_t$, we define the cutoff function
\begin{equation}\label{eq:distance-cutoff}
\xi(y)=\chi_0\left(\frac{d_t(x,y)}{R}\right).
\end{equation}
Clearly,
\begin{equation}\label{eq:cutoff-support}
0\le\xi\le1,\quad
\xi\equiv1\quad\text{on }D,\quad
\operatorname{supp}\xi
\subset\overline{D_t(x,3R/2)}
\subset 2D.
\end{equation}
Since the distance function is \(1\)-Lipschitz with respect to \(\widehat B_t\), we have almost everywhere
$
|\nabla^{\mathrm{Riem}} d_t(x,\cdot)|_{\widehat B_t}\le1.
$
Consequently,
$
|\nabla^{\mathrm{Riem}}\xi|_{\widehat B_t}\le\frac2R.
$
Finally, using equation \eqref{eq:rescaled-gradient},
we obtain
\begin{align}\label{sec2.3pxi}
|\partial\xi|_{B_t}^2
\le\frac{2}{R^2t}
=\frac{C_R}{t}.
\end{align}
\end{subequations}

We put
$
 b=\varphi-\psi_t$ and 
 $\Theta=\omega^{j-1}\wedge B_t^{n-j}, 1\le j\le n.
$
Recall that
\begin{subequations}
\begin{equation}\label{eq:potential-difference}
dd^cb=dd^c(\varphi-\psi_t)=\omega-B_t.
\end{equation}
Since both \(\omega\) and \(B_t\) are K\"ahler forms,
$
d\Theta=0.
$

We set
\begin{align*}
 Y&=\int_{2D}\xi^{k-2}B_t\wedge\Theta ,\quad E_\xi:=\int_{2D}\xi^k db\wedge d^cb\wedge\Theta,\quad 2\le k\le2n.
\end{align*}
From \eqref{sec2.3pxi},
\begin{equation}\label{eq:cutoff-form}
d\xi\wedge d^c\xi
=\sqrt{-1}\partial\xi\wedge\bar\partial\xi
\le|\partial\xi|_{B_t}^2B_t\le\frac{C_R}{t}B_t.
\end{equation}
Since \(\Theta\geq 0\), we obtain
\begin{align}\label{sec2.3gradienxi}
\int_{2D}\xi^{k-2}d\xi\wedge d^c\xi\wedge\Theta
&\le\frac{C_R}{t}
\int_{2D}\xi^{k-2}B_t\wedge\Theta
=\frac{C_R}{t}Y.
\end{align}
\end{subequations}

We compute the identity
\[
\begin{aligned}
X:=\int_{2D}\xi^k\omega\wedge\Theta
=\int_{2D}\xi^k B_t\wedge\Theta
+\int_{2D}\xi^k dd^cb\wedge\Theta.
\end{aligned}
\]
Since \(\xi\) is compactly supported in \(2D\), Stokes' theorem gives
\[
\begin{aligned}
0
=\int_{2D}d(\xi^k d^cb\wedge\Theta)
=k\int_{2D}\xi^{k-1}d\xi\wedge d^cb\wedge\Theta
+\int_{2D}\xi^k dd^cb\wedge\Theta.
\end{aligned}
\]
Consequently,
\begin{align}\label{sec2.3X}
X=\int_{2D}\xi^k B_t\wedge\Theta
-k\int_{2D}\xi^{k-1}d\xi\wedge d^cb\wedge\Theta.
\end{align}
Writing \(\xi^{k-1}=\xi^{(k-2)/2}\xi^{k/2}\) and applying
Cauchy--Schwarz with respect to \(\Theta\), we obtain
\[
\begin{aligned}
\left|\int_{2D}\xi^{k-1}
d\xi\wedge d^cb\wedge\Theta\right|^2
\le
\left(\int_{2D}\xi^{k-2}
d\xi\wedge d^c\xi\wedge\Theta\right)
\times
\left(\int_{2D}\xi^k
db\wedge d^cb\wedge\Theta\right)
\le C_R^2 (YE_\xi/t).
\end{aligned}
\]
Moreover, since \(0\le\xi\le1\),
$
\int_{2D}\xi^k B_t\wedge\Theta
\le\int_{2D}\xi^{k-2}B_t\wedge\Theta
=Y.
$
Substituting into \eqref{sec2.3X}, 
\begin{align}\label{sec2.3Xestimate}
X\le Y+C_R(YE_\xi/t)^{1/2}.
\end{align}

Similarly, applying Stokes' theorem to \(\xi^k b\,d^cb\wedge\Theta\), 
\[
\begin{aligned}
0
=\int_{2D}d(\xi^k b\,d^cb\wedge\Theta)
=k\int_{2D}\xi^{k-1}b\,d\xi\wedge d^cb\wedge\Theta
+\int_{2D}\xi^k db\wedge d^cb\wedge\Theta
+\int_{2D}\xi^k b\,dd^cb\wedge\Theta.
\end{aligned}
\]
By substituting \(dd^cb=\omega-B_t\), 
\[
\begin{aligned}
E_\xi=\int_{2D}\xi^k db\wedge d^cb\wedge\Theta
&=-\int_{2D}\xi^k b(\omega-B_t)\wedge\Theta
-k\int_{2D}\xi^{k-1}b\,d\xi\wedge d^cb\wedge\Theta.
\end{aligned}
\]
For the first term, the bound \(\|b\|_\infty\le Ct\) from \eqref{lem3.2F} gives
\[
\begin{aligned}
&\left|\int_{2D}\xi^k b(\omega-B_t)\wedge\Theta\right|
\le\|b\|_\infty
\int_{2D}\xi^k(\omega+B_t)\wedge\Theta
\le Ct(X+Y).
\end{aligned}
\]
For the second term, Cauchy--Schwarz and \eqref{sec2.3gradienxi} give
\[
\begin{aligned}
\left|\int_{2D}\xi^{k-1}b\,d\xi\wedge d^cb\wedge\Theta\right|
&\le\|b\|_\infty
\left(\int_{2D}\xi^{k-2}
d\xi\wedge d^c\xi\wedge\Theta\right)^{1/2}E_\xi^{1/2}\\
&\le C_Rt\left(\frac{YE_\xi}{t}\right)^{1/2}
=C_R(tYE_\xi)^{1/2}.
\end{aligned}
\]
Combining these estimates yields
\begin{align}\label{sec2.3Eestimate}
E_\xi\le Ct(X+Y)+C_R(tYE_\xi)^{1/2}.
\end{align}
In both inequalities \eqref{sec2.3Xestimate} and \eqref{sec2.3Eestimate}, the factor \(k\) is absorbed into \(C_R\), since \(2\le k\le2n\).

The crucial point is the balance of powers of \(t\). The cutoff gradient contributes \(t^{-1/2}\), while the potential difference contributes \(t\). This ultimately allows us to obtain \(X\le C_RY\) independently of \(t\).
Absorbing half of \(E_\xi\) in \eqref{sec2.3Eestimate},
$
 E_\xi\le C_Rt(X+Y).
$
Substituting into \eqref{sec2.3Xestimate},
$
 X\le Y+C_R\sqrt{Y(X+Y)}
  \le \frac12 X+C_R'Y .
$
It follows that
\begin{align}\label{XCYR}
 X\le C_R Y .
\end{align}

For \(1\le j\le n\), put
\[
 A_0=\int_{2D}B_t^n,\quad
 A_\ell=\int_{2D}\xi^{2\ell}\omega^\ell\wedge B_t^{n-\ell},\quad 1\le\ell\le j.
\]
Apply the estimate \eqref{XCYR} with \(j\) replaced by \(\ell\) and
\(k=2\ell\). Since \(2\le 2\ell\le 2n\), the same constant works
for every \(\ell\). By the definitions of \(X,Y\) and \(\Theta\),
\[
 \begin{aligned}
 A_\ell
 \le C_R\int_{2D}\xi^{2\ell-2}
                  \omega^{\ell-1}\wedge B_t^{n-\ell+1}
 =C_RA_{\ell-1}.
 \end{aligned}
\]
The last step is \(A_1\le C_RA_0\), which is the only step when \(j=1\).
Since \(\xi=1\) on \(D\) by \eqref{eq:cutoff-support}, iteration gives
\[
 \int_D\omega^j\wedge B_t^{n-j}
 \le A_j\le C_R^j A_0.
\]
As \(j\le n\), we absorb \(C_R^j\) into a uniform constant.
Using \eqref{eq:normalized-aux-volume}, \eqref{sec3.3volumeratio}
and Claim~\ref{local volume doubling}, we obtain
\[
 \begin{aligned}
 \frac1V\int_D\omega^j\wedge B_t^{n-j}
 \le\frac{C_R}{V}\int_{2D}B_t^n
 =C_R\mu_t(2D)
 \le C_R\Lambda\,\nu(2D)
 \le C_R'\nu(D).
 \end{aligned}
\]
For \(j=0\), by \eqref{eq:normalized-aux-volume} and
\eqref{sec3.3volumeratio},
$
 \frac1V\int_D B_t^n=\mu_t(D)\le\Lambda\nu(D).
$
This proves Claim~\ref{eq:mixed}.
\end{proof}
\section{LCMA: construct distance barrier by complex geometry}\label{sec:hol}
We construct a distance barrier \(G_{t,q}\) and use it in
Section~\ref{sec:heat-comparison} to compare the volumes of unit balls
at different scales. The same heat estimates will give the ball
inclusion in Section~\ref{sec:iteration}. In Section~\ref{sec:entropy},
the lower bound \(G_{t,q}\ge d_t(q,\cdot)\) localizes the test function
\(w\) defined in \eqref{eq:median-truncation}, while the upper bound
on \(L_\omega G_{t,q}\) controls the barrier term in
\eqref{eq:median-subsolution}.

Recall from \eqref{eq:unit-volume} that \(V_t(q)=\nu(D_t(q,1))\).
\begin{proposition}\label{prop:localization}
There exist uniform constants \(t_*,r_*>0\), \(N_*\ge1\) and \(C_0\ge1\)
such that
\begin{subequations}
\begin{equation}\label{eq:comparevol}
 V_s(q)\ge C_0^{-1}\left(\frac{s}{t}\right)^{N_*} V_t(q)
 \qquad (0<s\le t\le t_*,\ q\in M).
\end{equation}
For each \(q\in M\) and \(0<t\le t_*\), the function \(G_{t,q}\)
constructed in Definition~\ref{Gtq} is smooth on a neighborhood of
\(\overline{B_{\omega_0}(q,r_*)}\) and satisfies
\begin{equation}\label{eq:barrier}
 \begin{aligned}
 &G_{t,q}\ge d_t(q,\cdot),\qquad
 G_{t,q}(q)\le C_0,\\
& dd^c G_{t,q}\le \frac{C_0}{t}\omega,\qquad
 L_\omega G_{t,q}\le \frac{C_0}{t}.
 \end{aligned}
\end{equation}
\end{subequations}
\end{proposition}

\begin{proof}
We first construct a probability density \(w_t\) on a coordinate ball
\(\Omega\). On a smaller ball \(\Omega_1\) containing \(q\), we seek the lower bound
\begin{equation}\label{eq:hol-target}
 w_t(q)\ge c\,V_t(q)^{-1},\qquad
 w_t(y)\le C e^{-d_t(q,y)}w_t(q)\quad (y\in\Omega_1).
\end{equation}
The variance estimate below gives concentration about the mean distance.
The main point of Step~5 is to bound this mean uniformly.
In Steps~1--6 we fix \(t\) and rescale a single metric \(B_t\) to prove
\eqref{eq:barrier}. In Step~7 we vary the metric and deduce
\eqref{eq:comparevol} from \eqref{eq:barrier}.

\subsection{Step 1. The rescaled metrics and the weighted minimizer.}
Fix \(q\in M\). From a fixed finite cover, choose concentric coordinate
balls \(q\in\Omega_0\Subset\Omega_1\Subset\Omega\) such that
\(\omega_0\) has a smooth potential \(Q\) on a neighborhood of \(\overline\Omega\).

The coordinate Lebesgue measure \(dL\) is the standard Euclidean volume measure in the chosen holomorphic coordinates.
By \eqref{eq:background-measure}, this measure satisfies
\begin{equation}\label{eq:hol-measures}
 c\,d\nu\le dL\le C\,d\nu\qquad\text{on }\Omega.
\end{equation}

\subsubsection{The \texorpdfstring{$2^j$}{j}-rescaled metrics.}
The distance bound in \eqref{sec3.3balls} gives
\[d_{\omega_0}(y,x)\le Ct^{\eta/2},\quad x\in\overline{D_t(y,1)}.\]
Thus we can choose \(r_*>0\) and \(0<t_*\le1\) uniformly so that
\begin{equation}\label{eq:hol-chart}
 \overline{B_{\omega_0}(q,r_*)}\subset\Omega_1,\qquad
 \overline{D_t(y,1)}\subset\Omega
 \quad (y\in\Omega_1,\ 0<t\le t_*).
\end{equation}

By \eqref{eq:implicit}, the local potentials satisfy
\begin{equation}\label{eq:hol-potential}
 dd^c Q=\omega_0,\qquad U=Q+\psi_t,\qquad dd^cU=B_t.
\end{equation}
For each integer \(j\ge0\), rescale the metric in \eqref{eq:rescaled-geometry}
and use \eqref{eq:hol-potential} to define
\begin{equation}\label{eq:hol-scales}
 \begin{aligned}
 &g_j=2^j\widehat B_t=\frac{2^j}{t}B_t,\quad
 r_j(y)=d_{g_j}(q,y)=2^{j/2}d_t(q,y),\\
& V_j^*=\nu\{r_j<1\}=\nu\big(D_t(q,2^{-j/2})\big),\\
& \Phi_j=\frac{2^j}{c_0t}U,\quad
 dd^c\Phi_j=\frac{1}{c_0}g_j .
 \end{aligned}
\end{equation}
Here \(c_0>0\) will be fixed in Step~3. 

The dyadic rescaling is chosen so that
$\Phi_{j+1}=2\Phi_j$, which allows us to compare
$I_j(b/2)$ with $I_{j+1}(b)$ through the square-root
estimate in Claim~\ref{eq:root}. This comparison is
the basis of the backward iteration in Step~5.
Also, it ensures that
the curvature identity $dd^c\Phi_j=c_0^{-1}g_j$
is uniform in $j$.

Constant rescaling
preserves the Ricci form and the normalized volume measure. Hence
\eqref{sec3.3Ric bt}, \eqref{eq:normalized-aux-volume} and
\eqref{eq:hol-scales} give
\begin{equation}\label{eq:hol-geometry}
 \begin{aligned}
  \Ric(g_j)=\Ric(B_t)\ge-C2^{-j}g_j,\quad
  \frac{dV_{g_j}}{\operatorname{Vol}_{g_j}(M)}=e^{f_t}d\nu .
 \end{aligned}
\end{equation}
By \eqref{eq:unit-volume} and \eqref{eq:hol-scales}, \(V_0^*=V_t(q)\)
and the balls defining \(V_j^*\) are nested.

The Ricci bounds in
\eqref{eq:ricci-model} and \eqref{eq:hol-geometry} allow us to apply
Bishop--Gromov comparison to \(g_0\) at radii \(2^{-j/2}\) and \(1\),
and to \(g_j\) at radii \(1\) and \(R\). Passing to \(\nu\) by
\eqref{sec3.3volumeratio}, we obtain
\begin{equation}\label{eq:hol-volumes}
 \begin{aligned}
  V_{j+1}^*\le V_j^*,\qquad
  V_j^*\ge c\,2^{-nj}V_t(q),\qquad
  \nu\{r_j<R\}\le Ce^{AR}V_j^*\qquad (R\ge1).
 \end{aligned}
\end{equation}
Fix \(A\ge1\) large enough to serve also as the exponent in both
exponential bounds in Claim~\ref{eq:growth}.

\subsubsection{The weighted minimizer and the weighted \texorpdfstring{\(b\)}{b}-Bergman kernel.}
Let \(\mathcal O(\Omega)\) denote the space of all holomorphic functions on \(\Omega\), namely
\[
\mathcal O(\Omega)
=\left\{h\in C^\infty(\Omega,\mathbb C):
\bar\partial h=0\right\}.
\]
For \(0<b\le1/2\), we consider the weighted extremal problem
\begin{equation}\label{eq:hol-infimum}
 I_j(b)=\inf_{\substack{h\in\mathcal O(\Omega)\\ h(q)=1}}
             \int_\Omega |h|^b e^{-\Phi_j}\,dL.
\end{equation}
\begin{claim}
The infimum in \eqref{eq:hol-infimum} is attained by a minimizer \(h\) with \(h(q)=1\).
\end{claim}
\begin{proof}
Let \(\{h_\ell\}\) be a minimizing sequence. Since \(h\equiv1\) is admissible, we have \(I_j(b)<\infty\). Thus we may assume
\[
\int_\Omega |h_\ell|^b e^{-\Phi_j}\,dL
\le I_j(b)+1.
\]
For fixed \(j,t\), the function \(\Phi_j\) is smooth on a neighborhood of \(\overline\Omega\). Hence
\[
\begin{aligned}
\int_\Omega |h_\ell|^b\,dL
\le e^{\sup_\Omega\Phi_j}
\int_\Omega |h_\ell|^b e^{-\Phi_j}\,dL
\le e^{\sup_\Omega\Phi_j}(I_j(b)+1).
\end{aligned}
\]

For any \(K\Subset\Omega\), put
$
r=\frac12\operatorname{dist}_{\mathbb C^n}
(K,\partial\Omega)>0.
$
Then
$B_{\mathbb C^n}(x,r)\subset\Omega$
for all $x\in K.$
Since \(h_\ell\) is holomorphic, \(|h_\ell|^b\) is plurisubharmonic for every \(b>0\). The submean inequality gives
\[
\begin{aligned}
|h_\ell(x)|^b
\le\frac{1}{|B_{\mathbb C^n}(x,r)|}
\int_{B_{\mathbb C^n}(x,r)}|h_\ell|^b\,dL
\le\frac{C_n}{r^{2n}}
\int_\Omega |h_\ell|^b\,dL
\le\frac{C_n}{r^{2n}}
e^{\sup_\Omega\Phi_j}(I_j(b)+1).
\end{aligned}
\]
Consequently,
$
\sup_\ell\sup_K|h_\ell|
\le C(K,j,t,b)<\infty.
$
By Montel's theorem, after passing to a subsequence, we have
\[
h_\ell\longrightarrow h
\quad\text{locally uniformly in }\Omega,\qquad
h\in\mathcal O(\Omega),\qquad h(q)=1.
\]
Fatou's lemma gives
\[
\begin{aligned}
I_j(b)
\le\int_\Omega |h|^b e^{-\Phi_j}\,dL
\le\liminf_{\ell\to\infty}
\int_\Omega |h_\ell|^b e^{-\Phi_j}\,dL
=I_j(b).
\end{aligned}
\]
Thus \(h\) is a minimizer.
\end{proof}
\begin{remark}
Recall that for every \(p>0\), the weighted \(p\)-Bergman kernel is defined by
\[
B_{\Omega,p}(q;e^{-\Phi})
=
\sup_{f\in\mathcal O(\Omega)}
\left\{
|f(q)|^p:
\int_\Omega |f|^pe^{-\Phi}\,dL\leq1
\right\}.
\] By homogeneity,
\[
\begin{aligned}
B_{\Omega,b}(q;e^{-\Phi_j})
=\sup_{f(q)\neq0}
\frac{|f(q)|^b}
{\displaystyle\int_\Omega|f|^be^{-\Phi_j}\,dL}
=\sup_{h(q)=1}
\frac{1}{\displaystyle\int_\Omega|h|^be^{-\Phi_j}\,dL}
=\frac1{I_j(b)}.
\end{aligned}
\]
Here and below the suprema of quotients are taken over holomorphic
functions for which the denominator is finite and positive.
Thus \(I_j(b)^{-1/b}h\) attains the supremum in the unit ball
defining \(B_{\Omega,b}(q;e^{-\Phi_j})\).
\end{remark}
Since \(h(q)=1\), we have \(I_j(b)>0\).
We normalize the integrand in \eqref{eq:hol-infimum} to obtain the
probability measure \(\vartheta\) given by
\begin{equation}\label{eq:hol-density}
 \begin{aligned}
 w=w_{j,b}=\frac{|h|^b e^{-\Phi_j}}{I_j(b)},\qquad
  d\vartheta=w\,dL,\qquad
  \vartheta(z)=\int_\Omega z\,d\vartheta,\qquad \vartheta(1)=1 .
 \end{aligned}
\end{equation}

\begin{definition}\label{weighted Bergman}
We define the weighted \(b\)-Bergman density
\[
\rho_{j,b}(q):=
\sup_{h\in\mathcal O(\Omega)\setminus\{0\}}
\frac{|h(q)|^be^{-\Phi_j(q)}}
{\displaystyle\int_\Omega|h|^be^{-\Phi_j}\,dL}.
\]
By \eqref{eq:hol-infimum}, we have
$
\rho_{j,b}(q)=\frac{e^{-\Phi_j(q)}}{I_j(b)}
=w_{j,b}(q).
$
\end{definition}

\begin{remark}
Since \(h\) is holomorphic and
$
h(q)=1,
$
it is not identically zero. Consequently, its zero set
$
Z(h)=\{x\in\Omega:h(x)=0\}
$
is a proper complex analytic subset of \(\Omega\), hence has Lebesgue measure zero. By \eqref{eq:hol-density},
$
\vartheta(Z(h))=0.
$
\end{remark}
\subsection{Step 2. The weighted Poincar\'e inequality and H\"ormander's \texorpdfstring{\(L^2\)}{L2} estimate.}
For real \(z\in L^2(\vartheta)\), write
\[
 \operatorname{Var}_\vartheta z
 :=\vartheta\big((z-\vartheta(z))^2\big)
 =\vartheta(z^2)-\vartheta(z)^2.
\]

\begin{lemma}\label{eq:hol-var}
For every real-valued Lipschitz function \(z\) on \(\Omega\) and
\(0<b\le 1/2\), we have
\[
 \operatorname{Var}_\vartheta z
 \le 3c_0\int_\Omega |\bar\partial z|_{g_j}^2\,d\vartheta .
\]
\end{lemma}

\begin{proof}
Let \(h\) be the minimizer in \eqref{eq:hol-infimum} used to define
\(\vartheta\) in \eqref{eq:hol-density}.
We use H\"ormander's estimate to approximate \(z\) in \(L^2(\vartheta)\)
by a quotient \(k/h\) with \(k\) holomorphic. Since \(z\) is real, we have
\[
 \|\operatorname{Im}(k/h)\|_{L^2(\vartheta)}
 \le \|z-k/h\|_{L^2(\vartheta)}.
\]
We first use the second variation of \eqref{eq:hol-infimum} to
control the variance of its real part.

\subsubsection{The second variation of the weighted extremal problem.}
Fix \(k\in\mathcal O(\Omega)\) with \(k(q)=0\) and suppose that
\begin{equation}\label{eq:hol-quotient}
 v=\frac{k}{h}=v_1+\sqrt{-1}\,v_2\in L^2(\vartheta),
 \qquad v_1,v_2\ \text{real}.
\end{equation}
We take all quotients by \(h\) on \(\Omega\setminus Z(h)\), which has
full \(\vartheta\)-measure.

\begin{claim}
For every \(s\in\mathbb R\), the function \(h+sk\) is admissible in
\eqref{eq:hol-infimum} and
\begin{equation}\label{eq:hol-variation}
 F(s):=\vartheta\big(|1+sv|^b\big)
 =\frac{1}{I_j(b)}\int_\Omega |h+sk|^b e^{-\Phi_j}\,dL
 \ge F(0)=1 .
\end{equation}
\end{claim}
\begin{proof}
We have \((h+sk)(q)=1\). Since \(\vartheta\) is a probability measure,
\[\vartheta(|v|^b)\le\vartheta(|v|^2)^{b/2}<\infty.\]
Thus \(|1+sv|^b\le 1+|s|^b|v|^b\) is integrable.
Now \eqref{eq:hol-variation} follows from \eqref{eq:hol-density}
and the minimality of \(h\).
\end{proof}

\begin{claim}
For \(\zeta=x+\sqrt{-1}\,y\), we have
\begin{subequations}
\begin{align}
& |1+\zeta|^b
 =1+bx+\frac b2\big(y^2-(1-b)x^2\big)+o(|\zeta|^2)
       &&(\zeta\to0),\label{eq:hol-taylor}\\
& \big||1+\zeta|^b-1-bx\big|
 \le C_b|\zeta|^2 &&(\zeta\in\mathbb C).\label{eq:hol-remainder}
\end{align}
\end{subequations}
\end{claim}
\begin{proof}
A Taylor expansion of \((1+2x+x^2+y^2)^{b/2}\) at the origin gives
\eqref{eq:hol-taylor} and the bound \eqref{eq:hol-remainder} on
\(|\zeta|\le 1/2\). For \(|\zeta|\ge 1/2\), the left-hand side of
\eqref{eq:hol-remainder} is at most \[2+(1+b)|\zeta|\le C_b|\zeta|^2.\]
\end{proof}

\begin{claim}\label{eq:hol-moments}
For \(v\) as in \eqref{eq:hol-quotient},
\[
 \vartheta(v)=0,\qquad
 (1-b)\vartheta(v_1^2)\le\vartheta(v_2^2).
\]
\end{claim}
\begin{proof}
By \eqref{eq:hol-remainder}, the difference quotient
\[
| \frac{|1+sv|^b-1-bsv_1}{s^2}|\leq C_b|v|^2\in L^1(\vartheta).
\]
Hence by \eqref{eq:hol-taylor} and dominated convergence,
\begin{equation}\label{claim3.50}
 0\le F(s)-F(0)
 =bs\,\vartheta(v_1)
 +\frac{bs^2}{2}\big(\vartheta(v_2^2)-(1-b)\vartheta(v_1^2)\big)
 +o(s^2).
\end{equation}
Dividing by \(s\) and taking the limits, \(\vartheta(v_1)=0\).
Replacing \(k\) by \(\sqrt{-1}\,k\) gives \(\vartheta(v_2)=0\).
Dividing \eqref{claim3.50} by \(bs^2/2\) and letting \(s\to0\),
we have the asserted inequality.
\end{proof}

\subsubsection{Variance comparison for holomorphic quotients.}
\begin{claim}\label{eq:hol-variance-ratio}
For every \(k\in\mathcal O(\Omega)\) with \(k/h\in L^2(\vartheta)\),
\begin{subequations}
\begin{align}
 \vartheta(k/h)&=k(q),\label{eq:hol-mean-quotient}\\
 \operatorname{Var}_\vartheta\operatorname{Re}(k/h)
 &\le\frac{1}{1-b}\operatorname{Var}_\vartheta\operatorname{Im}(k/h)
 \le 2\operatorname{Var}_\vartheta\operatorname{Im}(k/h).
 \label{eq:hol-real-imag-variance}
\end{align}
\end{subequations}
\end{claim}
\begin{proof}
Since \(h(q)=1\), the function \(k-k(q)h\) vanishes at \(q\).
Apply Claim~\ref{eq:hol-moments} to \(v=k/h-k(q)\).
The identity \(\vartheta(v)=0\) gives \eqref{eq:hol-mean-quotient},
so \(\vartheta(v_1^2)\) and \(\vartheta(v_2^2)\) are the two variances
in \eqref{eq:hol-real-imag-variance}. The comparison follows since
\(1-b\ge 1/2\).
\end{proof}

\subsubsection{Holomorphic approximation and the Poincar\'e inequality.}
In the coordinates on \(\Omega\), set
\begin{equation}\label{eq:hol-weight}
 \tau=d\zeta^1\wedge\cdots\wedge d\zeta^n,\qquad
 \Psi=\Phi_j+\left(1-\frac b2\right)\log|h|^2 .
\end{equation}

\begin{claim}\label{eq:hol-curvature}
The weight \(\Psi\) is locally integrable and satisfies
\(dd^c\Psi\ge c_0^{-1}g_j\) in the sense of currents.
\end{claim}
\begin{proof}
Since \(h\) is holomorphic and \(h(q)=1\), the function \(\log|h|^2\)
is plurisubharmonic and locally integrable. The claim follows from
\eqref{eq:hol-scales} and \(1-b/2>0\).
\end{proof}

We use H\"ormander's estimate for singular metrics in degree \((n,1)\).
\begin{theorem}[{Demailly \cite[Corollary~5.3]{Dem}}]\label{thm:dem-l2}
Let \((X,\chi)\) be a weakly pseudoconvex K\"ahler manifold of
dimension \(n\). Let \(H\) be a singular Hermitian metric on a
holomorphic line bundle with locally integrable weights.
Suppose \(\sqrt{-1}\Theta_H\ge\delta\chi\) in the sense of currents
for some \(\delta>0\). For every square-integrable,
\(\bar\partial\)-closed bundle-valued \((n,1)\)-form \(\alpha\),
there exists a bundle-valued \((n,0)\)-form \(\beta\) satisfying
\[
 \bar\partial\beta=\alpha,\qquad
 \int_X|\beta|_{\chi,H}^2\,dV_\chi
 \le\delta^{-1}\int_X|\alpha|_{\chi,H}^2\,dV_\chi .
\]
\end{theorem}

The coordinate ball \(\Omega\) is weakly pseudoconvex. On the trivial
line bundle, we take the squared norm \(H=e^{-\Psi}\), so that
\(2\varphi=\Psi\) in the notation of \cite[Corollary~5.3]{Dem}.
By Claim~\ref{eq:hol-curvature},
\begin{equation}\label{thm3.7c0}
 \sqrt{-1}\Theta_H=dd^c\Psi\ge c_0^{-1}g_j .
\end{equation}
For a real-valued Lipschitz function \(z\), put
\begin{equation}\label{thm3.7alpha}
 \alpha=\bar\partial(hz\tau)=h\,\bar\partial z\wedge\tau .
\end{equation}
This form is \(\bar\partial\)-closed in the sense of distributions.
The coordinate volume form satisfies
\begin{equation}\label{eq:hol-cancellation}
 |\tau|_{g_j}^2\,dV_{g_j}=c_n\,dL .
\end{equation}
Thus for an \((n,0)\)-form
\begin{equation}\label{thm3.7beta}
 \beta=\widetilde u\,\tau ,
\end{equation}
we have \(|\beta|_{g_j,H}^2\,dV_{g_j}=c_n|\widetilde u|^2 e^{-\Psi}\,dL\).
The choice of \(\Psi\) in \eqref{eq:hol-weight} gives
\begin{equation}\label{eq:hol-weight-bound}
 |h|^2e^{-\Psi}\,dL=|h|^b e^{-\Phi_j}\,dL
 =I_j(b)\,d\vartheta \qquad\text{almost everywhere}.
\end{equation}

\begin{claim}\label{eq:hol-hormander}
There exists \(\widetilde u\) satisfying
\begin{equation}\label{thm3.7equation}
 \bar\partial\widetilde u=h\,\bar\partial z
\end{equation}
in the sense of distributions and
\begin{equation}\label{eq:hol-limit}
 \int_\Omega|\widetilde u|^2e^{-\Psi}\,dL
 \le c_0 I_j(b)\,\vartheta\big(|\bar\partial z|_{g_j}^2\big).
\end{equation}
\end{claim}
\begin{proof}
By \eqref{thm3.7alpha}, \eqref{eq:hol-cancellation} and
\eqref{eq:hol-weight-bound},
\[
 \int_\Omega|\alpha|_{g_j,H}^2\,dV_{g_j}
 =c_n\int_\Omega |\bar\partial z|_{g_j}^2 |h|^2e^{-\Psi}\,dL
 =c_n I_j(b)\,\vartheta\big(|\bar\partial z|_{g_j}^2\big)<\infty .
\]
By \eqref{thm3.7c0}, we apply Theorem~\ref{thm:dem-l2} with
\(\chi=g_j\) and \(\delta=c_0^{-1}\). Writing the solution as in
\eqref{thm3.7beta}, we get \eqref{thm3.7equation} and also \eqref{eq:hol-limit}.
\end{proof}

\begin{claim}
The function \(k=hz-\widetilde u\) is holomorphic, \(k/h\in L^2(\vartheta)\),
and
\begin{equation}\label{eq:hol-approximation}
 \vartheta\left(\left|z-\frac{k}{h}\right|^2\right)
 \le c_0\,\vartheta\big(|\bar\partial z|_{g_j}^2\big).
\end{equation}
\end{claim}
\begin{proof}
Since \(\Psi\) is locally bounded above, \eqref{eq:hol-limit} gives
\(\widetilde u\in L^2_{\mathrm{loc}}(\Omega)\).
By \eqref{thm3.7equation}, \(\bar\partial k=0\) distributionally,
so \(k\) admits a holomorphic representative. Since
\(\widetilde u=h(z-k/h)\) almost everywhere, inserting \eqref{eq:hol-weight-bound}, the left-hand side of \eqref{eq:hol-limit} is
\(I_j(b)\,\vartheta(|z-k/h|^2)\). Dividing by \(I_j(b)>0\) gives
\eqref{eq:hol-approximation}.
As \(z\) is bounded, \(k/h\in L^2(\vartheta)\).
\end{proof}

To conclude, write \(k/h=a+\sqrt{-1}\,c\) with \(a,c\) real.
Since \(z\) is real,
\begin{equation}\label{eq:hol-imaginary}
 \vartheta\left(\left|z-\frac{k}{h}\right|^2\right)
 =\vartheta\big((z-a)^2\big)+\vartheta(c^2),
 \qquad \operatorname{Var}_\vartheta c\le\vartheta(c^2).
\end{equation}
By the triangle inequality in \(L^2(\vartheta)\) and
\eqref{eq:hol-real-imag-variance},
\[
 \sqrt{\operatorname{Var}_\vartheta z}
 \le\sqrt{\operatorname{Var}_\vartheta(z-a)}
    +\sqrt{\operatorname{Var}_\vartheta a}
 \le\sqrt{\vartheta\big((z-a)^2\big)}+\sqrt{2\vartheta(c^2)} .
\]
Squaring and applying Cauchy--Schwarz, \eqref{eq:hol-imaginary} and
\eqref{eq:hol-approximation}, we obtain
\[
 \operatorname{Var}_\vartheta z
 \le 3\vartheta\left(\left|z-\frac{k}{h}\right|^2\right)
 \le 3c_0\,\vartheta\big(|\bar\partial z|_{g_j}^2\big).
\]
\end{proof}

\subsection{Step 3. Exponential concentration of the distance.}
The following estimate is a weighted version of the
exponential concentration inequality of Gromov and Milman
\cite[Theorem~4.1]{GromovMilman1983}.
We deduce it  for the
distance function from the weighted Poincar\'e inequality in
Lemma~\ref{eq:hol-var}, following the argument of
\cite[proof of Theorem~2.1]{Ledoux2004}
to the weighted measure \(\vartheta\).

With \(A\) as in \eqref{eq:hol-volumes} and Claim~\ref{eq:growth}, we choose
\begin{equation}\label{eq:hol-constants}
 \begin{aligned}
  D=2A+2,\quad
  c_0=\frac{1}{2D^2}.
 \end{aligned}
\end{equation}

\begin{claim}\label{clm:hol-concentration}
For \(j\ge0\) and \(0<b\le1/2\), let \(m_{j,b}:=\vartheta(r_j)=\int_\Omega r_j\,d\vartheta\),
where \(r_j\) and \(\vartheta\) are defined in \eqref{eq:hol-scales}
and \eqref{eq:hol-density}. Then
\begin{align*}
&\text{Laplace transform estimate: }&&\vartheta\big(e^{a(r_j-m_{j,b})}\big)\le e^{c_0a^2} \quad (|a|\le D),\\
 &\text{Exponential integrability of the centered distance: }&&\vartheta\big(e^{D|r_j-m_{j,b}|}\big)\le 2\sqrt e .
\end{align*}
\end{claim}
\begin{proof}
For \(a\in\mathbb R\), write
\begin{equation}\label{eq:hol-mgf}
 r=r_j,\qquad m=m_{j,b},\qquad
 \mathcal L(a)=\vartheta\big(e^{a(r-m)}\big).
\end{equation}
For each fixed metric, \(r\) is bounded and \(1\)-Lipschitz.
Applying \eqref{eq:rescaled-gradient} to the real function \(r\) and
rescaling by \eqref{eq:hol-scales} gives
\begin{equation}\label{eq:hol-gradient}
 |\bar\partial r|_{g_j}^2=\tfrac12|\nabla^{\mathrm{Riem}} r|_{g_j}^2\le\tfrac12
 \quad\text{almost everywhere}.
\end{equation}

For \(z=e^{a(r-m)/2}\), \eqref{eq:hol-gradient} gives
\[
 |\bar\partial z|_{g_j}^2
 =\frac{a^2}{4}z^2|\bar\partial r|_{g_j}^2
 \le\frac{a^2}{8}z^2 .
\]
Since \(\vartheta(z^2)=\mathcal L(a)\) and
\(\vartheta(z)=\mathcal L(a/2)\), Lemma~\ref{eq:hol-var} yields
\begin{equation}\label{eq:hol-recursion}
 \begin{aligned}
  \mathcal L(a)-\mathcal L(a/2)^2
  &\le 3c_0\,\vartheta\big(|\bar\partial z|_{g_j}^2\big)
   \le \tfrac38 c_0a^2\mathcal L(a),\\
  \big(1-\tfrac38 c_0a^2\big)\mathcal L(a)
  &\le \mathcal L(a/2)^2 .
 \end{aligned}
\end{equation}
Since \(r\) is bounded and \(\vartheta(r-m)=0\), \eqref{eq:hol-mgf} gives
\(\mathcal L(u)=1+O(u^2)\) as \(u\to0\). Hence
\begin{equation}\label{eq:hol-mgf-limit}
 \lim_{l\to\infty}2^l\log \mathcal L(2^{-l}a)=0 .
\end{equation}

For \(|a|\le D\), \eqref{eq:hol-constants} gives
\(\tfrac38 c_0a^2\le 3/16<1/4\). Since
\(-\log(1-x)\le x/(1-x)\le 4x/3\) for \(0\le x\le1/4\),
taking logarithms in \eqref{eq:hol-recursion}, we get
\[
 \log\mathcal L(a)\le 2\log\mathcal L(a/2)+\tfrac12 c_0a^2 .
\]
Iterating and using \eqref{eq:hol-mgf-limit}, we obtain
\begin{equation}\label{eq:hol-log-mgf}
 \log\mathcal L(a)
 \le \frac{c_0a^2}{2}\sum_{l=0}^\infty 2^{-l}
 =c_0a^2\le\frac12
 \qquad (|a|\le D).
\end{equation}
In particular, \(\mathcal L(D),\mathcal L(-D)\le\sqrt e\), and hence
$
 \vartheta\big(e^{D|r-m|}\big)
 \le \mathcal L(D)+\mathcal L(-D)\le 2\sqrt e .
$
\end{proof}

\subsection{Step 4. The integral estimate and the mean value inequality of Li--Schoen.}
We first derive the upper bound of the density $w$ in \eqref{eq:hol-density}.
Regularize it by setting
\begin{equation}\label{eq:hol-regularization}
 w_\varepsilon=\frac{(|h|^2+\varepsilon)^{b/2}e^{-\Phi_j}}{I_j(b)} .
\end{equation}
We record the pointwise identity
\begin{equation}\label{plurisubharmonicity}
 dd^c\log(|h|^2+\varepsilon)
 =\frac{\varepsilon\sqrt{-1}\,\partial h\wedge\bar\partial\bar h}
        {(|h|^2+\varepsilon)^2}\ge0
 \qquad(\varepsilon>0).
\end{equation}
By \eqref{eq:hol-regularization}, \eqref{eq:hol-scales} and the
plurisubharmonicity \eqref{plurisubharmonicity} of \(\log(|h|^2+\varepsilon)\), we have
\begin{equation}\label{eq:hol-subsolution}
 \begin{aligned}
  dd^c\log w_\varepsilon\ge-\frac{1}{c_0}g_j,\quad
  \Delta_{g_j}w_\varepsilon\ge-\frac{n}{c_0}w_\varepsilon .
 \end{aligned}
\end{equation}

We recall the mean value inequality of Li and Schoen, including the
geometric hypotheses of \cite[Theorem~1.1]{LS}.

\begin{theorem}[{Li--Schoen, \cite[Theorem~2.1]{LS}}]
\label{thm:li-schoen}
Let \((\mathcal N,g)\) be a compact connected Riemannian manifold of
real dimension \(2n+1\), possibly with boundary. Suppose that for some
\(\kappa\ge0\),
\[
 \Ric_g\ge -2n\kappa g.
\]
Fix \(x_0\in\mathcal N\) and \(R>0\). Assume that
\[
 \begin{cases}
 \operatorname{diam}_g(\mathcal N)\ge 2R,
    &\text{if }\partial\mathcal N=\varnothing,\\
 d_g(x_0,\partial\mathcal N)\ge 5R,
    &\text{if }\partial\mathcal N\ne\varnothing.
 \end{cases}
\]
For each \(0<p\le2\) there exists a constant \(C=C(2n+1,p)\) such that
every nonnegative subharmonic function \(v\) on \(B_g(x_0,R)\) satisfies
\[
 \sup_{B_g(x_0,(1-\tau)R)} v^p
 \le
 \frac{\tau^{-C(1+\sqrt{\kappa}\,R)}}{\operatorname{Vol}_g(B_g(x_0,R))}
 \int_{B_g(x_0,R)} v^p\,dV_g
\]
for all \(0<\tau<1/2\).
\end{theorem}

\begin{claim}\label{eq:hol-mean}
Fix \(0<t\le t_*\), \(j\ge0\) and \(y\in\Omega_1\).
Let \(W\) be a smooth positive function on \(\Omega\) satisfying
\[
 dd^c\log W\ge-\frac{2}{c_0}g_j .
\]
Then
\[
 W(y)\le\frac{M_D}{\nu(B_{g_j}(y,1))}
             \int_{B_{g_j}(y,1)}W\,dL ,
\]
where \(M_D\ge1\) is uniform. The same estimate holds for the density
\(w\) in \eqref{eq:hol-density}.
\end{claim}
\begin{proof}
Taking the \(g_j\)-trace gives
\[
 \begin{aligned}
 \Delta_{g_j}W
 =W\big(\Delta_{g_j}\log W+|\partial\log W|_{g_j}^2\big)
 \ge-\frac{2n}{c_0}W .
 \end{aligned}
\]

In order to deal with the linear term $-\frac{2n}{c_0}W$, we introduce
\(\widetilde M=M\times[-6,6]\) with the product metric
\(\widetilde g_j=g_j+da^2\). Write \(\mathcal B_r=B_{g_j}(y,r)\) and
\(\widetilde{\mathcal B}=B_{\widetilde g_j}((y,0),1)\).
By \eqref{eq:hol-scales} and \eqref{eq:hol-chart},
\(\overline{\mathcal B_1}\subset\Omega\). Hence the function
\begin{equation}\label{eq:hol-product}
 v(x,a)=e^{\sqrt{4n/c_0}\,a}W(x)
\end{equation}
is smooth and positive on a neighborhood of \(\overline{\widetilde{\mathcal B}}\).
By \eqref{eq:laplacians} and the preceding Laplacian bound,
\[
 \Delta_{\mathrm{Riem},\widetilde g_j}v
 =e^{\sqrt{4n/c_0}\,a}
 \left(2\Delta_{g_j}W+\frac{4n}{c_0}W\right)
 \ge0.
\]

The product has real dimension \(2n+1\). By \eqref{eq:hol-geometry}
and the flatness of the interval, its Ricci curvature is bounded below
by \(-2n\kappa\widetilde g_j\) for a uniform \(\kappa\ge0\). Moreover,
\[
 d_{\widetilde g_j}\big((y,0),\partial\widetilde M\big)=6>5.
\]
We may therefore apply Theorem~\ref{thm:li-schoen} to
\eqref{eq:hol-product} with \(R=1\), \(p=1\) and \(\tau=1/4\).
Since
\[
 \mathcal B_{1/2}\times(-1/2,1/2)\subset\widetilde{\mathcal B}
 \subset \mathcal B_1\times(-1,1),
\]
the inner inclusion bounds the volume from below and the outer
inclusion bounds the integral from above. Thus
\[
 \begin{aligned}
 W(y)=v(y,0)
 \le\frac{C}{\operatorname{Vol}_{\widetilde g_j}(\widetilde{\mathcal B})}
       \int_{\widetilde{\mathcal B}}v\,dV_{\widetilde g_j}
 \le\frac{2C e^{\sqrt{4n/c_0}}}{\operatorname{Vol}_{g_j}(\mathcal B_{1/2})}
       \int_{\mathcal B_1}W\,dV_{g_j}.
 \end{aligned}
\]

By \eqref{eq:hol-scales}, the \(d_t\)-radii of \(\mathcal B_{1/2}\) and \(\mathcal B_1\)
are \(2^{-1-j/2}\) and \(2^{-j/2}\), respectively. The model ratio
in \eqref{eq:doubling-ratio} is bounded for radii at most \(1/2\).
Thus Claim~\ref{local volume doubling} gives
\[
 \nu(\mathcal B_1)\le C\nu(\mathcal B_{1/2})
 \qquad\text{uniformly in }j.
\]
Divide the numerator and denominator of the last volume quotient by
\(\operatorname{Vol}_{g_j}(M)\). Using \eqref{eq:hol-geometry},
\eqref{sec3.3volumeratio} and \eqref{eq:hol-measures}, we obtain
\[
 \begin{aligned}
 W(y)
 \le C_D\frac{\displaystyle\int_{\mathcal B_1} W e^{f_t}\,d\nu}
                  {\displaystyle\int_{\mathcal B_{1/2}} e^{f_t}\,d\nu}
 \le\frac{M_D}{\nu(\mathcal B_1)}\int_{\mathcal B_1}W\,dL .
 \end{aligned}
\]
By \eqref{eq:hol-constants}, the exponential factor depends only on
\(n\) and \(D\). Thus \(M_D\) can be chosen independently of \(W,j,t\) and \(y\).

Thus \(w_\varepsilon\) satisfies the curvature bound in the claim.
Apply this estimate to \(W=w_\varepsilon\) using
\eqref{eq:hol-subsolution}. By \eqref{eq:hol-regularization} and
\eqref{eq:hol-density}, \(w_\varepsilon\to w\) uniformly on
\(\overline{\mathcal B_1}\) as \(\varepsilon\downarrow0\).
Passing to the limit proves Claim~\ref{eq:hol-mean}.
\end{proof}

At \(y=q\), the ball in Claim~\ref{eq:hol-mean} is \(\{r<1\}\) and has
\(\nu\)-measure \(V_j^*\). On this ball,
\(1\le e^{D(1-r)}=e^{D(1-m)}e^{-D(r-m)}\).
Thus the negative exponential moment in Claim~\ref{clm:hol-concentration} gives
\begin{equation}\label{eq:hol-center}
 \begin{aligned}
 V_j^*w(q)
 \le M_D\,\vartheta\{r<1\}
 \le M_D e^{D(1-m)}\mathcal L(-D)
 \le M_D e^{D+1/2}e^{-Dm}.
 \end{aligned}
\end{equation}
Set \(P_*=D+\tfrac32+\log M_D\). Since \(h(q)=1\),
\eqref{eq:hol-density} gives
\begin{equation}\label{eq:hol-energy}
 \begin{aligned}
  E_j(b):=P_*+\log\frac{1}{V_j^*w_{j,b}(q)}
        =P_*+\log\frac{I_j(b)e^{\Phi_j(q)}}{V_j^*}.
 \end{aligned}
\end{equation}
Substituting \eqref{eq:hol-center} into \eqref{eq:hol-energy} yields
\begin{equation}\label{eq:hol-mean-bound}
 E_j(b)\ge1+Dm_{j,b}.
\end{equation}

\begin{claim}\label{eq:root}
There is a uniform constant \(K_D\ge1\) such that
\[
 \int_\Omega\sqrt{w}\,dL
 \le K_D(V_j^*)^{1/2}e^{Am/2}.
\]
\end{claim}
\begin{proof}
To estimate the integral of \(\sqrt w\), split \(\Omega\) into
\(\{r<m+1\}\) and the annuli \(\{m+l\le r<m+l+1\}\), \(l\ge1\).
Using \eqref{eq:hol-measures}, the volume bound in \eqref{eq:hol-volumes}
and \(D>A\) from \eqref{eq:hol-constants}, we obtain
\begin{equation}\label{eq:hol-annuli}
 \begin{aligned}
  \int_\Omega e^{-D(r-m)_+}\,dL
  &\le C\sum_{l\ge0}e^{-Dl}\nu\{r<m+l+1\}\\
  &\le C V_j^*e^{A(m+1)}\sum_{l\ge0}e^{-(D-A)l}
  \le C_D V_j^* e^{Am}.
 \end{aligned}
\end{equation}
Since \(e^{D(r-m)_+}\le 1+e^{D(r-m)}\), the positive exponential
moment in \eqref{eq:hol-log-mgf} gives
\[
 \vartheta\big(e^{D(r-m)_+}\big)\le 1+\mathcal L(D)\le 1+\sqrt e .
\]
By Cauchy--Schwarz and \eqref{eq:hol-annuli} 
\[
 \begin{aligned}
 \left(\int_\Omega\sqrt w\,dL\right)^2
 \le \vartheta\big(e^{D(r-m)_+}\big)
       \int_\Omega e^{-D(r-m)_+}\,dL
 \le (1+\sqrt e)\,C_D V_j^*e^{Am}.
 \end{aligned}
\]
So, we prove the claim with
\(K_D=\max\{1,\sqrt{(1+\sqrt e)C_D}\}\).
\end{proof}

\subsection{Step 5. Normalization at the pole and Ohsawa--Takegoshi extension.}
Our goal is to establish the volume-normalized lower bound \eqref{eq:hol-pole}
for the weighted $b$-Bergman density at the original scale
$j=0$. The finer scales $j\geq1$ are introduced solely to
obtain this bound by a backward iteration, starting from
the Ohsawa--Takegoshi extension estimate at a sufficiently
fine scale.

In this section, we choose the exponent \(b\) so that the weighted measure is concentrated within a uniformly bounded distance of the pole \(q\).
\begin{lemma}\label{lemstep5pole}
There is a uniform constant \(E_*\) such that for each \(0<t\le t_*\)
one can choose an exponent
\[
b=2^{-J_*-1}\in(0,1/2]
\] with $J_*$ in \eqref{eq:hol-iteration}
such that for every \(q\in M\) the probability density
\[
w_t=w_{0,b}=\frac{|h|^be^{-\Phi_0}}{I_0(b)}
\]
satisfies the following estimates, including a lower bound for the
weighted \(b\)-Bergman density at \(q\).
\begin{equation}\label{eq:hol-pole}
 \begin{aligned}
  E_0(b)\le E_*,\qquad
  Dm_{0,b}\le E_*-1,\qquad
  w_{0,b}(q)\ge\frac{e^{P_*-E_*}}{V_t(q)} .
 \end{aligned}
\end{equation}
In particular,
\[
\int_\Omega d_t(q,x)w_t(x)\,dL(x)\le C.
\]
\end{lemma}
\begin{proof}
By \eqref{eq:hol-scales}, \(\Phi_{j+1}=2\Phi_j\).
We use the minimizer for \(I_{j+1}(b)\) as a competitor for \(I_j(b/2)\)
in \eqref{eq:hol-infimum}. Writing the integrand in terms of
\eqref{eq:hol-density} and applying
Claim~\ref{eq:root} at level \(j+1\), we obtain
\begin{equation}\label{eq:hol-competitor}
 \begin{aligned}
  I_j(b/2)
  &\le I_{j+1}(b)^{1/2}\int_\Omega\sqrt{w_{j+1,b}}\,dL\\
  &\le K_D I_{j+1}(b)^{1/2}(V_{j+1}^*)^{1/2}
              e^{A m_{j+1,b}/2}.
 \end{aligned}
\end{equation}

Multiply \eqref{eq:hol-competitor} by \(e^{\Phi_j(q)}/V_j^*\)
and use \(2\Phi_j(q)=\Phi_{j+1}(q)\) from \eqref{eq:hol-scales} to get
\begin{equation}\label{eq:hol-normalized}
 \frac{I_j(b/2)e^{\Phi_j(q)}}{V_j^*}
 \le K_D\left(\frac{I_{j+1}(b)e^{\Phi_{j+1}(q)}}{V_{j+1}^*}\right)^{1/2}
          \frac{V_{j+1}^*}{V_j^*}e^{A m_{j+1,b}/2}.
\end{equation}
Taking logarithms in \eqref{eq:hol-normalized} and using
\eqref{eq:hol-energy}, we get the additive constant
\(C_{\rm it}:=\tfrac12 P_*+\log K_D\). By \eqref{eq:hol-volumes},
\(V_{j+1}^*/V_j^*\le1\). Using also
\(Dm_{j+1,b}\le E_{j+1}(b)-1\) from \eqref{eq:hol-mean-bound}
and \(D=2A+2\) from \eqref{eq:hol-constants}, we obtain
\begin{equation}\label{eq:hol-contraction}
 \begin{aligned}
  E_j(b/2)
  &\le C_{\rm it}+\frac12 E_{j+1}(b)+\frac{A}{2}m_{j+1,b}
              +\log\frac{V_{j+1}^*}{V_j^*}
  \le C_{\rm it}+\theta E_{j+1}(b),\\
  \theta&=\frac12+\frac{A}{2D}<\frac34 .
 \end{aligned}
\end{equation}

To start the iteration in \eqref{eq:hol-contraction} at a finite level
\(J_*\ge1\) with exponent \(1/2\), we use the following extension theorem.
We first state it for a domain of unit diameter.

\begin{theorem}[{Ohsawa--Takegoshi extension from a point, \cite[Remark~12.10]{Dem}}]
\label{thm:ot-point}
Let \(\mathcal U\subset\mathbb C^n\) be a pseudoconvex domain of
Euclidean diameter one. Let \(\Phi\) be plurisubharmonic on
\(\mathcal U\) and finite at \(z_0\in\mathcal U\).
For every \(a\in\mathbb C\) and \(\varepsilon>0\), there exists
\(f_{\mathrm{hol}}\in\mathcal O(\mathcal U)\) with \(f_{\mathrm{hol}}(z_0)=a\) such that
\[
 \int_{\mathcal U}
 \frac{|f_{\mathrm{hol}}(z)|^2}{|z-z_0|^{2(n-\varepsilon)}}
 e^{-\Phi(z)}\,dL(z)
 \le C_{n,\varepsilon}|a|^2e^{-\Phi(z_0)}.
\]
The constant depends only on \(n\) and \(\varepsilon\).
For \(0<\varepsilon\le n\) one may take
\(C_{n,\varepsilon}=C_n/\varepsilon^2\).
\end{theorem}

In the coordinates of Step~1, put \(d_\Omega=\operatorname{diam}_{\mathbb C^n}\Omega\)
and define
\[
 T_q(z)=q+d_\Omega z,\qquad \mathcal U=T_q^{-1}(\Omega).
\]
Then \(\mathcal U\) is a ball of diameter one containing the origin.
By \eqref{eq:hol-scales}, \(dd^c\Phi_{J_*}=c_0^{-1}g_{J_*}>0\), so
\(\Phi_{J_*}\circ T_q\) is smooth and plurisubharmonic on \(\mathcal U\).
Apply Theorem~\ref{thm:ot-point} with
\[
 \Phi=\Phi_{J_*}\circ T_q,\qquad z_0=0,\qquad a=1,\qquad \varepsilon=n.
\]
The factor \(|z-z_0|^{2(n-\varepsilon)}\) is then one. For
\(k=f_{\mathrm{hol}}\circ T_q^{-1}\), by change of variables \(\zeta=T_q(z)\),
\begin{equation}\label{eq:hol-extension}
 \begin{aligned}
  &k(q)=f_{\mathrm{hol}}(0)=1,\\
  &\int_\Omega |k|^2 e^{-\Phi_{J_*}}\,dL
  =d_\Omega^{2n}\int_{\mathcal U}|f_{\mathrm{hol}}|^2 e^{-\Phi_{J_*}\circ T_q}\,dL
  \le \frac{C_n}{n^2}d_\Omega^{2n}e^{-\Phi_{J_*}(q)}
  \le C e^{-\Phi_{J_*}(q)}.
 \end{aligned}
\end{equation}
The coordinate balls come from a fixed finite cover, so their Euclidean
diameters are uniformly bounded. Thus \(C\) is independent of
\(J_*,t,q\) and the weight \(\Phi_{J_*}\).

By \eqref{eq:hol-extension}, \(k(q)=1\). Thus \(k^4\) is admissible
in \eqref{eq:hol-infimum}. We choose the fourth power so that
\(|k^4|^{1/2}=|k|^2\).
By \eqref{eq:hol-volumes} and Claim~\ref{eq:growth},
\[
 V_{J_*}^*\ge c\,2^{-nJ_*}V_t(q)\ge c'\,2^{-nJ_*}t^{N_0},
\]
where \(N_0=n(1+b_*)\) by \eqref{eq:unit-volume}.
Using \eqref{eq:hol-extension} and \eqref{eq:hol-energy}, we obtain
\begin{equation}\label{eq:hol-terminal}
 \begin{aligned}
 I_{J_*}(1/2)
 &\le \int_\Omega |k|^2e^{-\Phi_{J_*}}\,dL
 \le Ce^{-\Phi_{J_*}(q)},\\
 E_{J_*}(1/2)
 &=P_*+\log\frac{I_{J_*}(1/2)e^{\Phi_{J_*}(q)}}{V_{J_*}^*}
 \le C+\log\frac1{V_{J_*}^*}\\
 &\le C+nJ_*\log 2+N_0|\log t|
 \le C(1+J_*+|\log t|).
 \end{aligned}
\end{equation}

Now we proceed the iteration.
For \(0\le j\le J_*\), set \(b_j=2^{j-J_*-1}\).
Then \(b_{J_*}=1/2\), \(b_j=b_{j+1}/2\) for \(j<J_*\), and
\(b_0=2^{-J_*-1}\). Taking \(b=b_{j+1}\) in
\eqref{eq:hol-contraction} gives
\[
 E_j(b_j)\le C_{\rm it}+\theta E_{j+1}(b_{j+1}).
\]
Iterating from \(j=J_*-1\) down to \(j=0\) and using
\eqref{eq:hol-terminal}, we obtain
\begin{equation}\label{eq:hol-iteration}
 \begin{aligned}
 E_0(2^{-J_*-1})
 &\le C_{\rm it}\sum_{\ell=0}^{J_*-1}\theta^\ell+\theta^{J_*} E_{J_*}(1/2)\\
 &\le \frac{C_{\rm it}}{1-\theta}
       +C\theta^{J_*}(1+J_*+|\log t|).
 \end{aligned}
\end{equation}

For fixed \(t>0\), choose \(J_*\) so large that the last term in
\eqref{eq:hol-iteration} is $\leq 1$. Set
\[
 b=2^{-J_*-1},\qquad E_*=1+\frac{C_{\rm it}}{1-\theta}.
\]
For this choice of \(b\), \eqref{eq:hol-iteration} gives \(E_0(b)\le E_*\).
Although \(J_*\) and \(b\) may depend on \(t\), the bound \(E_*\) is
independent of \(t,q\) and \(J_*\), since the constants in
\eqref{eq:hol-contraction} are uniform for \(0<b\le1/2\).
By \eqref{eq:hol-mean-bound} and \eqref{eq:hol-energy},
\[
 Dm_{0,b}\le E_0(b)-1,\qquad
 V_t(q)w_{0,b}(q)=e^{P_*-E_0(b)},
\]
where \(V_0^*=V_t(q)\) by \eqref{eq:hol-scales}.
This proves \eqref{eq:hol-pole}.
\end{proof}

\subsection{Step 6. Pointwise decay and the smooth distance barrier \texorpdfstring{$G_{t,q}$}{G(t,q)}.}
\subsubsection{Prove \eqref{eq:hol-target}}
Write \(w_t=w_{0,b}\) for the density in \eqref{eq:hol-pole} and
\(h\) for the corresponding minimizer in \eqref{eq:hol-infimum}.
At \(j=0\), we have \(r_0=d_t(q,\cdot)\) by \eqref{eq:hol-scales}.
Using \eqref{eq:hol-mgf}, \eqref{eq:hol-log-mgf} and \eqref{eq:hol-pole},
we obtain
\begin{equation}\label{eq:hol-distance-moment}
 \int_\Omega e^{D d_t(q,x)}w_t(x)\,dL(x)
 = e^{Dm_{0,b}}\mathcal L(D)
 \le e^{Dm_{0,b}+1/2}\le e^{E_*-1/2}.
\end{equation}

For \(x\in D_t(y,1)\), the triangle inequality gives
\begin{equation}\label{eq:hol-triangle}
 d_t(q,x)\ge d_t(q,y)-1 .
\end{equation}
For \(y\in\Omega_1\), apply Claim~\ref{eq:hol-mean} to \(w_t\) at
\(j=0\) with the same \(M_D\) as in \eqref{eq:hol-center}.
By Claim~\ref{eq:growth}, we can fix \(C_{\rm vol}\ge1\) such that
\[V_t(q)\le C_{\rm vol} e^{A d_t(q,y)}V_t(y).\]
Combining \eqref{eq:hol-triangle} and \eqref{eq:hol-distance-moment}
with the pole bound \eqref{eq:hol-pole} yields
\begin{equation}\label{eq:hol-decay}
 \begin{aligned}
 w_t(y)
 &\le \frac{M_D}{V_t(y)}\int_{D_t(y,1)}w_t\,dL
 \le \frac{M_D e^{D+E_*-1/2}}{V_t(y)}e^{-D d_t(q,y)}\\
 &\le C_{\rm vol} e^{2(E_*-1)}e^{-(D-A)d_t(q,y)}w_t(q)
 \le C_2 e^{-d_t(q,y)}w_t(q).
 \end{aligned}
\end{equation}
Here we used \(P_*=D+\tfrac32+\log M_D\) and \(D-A\ge1\),
and took \(C_2=C_{\rm vol} e^{2(E_*-1)}\).
Together, \eqref{eq:hol-pole} and \eqref{eq:hol-decay} prove
\eqref{eq:hol-target}.

\subsubsection{Construct $G_{t,q}$ and prove \eqref{eq:barrier}}
To take a smooth logarithm, specialize \eqref{eq:hol-regularization}
to \(j=0\) and write
\begin{equation}\label{eq:hol-smoothing}
 w_{t,\varepsilon}=\frac{(|h|^2+\varepsilon)^{b/2}e^{-\Phi_0}}{I_0(b)} .
\end{equation}
Subtract \eqref{eq:hol-density} at \(j=0\) from \eqref{eq:hol-smoothing}.
Since \(x^{b/2}\) is subadditive on \([0,\infty)\), we obtain on \(\Omega\)
\begin{equation}\label{eq:hol-error}
 0\le w_{t,\varepsilon}-w_t
 \le\frac{\varepsilon^{b/2}e^{-\Phi_0}}{I_0(b)} .
\end{equation}
For fixed \(t,q,\omega\) and \(b>0\), the upper bound in
\eqref{eq:hol-error} tends uniformly to zero on compact subsets of
\(\Omega\). The distance is bounded on \(\overline{\Omega_1}\) and
\(w_t(q)>0\) by \eqref{eq:hol-pole}.
We may therefore choose \(\varepsilon>0\) so that
\begin{equation}\label{eq:hol-epsilon}
 \sup_{y\in\overline{\Omega_1}}
 e^{d_t(q,y)}\big(w_{t,\varepsilon}(y)-w_t(y)\big)\le w_t(q).
\end{equation}
The choice of \(\varepsilon\) may depend on \(t,q,\omega,b\) and the
minimizer \(h\). The constants in the barrier estimates \eqref{eq:barrier}
are uniform. Combining
\eqref{eq:hol-decay} with \eqref{eq:hol-epsilon} and using
\(w_{t,\varepsilon}(q)\ge w_t(q)\) from \eqref{eq:hol-error}
gives, throughout \(\Omega_1\),
\begin{equation}\label{eq:hol-smooth-decay}
 w_{t,\varepsilon}(y)
 \le (C_2+1)e^{-d_t(q,y)}w_{t,\varepsilon}(q).
\end{equation}

\begin{definition}\label{Gtq}
With \(C_{\lambda,\Lambda}\) as in \eqref{lem3.2F}, we define
\begin{equation}\label{eq:hol-barrier-definition}
 \begin{aligned}
  A_0&=1+\log(C_2+1)+\frac{2C_{\lambda,\Lambda}}{c_0},\\
  G_{t,q}(y)
  &=A_0+\log\frac{w_{t,\varepsilon}(q)}{w_{t,\varepsilon}(y)}
              +\frac{f_t(q)-f_t(y)}{c_0}.
 \end{aligned}
\end{equation}
\end{definition}
The density in \eqref{eq:hol-smoothing} is smooth and positive even at
the zeros of \(h\). Taking logarithms in \eqref{eq:hol-smooth-decay}
and using \(\|f_t\|_\infty\le C_{\lambda,\Lambda}\) from \eqref{lem3.2F} in
\eqref{eq:hol-barrier-definition}, we obtain
\begin{equation}\label{eq:hol-barrier-height}
 \begin{aligned}
  G_{t,q}(q)&=A_0,\\
  G_{t,q}(y)&\ge A_0+d_t(q,y)-\log(C_2+1)-\frac{2C_{\lambda,\Lambda}}{c_0}
            \ge d_t(q,y)+1 .
 \end{aligned}
\end{equation}
To compute the complex Hessian, substitute \eqref{eq:hol-smoothing}
into \eqref{eq:hol-barrier-definition}. Here \(h(q)=1\) by
\eqref{eq:hol-infimum}, and \(\Phi_0=(Q+\psi_t)/(c_0t)\) by
\eqref{eq:hol-potential} and \eqref{eq:hol-scales}.

The identity
\(\psi_t-t f_t=\varphi\) in \eqref{eq:implicit} cancels the auxiliary
potential and gives
\begin{equation}\label{eq:hol-barrier-potential}
 G_{t,q}(y)=A_0+\frac{(Q+\varphi)(y)-(Q+\varphi)(q)}{c_0t}
                 -\frac b2\log\frac{|h(y)|^2+\varepsilon}{1+\varepsilon}.
\end{equation}
Differentiating with respect to \(y\), while keeping \(q\) fixed, 
\[
dd^cG_{t,q}
=\frac{1}{c_0t}dd^c(Q+\varphi)
-\frac b2dd^c\log(|h|^2+\varepsilon).
\]
By \eqref{eq:hol-potential} and \eqref{eq:metric-density},
\(dd^c(Q+\varphi)=\omega\).
Moreover, by \eqref{plurisubharmonicity},
$
dd^c\log(|h|^2+\varepsilon)
\ge0.
$
Since \(b>0\), taking the \(\omega\)-trace as in \eqref{eq:laplacians} and applying
\eqref{eq:linearized-operator} and \eqref{eq:window}, we obtain
\begin{equation}\label{eq:hol-barrier-hessian}
 \begin{aligned}
  &dd^cG_{t,q}
  =\frac{\omega}{c_0t}-\frac b2 dd^c\log(|h|^2+\varepsilon)
  \le\frac{\omega}{c_0t},\\
  &L_\omega G_{t,q}
  \le\frac{n\rho}{c_0t}
  \le\frac{n\Lambda}{c_0t}.
 \end{aligned}
\end{equation}
The bounds \eqref{eq:hol-barrier-height} and \eqref{eq:hol-barrier-hessian}
are independent of \(b\) and \(\varepsilon\). By \eqref{eq:hol-chart}
they give \eqref{eq:barrier} on a neighborhood of the prescribed closed
ball with the uniform constant
\[
 C_G=\max\{1,A_0,c_0^{-1},n\Lambda c_0^{-1}\}
\]
in place of \(C_0\). 

\subsection{Step 7. Heat averages and volume comparison \texorpdfstring{\eqref{eq:comparevol}}{(\ref*{eq:comparevol})}.}
\label{sec:heat-comparison}
To prove \eqref{eq:comparevol}, we compare balls at different scales
by averaging the truncated distance barriers at two centers. We keep \(C_G\) fixed.

For each fixed \(0<a\le1\), we denote the heat semigroup associated with \(\widehat B_a\) as
\begin{align}\label{heat semigroup defn}
 P_{a,\tau}=\exp\bigl(\tau\Delta_{\widehat B_a}\bigr),\qquad
 \tau\ge0,\qquad P_a=P_{a,1}.
\end{align}
For \(h\in C(M,\mathbb R)\), the function \(u(\cdot,\tau)=P_{a,\tau}h\) solves
\[
 \partial_\tau u=\Delta_{\widehat B_a}u,\qquad u(\cdot,0)=h.
\]
We recall three properties used below and in
Sections~\ref{sec:entropy} and~\ref{sec:iteration}.
\begin{lemma}[Properties of the heat semigroup]
\label{lem:heat-semigroup}
For \(\tau>0\), the heat kernel of \(P_{a,\tau}\) is positive, symmetric
and has unit mass in each variable \cite[Theorem~10.2]{Li2012}.

\medskip
\noindent\emph{(i) Averaging.}
\(P_{a,\tau}\) preserves order and constants. For every \(c\in\mathbb R\),
\[
 \|P_{a,\tau}h\|_\infty\le\|h\|_\infty,\qquad
 (P_{a,\tau}h-c)^2\le P_{a,\tau}\bigl[(h-c)^2\bigr].
\]
Both bounds hold
for compositions of heat operators at different scales.

\medskip
\noindent\emph{(ii) Upper bounds from the Laplacian.}
For \(W\in C^\infty(M,\mathbb R)\), 
\[\partial_b P_{a,b}W=P_{a,b}\Delta_{\widehat B_a}W.\]
Thus, if \(\Delta_{\widehat B_a}W\le L\) for a constant \(L\),
then \(P_{a,0}=\mathrm{Id}\) and \emph{(i)} imply
\[
 P_{a,\tau}W-W
 =\int_0^\tau P_{a,b}\Delta_{\widehat B_a}W\,db
 \le \tau L.
\]

\medskip
\noindent\emph{(iii) The Li--Yau parabolic Harnack inequality.}
By \eqref{eq:laplacians},
\[
 P_{a,\tau}=\exp\left(\frac{\tau}{2}\Delta_{\mathrm{Riem},\widehat B_a}\right).
\]
For \(h\ge0\), we apply \cite[Theorem~2.3]{LiYau1986} to the positive
solution \(P_{a,2s}(h+\varepsilon)\) of the Riemannian heat equation
at times \(s_1=\tau/2\) and \(s_2=\tau\). Letting \(\varepsilon\downarrow0\),
\begin{equation}\label{eq:heat-harnack}
 (P_{a,\tau}h)(p)\le C(D)(P_{a,2\tau}h)(z)
 \qquad\text{if } d_a(p,z)\le D,\quad \tau\in\{1/2,1\}.
\end{equation}
By the uniform lower Ricci bound \eqref{sec3.3Ric bt}, \(C(D)\) depends
only on \(D\) and the fixed data. In the ball comparisons we use
\(\tau=1/2\), so the two times are \(1/4\) and \(1/2\).
\end{lemma}

\begin{definition}\label{defn:truncated barrier}
Let \(C_d\) be the constant in the first inequality of
\eqref{sec3.3balls}. Given \(K\ge1\), take \(0<r\le t_*\) with
\(C_d r^{\eta/2}(K+1)<r_*\). Fix \(p\in M\), we define the truncated barrier
\begin{align}\label{truncated barrier}
 H_{r,p}^K(z)=
 \begin{cases}
   \min\{G_{r,p}(z),K\},& z\in B_0=B_{\omega_0}(p,r_*),\\
   K,& z\notin B_0.
 \end{cases}
\end{align}
\end{definition}
By \eqref{sec3.3balls}, \(\overline{D_r(p,K+1)}\subset B_0\).
Hence \(G_{r,p}\ge d_r(p,\cdot)\ge K+1\) in an
interior neighbourhood of \(\partial B_0\).
Consequently, \(H_{r,p}^K\equiv K\) near \(\partial B_0\).
By \eqref{eq:barrier} 
\begin{align}\label{HKCG}
 \min\{d_r(p,\cdot),K\}\le H_{r,p}^K\le K,\qquad H_{r,p}^K(p)\le C_G .
\end{align}

\begin{claim}[Heat averaging of the truncated barrier]\label{eq:heat-drift}
\begin{equation*}
 P_{a,\tau}H_{r,p}^K\le H_{r,p}^K+C_1a/r,\quad \forall 0<a\le1,\quad 0<\tau\le2
\end{equation*}
with \(C_1\) independent of \(K,a,r\) and \(\tau\). We use the case
\(r<a\le\min\{1,2r\}\) in the rough ball comparison of
Claim~\ref{eq:heat-adjacent-balls}.
\end{claim}
\begin{proof}
We mollify \(s\mapsto\min\{s,K\}\) by an even nonnegative mollifier of
radius \(0<\varepsilon<1\). The resulting function \(\chi_\varepsilon\)
is concave, satisfies \(0\le\chi_\varepsilon'\le1\) and equals \(K\)
for \(s\ge K+\varepsilon\). Thus \(H_\varepsilon=\chi_\varepsilon(G_{r,p})\)
extends smoothly by \(K\) to \(M\). On \(B_0\), by concavity and
\eqref{eq:barrier} 
\[
\begin{aligned}
 \ddc H_\varepsilon
 &=\chi_\varepsilon'(G_{r,p})\ddc G_{r,p}
 +\chi_\varepsilon''(G_{r,p})
 dG_{r,p}\wedge d^cG_{r,p}\\
 &\le \chi_\varepsilon'(G_{r,p})\ddc G_{r,p}
 \le C_G\omega/r.
\end{aligned}
\]
Since \(H_\varepsilon\equiv K\) outside \(B_0\), the same estimate
holds on \(M\).

Since
\(\widehat B_a=\omega/a+\ddc f_a\) by \eqref{eq:implicit}, we set \(W=H_\varepsilon+C_G(a/r)f_a\) and obtain
\begin{equation}\label{eq:heat-correction}
 \ddc W= \ddc\bigl(H_\varepsilon+C_G(a/r)f_a\bigr)
 \le C_G(a/r)\widehat B_a .
\end{equation}
Taking the trace,
 \[\Delta_{\widehat B_a}W\le nC_Ga/r.\]
 
By \emph{(ii)} and \(\tau\le2\),
\[
 P_{a,\tau}W-W\le \tau nC_Ga/r\le 2nC_Ga/r.
\]
Using \emph{(i)} and \eqref{lem3.2F} to the $f_a$ term, we get
\[
 P_{a,\tau}H_\varepsilon-H_\varepsilon
 \le C_G\frac ar\bigl(2n+\|f_a-P_{a,\tau}f_a\|_\infty\bigr)
 \le 2C_G(n+C_{\lambda,\Lambda})\frac ar .
\]
Since \(H_\varepsilon\to H_{r,p}^K\) uniformly, \emph{(i)} gives
Claim \ref{eq:heat-drift} with \(C_1=2C_G(n+C_{\lambda,\Lambda})\).
\end{proof}

\medskip
For each \(R\ge1\) fix
\[
 K(R)=1+2C(R)(C_G+2C_1),
\]
where \(C(R)\) is the constant in \eqref{eq:heat-harnack}.
Choose \(0<\delta_R\le t_*\) so that
\[C_d\delta_R^{\eta/2}(K(R)+1)<r_*.\] 
\begin{claim}[Rough ball comparison]\label{eq:heat-adjacent-balls}
For every \(q\in M\), we have
\[
 D_a(q,R)\subset D_r(q,K(R))
 \qquad (0<r\le\delta_R,\quad 0<a\le\min\{1,2r\}).
\]
\end{claim}
\begin{proof}
Let \(y\in D_a(q,R)\). For \(p\in\{q,y\}\) put \(H_p=H_{r,p}^{K(R)}\).
For every \(z\in M\),
\[
 \min\{d_r(q,y),K(R)\}
 \le \min\{d_r(q,z),K(R)\}+\min\{d_r(y,z),K(R)\}
 \le H_q(z)+H_y(z).
\]
Since \(d_a(q,p)<R\), we apply the Li--Yau parabolic Harnack inequality
\eqref{eq:heat-harnack} with \(\tau=1/2\), the heat averaging estimate
in Claim~\ref{eq:heat-drift} with \(\tau=1\), and \eqref{HKCG} to obtain
\[
 (P_{a,1/2}H_p)(q)
 \le C(R)(P_aH_p)(p)
 \le C(R)\bigl(H_p(p)+C_1a/r\bigr)
 \le C(R)(C_G+2C_1).
\]
By \emph{(i)}, applying \(P_{a,1/2}\) to the triangle inequality above
and evaluating at \(q\) gives
\[
 \min\{d_r(q,y),K(R)\}
 \le P_{a,1/2}(H_q+H_y)(q)
 \le 2C(R)(C_G+2C_1)<K(R) .
\]
Thus \(d_r(q,y)<K(R)\), proving Claim \ref{eq:heat-adjacent-balls}.
\end{proof}
\medskip
\noindent\textbf{Volume comparison.}
Decrease \(t_*\) to \(\delta_1\). For \(0<s,t\le t_*\) with
\(t\le2s\), we apply Claim \ref{eq:heat-adjacent-balls} with \(R=1\),
\(a=t\) and \(r=s\). The volume growth bound in Claim~\ref{eq:growth}
then implies
\[
 V_t(q)\le\nu(D_s(q,K(1)))\le C_3V_s(q)
\]
for a uniform \(C_3\ge2\). If also \(s\le2t\), we may interchange
\(s\) and \(t\) to obtain
\begin{equation}\label{eq:hol-adjacent}
 C_3^{-1}V_t(q)\le V_s(q)\le C_3 V_t(q)
 \qquad(0<s,t\le t_*,\quad 1/2\le t/s\le2).
\end{equation}
For \(0<s\le t\le t_*\), we put \(\ell=\lceil\log_2(t/s)\rceil\)
and \(t_i=\max\{2^{-i}t,s\}\) for \(0\le i\le\ell\).
Applying \eqref{eq:hol-adjacent} to successive pairs,
\[
 V_s(q)\ge C_3^{-\ell} V_t(q)
 \ge C_3^{-1}(s/t)^{\log_2 C_3} V_t(q).
\]
This proves \eqref{eq:comparevol} and completes the proof with
\(N_*=\log_2 C_3\ge1\) and \(C_0=\max\{C_G,C_3\}\).
\end{proof}

\section{LCMA: oscillation estimate by Proposition \ref{prop:localization}}\label{sec:entropy}
The argument in this section uses classical De Giorgi--Nash--Moser
theory, in particular the density and oscillation estimates in
\cite[Theorems~4.9 and~4.10]{HL}.
For related arguments on metric measure spaces,
see \cite[Sections~5, 7 and~9]{GHL}.

The main difficulty here is that the balls are defined
by the auxiliary metric $B_t/t$, whereas the Dirichlet
form is associated with $\omega$, and the two metrics
need not be uniformly equivalent. The two conclusions of Proposition~\ref{prop:localization}
play complementary roles in overcoming this difficulty.
The volume comparison \eqref{eq:comparevol} is used to
establish the upper bound, while the distance barrier
\eqref{eq:barrier} provides the localization needed for
the lower bound.
\subsection{Upper bound}
For the heat kernel approach to the relative Faber--Krahn inequality,
see Grigor'yan \cite[proof of Theorem~15.21, (15.63)--(15.67)]{Grigoryan2009}.
For functions with small support, we use the heat kernel of
\(\widehat B_r\) to control the low spectral component. The inverse
comparison \eqref{eq:inverse} and duality then give a bound for the
high spectral component in terms of \(q_\omega\).

\subsubsection{A spectral estimate for functions with small support}
\label{sec:spectral-components}
Fix \(0<r\le t_*\) and let \(d\mu_r=\rho_{B_r}\,d\nu\).
Let \((e_k)_{k\ge0}\) be a real orthonormal eigenbasis of
\[A_r=-\Delta_{\widehat B_r}=-r\Delta_{B_r}\text{ in }L^2(\mu_r),\quad A_re_k=\sigma_k e_k,\quad e_0\equiv1.\]
For \(z\in L^2(\mu_r)\), set \(a_k=\langle z,e_k\rangle_{\mu_r}\).
We write \(z=z_{\mathrm{low}}+z_{\mathrm{high}}\) as the orthogonal
sum of its low and high spectral components
\begin{subequations}
\begin{align}
 z_{\mathrm{low}}&=\sum_{\sigma_k\le1}a_k e_k,\label{eq:spectral-low}\\
 z_{\mathrm{high}}&=\sum_{\sigma_k>1}a_k e_k.\label{eq:spectral-high}
\end{align}
The low spectral
component corresponds to the eigenvalues of
\(-\Delta_{B_r}\) not exceeding \(r^{-1}\).

\begin{lemma}\label{lem:entropy-averages}
There exist uniform constants \(c,C>0\) with the following property.
Let \(z\in W^{1,2}(M)\) vanish almost everywhere
outside a measurable set \(\mathcal A\subset M\). Then
\[
 \int_{\mathcal A}\frac{d\nu(y)}{V_r(y)}\le c
 \quad\Longrightarrow\quad
 \|z\|_2^2\le Cr\,q_\omega(z).
\]
\end{lemma}
\begin{proof}
By \eqref{eq:laplacians},
\(-\Delta_{\mathrm{Riem},\widehat B_r}e_k=2\sigma_k e_k\).
For \(\tau>0\), let \(K_{r,\tau}(x,y)\) denote
the heat kernel of \(P_{r,\tau}=e^{-\tau A_r}\)
with respect to the normalized volume measure
\(d\mu_r\), so that
\[
 (P_{r,\tau}h)(x)
 =\int_M K_{r,\tau}(x,y)h(y)\,d\mu_r(y).
\]
The heat kernel expansion \cite[Theorem~10.2]{Li2012} for the Riemannian
Laplacian at time \(\tau/2\) gives, for \(h\in L^2(\mu_r)\),
\[
 K_{r,\tau}(x,y)=\sum_{k=0}^{\infty}e^{-\tau\sigma_k}e_k(x)e_k(y).
\]
We evaluate the spectral expansion on the diagonal
at \(\tau=1\), 
\[
 \sum_{\sigma_k\le1}|e_k(y)|^2
 \le e\sum_k e^{-\sigma_k}|e_k(y)|^2
 =eK_{r,1}(y,y).
\]
For \(x\in D_r(y,1)\), applying
\eqref{eq:heat-harnack} to
\(h=K_{r,1/2}(\cdot,y)\) with \(\tau=1/2\)
and using the semigroup property, we obtain
\[
 K_{r,1}(y,y)
 =(P_{r,1/2}h)(y)
 \le C(P_{r,1}h)(x)
 =CK_{r,3/2}(x,y).
\]
Integrating with respect to \(d\mu_r(x)\) over
\(D_r(y,1)\), using \eqref{sec3.3volumeratio}
and the unit mass property of the heat kernel, we obtain
\[
 \lambda V_r(y)\sum_{\sigma_k\le1}|e_k(y)|^2
 \le C\int_{D_r(y,1)}K_{r,3/2}(x,y)\,d\mu_r(x)
 \le C.
\]
Consequently,
\begin{equation}\label{eq:local-spectral-bound}
 \sum_{\sigma_k\le1}|e_k(y)|^2
 \le\frac{C}{V_r(y)}.
\end{equation}
We apply Cauchy-Schwarz on the support \(\mathcal A\) of \(z\).
Since \(z=0\) almost everywhere outside \(\mathcal A\), 
\[
\begin{aligned}
|a_k|^2
=\left|\int_{\mathcal A}ze_k\,d\mu_r\right|^2
\le \int_{\mathcal A}|z|^2\,d\mu_r
     \int_{\mathcal A}|e_k|^2\,d\mu_r
=\|z\|_{L^2(\mu_r)}^2
     \int_{\mathcal A}|e_k|^2\,d\mu_r.
\end{aligned}
\]
Summing over \(\sigma_k\le1\) and using \eqref{eq:local-spectral-bound} 
\[
\begin{aligned}
\sum_{\sigma_k\le1}|a_k|^2
&\le \|z\|_{L^2(\mu_r)}^2
\int_{\mathcal A}\sum_{\sigma_k\le1}|e_k(y)|^2\,d\mu_r(y)
\le C\|z\|_{L^2(\mu_r)}^2
\int_{\mathcal A}\frac{d\mu_r(y)}{V_r(y)}\\
&\le C\Lambda\|z\|_{L^2(\mu_r)}^2
\int_{\mathcal A}\frac{d\nu(y)}{V_r(y)}
\le C\Lambda c\,\|z\|_{L^2(\mu_r)}^2.
\end{aligned}
\]
The last two inequalities follow respectively from
$
d\mu_r\le\Lambda\,d\nu$ \eqref{sec3.3volumeratio}
and
the assumption.
Choosing \(c\) so that \(C\Lambda c\le1/2\), we obtain
\begin{equation}\label{eq:spectral-low-bound}
 \|z_{\mathrm{low}}\|_{L^2(\mu_r)}^2
 \le \tfrac12\|z\|_{L^2(\mu_r)}^2 .
\end{equation}

For the high spectral component, we set \(g=z_{\mathrm{high}}\) and \(h=\rho_{B_r}g\).
Since \(g\) is orthogonal to constants in \(L^2(\mu_r)\),
\[
 \nu(h)=0,\qquad
 \|h\|_2^2\le\Lambda\|g\|_{L^2(\mu_r)}^2,\qquad
 \langle h,z\rangle_\nu=\|g\|_{L^2(\mu_r)}^2 .
\]
As \(-L_{B_r}=\rho_{B_r}A_r/r\), the functions
\(\mathcal G_{B_r}h\) and \(rA_r^{-1}g\) differ by a constant. Thus
\[
 \langle h,\mathcal G_{B_r}h\rangle_\nu
 = r\langle g,A_r^{-1}g\rangle_{\mu_r}
 = r\sum_{\sigma_k>1}\frac{|a_k|^2}{\sigma_k}
 \le r\|g\|_{L^2(\mu_r)}^2 .
\]
By \eqref{eq:window} and \eqref{sec3.3volumeratio}, we apply
\eqref{eq:inverse}. Together with \eqref{lem3.2F}, this yields
\[
 \langle h,\mathcal G_\omega h\rangle_\nu
 \le r\|g\|_{L^2(\mu_r)}^2+
 2\lambda^{-1}\|\psi_r-\varphi\|_\infty\|h\|_2^2
 \le Cr\|g\|_{L^2(\mu_r)}^2 .
\]
By the weak equation for \(\mathcal G_\omega h\) and Cauchy--Schwarz 
\[
 \|g\|_{L^2(\mu_r)}^4
 =|q_\omega(\mathcal G_\omega h,z)|^2
 \le \langle h,\mathcal G_\omega h\rangle_\nu q_\omega(z)
 \le Cr\|g\|_{L^2(\mu_r)}^2 q_\omega(z).
\]
It follows that
\begin{equation}\label{eq:spectral-high-bound}
 \|z_{\mathrm{high}}\|_{L^2(\mu_r)}^2\le Cr\,q_\omega(z).
\end{equation}
By orthogonality, \eqref{eq:spectral-low-bound} and
\eqref{eq:spectral-high-bound} imply
\[
 \lambda\|z\|_2^2\le\|z\|_{L^2(\mu_r)}^2
 \le2\|z_{\mathrm{high}}\|_{L^2(\mu_r)}^2\le Cr\,q_\omega(z).
 \qedhere
\]
\end{proof}
\end{subequations}

\subsubsection{The relative Faber--Krahn inequality and Stampacchia's iteration}
We combine Lemma~\ref{lem:entropy-averages} with the volume bound
\eqref{eq:comparevol} to obtain an upper bound for weak subsolutions
of \eqref{eq:fk-subsolution}.
\begin{lemma}\label{lem:fk}
Let \(N_*\) be the uniform exponent in \eqref{eq:comparevol}.
For each \(R\ge1\), there exist constants \(c_R,C_R>0\) such that
the following estimates hold for every \(0<t\le t_*\) and \(p\in M\). Set
\begin{subequations}
\begin{equation}\label{eq:fk-ball}
 B=D_t(p,R).
\end{equation}
\begin{itemize}
\item
Let \(z\in W^{1,2}(M)\) vanish almost everywhere outside a measurable
set \(\mathcal A\subset B\). If
\begin{equation}\label{eq:fk-small-set}
 \mu=\frac{\nu(\mathcal A)}{\nu(B)}\le c_R,
\end{equation}
then
\begin{equation}\label{eq:fk}
 \|z\|_2^2\le C_R t\mu^{1/N_*}q_\omega(z).
\end{equation}

\item
In particular, let \(w\in C(B)\cap W^{1,2}_{\rm loc}(B)\) satisfy
\begin{equation}\label{eq:fk-support}
 \{w>0\}\Subset B
\end{equation}
and suppose that for some \(A>0\) we have
\begin{equation}\label{eq:fk-subsolution}
 -L_\omega w\le \frac At \quad\text{weakly on }\{w>0\}.
\end{equation}
If
\begin{equation}\label{eq:fk-positivity}
 \mu_0=\frac{\nu\{w>0\}}{\nu(B)}\le c_R,
\end{equation}
then
\begin{equation}\label{eq:stamp}
 \sup_B w\le C_R A\mu_0^{1/N_*}.
\end{equation}
\end{itemize}
\end{subequations}
\end{lemma}

\begin{proof}
\textbf{Step 1. The relative Faber--Krahn inequality.}
For \(y\in B\), the last two bounds in Claim~\ref{eq:growth} and
\eqref{eq:fk-ball} give \[\nu(B)\le C_R V_t(p)\le C_R V_t(y).\]
Applying \eqref{eq:comparevol} at \(y\) yields the volume lower bound
\begin{equation}\label{eq:fk-volume}
 V_r(y)\ge d_R\left(\frac rt\right)^{N_*}\nu(B)
 \qquad (0<r\le t,\ y\in B).
\end{equation}

If \(\mu=0\), then \(z=0\) almost everywhere. For \(\mu>0\),
\eqref{eq:fk-volume} gives
\begin{equation}\label{eq:fk-splitting}
 \int_{\mathcal A}\frac{d\nu(y)}{V_r(y)}
 \le d_R^{-1}\left(\frac tr\right)^{N_*}\mu .
\end{equation}
With \(c\) as in Lemma~\ref{lem:entropy-averages}, choose
\begin{equation}\label{eq:fk-radius}
 c_R=\min\{1/2,c d_R\},\qquad r=t(\mu/c_R)^{1/N_*}\le t .
\end{equation}
The right-hand side of \eqref{eq:fk-splitting} is then
\(c_R/d_R\le c\). Lemma~\ref{lem:entropy-averages} gives
\(\|z\|_2^2\le Cr q_\omega(z)\), which proves \eqref{eq:fk}.

\textbf{Step 2. Iteration.}
For \(k\ge0\), put
\begin{equation}\label{eq:fk-levels}
 \begin{aligned}
 z_k=(w-k)_+,\quad
 \mathcal A_k=\{w>k\},\quad
 \mu_k=\frac{\nu(\mathcal A_k)}{\nu(B)}.
 \end{aligned}
\end{equation}
We may assume \(\mu_0>0\). By \eqref{eq:fk-support}, for \(k>0\)
the function \(z_k\) has compact support in \(\{w>0\}\) and extends
by zero to \(M\).

Test \eqref{eq:fk-subsolution} with \(z_k\).
By \eqref{eq:form}, \eqref{eq:dirichlet-energy} and the truncation
in \eqref{eq:fk-levels},
\begin{equation}\label{eq:fk-test}
 q_\omega(z_k)
 \le \frac At\int_{\mathcal A_k}z_k\,d\nu
 \le \frac At\nu(\mathcal A_k)^{1/2}\|z_k\|_2 .
\end{equation}
By \eqref{eq:fk-support}, \(z_k\to w_+\) in \(W^{1,2}(M)\)
as \(k\downarrow0\), so \eqref{eq:fk-test} also holds at \(k=0\).

Since \(\mu_k\le\mu_0\le c_R\) by \eqref{eq:fk-levels}
and \eqref{eq:fk-positivity}, we may apply \eqref{eq:fk} to \(z_k\).
For \(l>k\ge0\), combining it with \eqref{eq:fk-test} and using
\(z_k\ge l-k\) on \(\mathcal A_l\) gives the iteration inequality
\begin{equation}\label{eq:fk-recurrence}
 (l-k)^2\mu_l
 \le \frac{\|z_k\|_2^2}{\nu(B)}
 \le C_R A^2\mu_k^{1+2/N_*}.
\end{equation}

Stampacchia's iteration lemma
\cite[Chapter~II, Lemma~B.1, p.~63]{KS} is applied to
\eqref{eq:fk-recurrence}.
We include the short proof for completeness.
With \(C_R\) as in \eqref{eq:fk-recurrence}, choose \(C_R'>0\)
and define \(k_\infty,k_j\) by
\begin{equation}\label{eq:fk-thresholds}
 \begin{aligned}
 (C_R')^2\ge 4C_R2^{N_*},\quad
 k_\infty=C_R' A\mu_0^{1/N_*},\quad
 k_j=k_\infty(1-2^{-j}).
 \end{aligned}
\end{equation}
\begin{claim}\label{eq:fk-decay}
\begin{equation*}
 \mu_{k_j}\le2^{-N_*j}\mu_0 \qquad (j\ge0).
\end{equation*}
\end{claim}
\begin{proof}
This holds at \(j=0\). If Claim~\ref{eq:fk-decay} holds at \(j\), then
\(k_{j+1}-k_j=k_\infty 2^{-j-1}\) by \eqref{eq:fk-thresholds}. Substituting
these levels into \eqref{eq:fk-recurrence}, we get
\[
 \mu_{k_{j+1}}
 \le \frac{4^{j+1}C_R A^2}{k_\infty^2}
        (2^{-N_*j}\mu_0)^{1+2/N_*}
 =\frac{4C_R}{(C_R')^2}2^{-N_*j}\mu_0
 \le 2^{-N_*(j+1)}\mu_0.
\]
Thus Claim~\ref{eq:fk-decay} holds for every \(j\).
\end{proof}
Since \(\{w>k_\infty\}\subset\{w>k_j\}\) for every \(j\),
Claim~\ref{eq:fk-decay} gives \(\nu\{w>k_\infty\}=0\).
Continuity of \(w\) and the choice of \(k_\infty\) in
\eqref{eq:fk-thresholds} prove \eqref{eq:stamp}.
\end{proof}

\subsection{Lower bound}
We establish an analogue of the classical density theorem
\cite[Theorem~4.9]{HL} for positive weak supersolutions of
\eqref{eq:median-supersolution} satisfying \eqref{eq:median-mass}.
In \eqref{eq:median-truncation}, we use the distance barrier
\(G_{t,q}\) to localize the positive part of \(w\) and control
\(-L_\omega w\), as shown in \eqref{eq:median-support} and
\eqref{eq:median-subsolution}.
We then use the mixed volume estimates of Claim~\ref{eq:mixed}
in \eqref{eq:median-cutoff-energy} and \eqref{eq:median-trace}
to control the cutoff energy and derive the \(L^1\) gradient
estimate \eqref{eq:median-gradient} required for the local
Poincar\'e inequality in \eqref{eq:median-deviation}.

\begin{lemma}\label{lem:median}
Given \(R_{\rm in}\ge1\), there exist \(R>R_{\rm in}\) and \(c>0\)
such that the following holds for all sufficiently small \(t>0\).
Here \(R,c\) and the upper threshold for \(t\) may depend on
\(R_{\rm in}\) in addition to the fixed data. Set
\begin{subequations}
\begin{equation}\label{eq:median-balls}
 \begin{aligned}
 B=D_t(p,R),\quad
 D=D_t(p,L),\quad L=8R.
 \end{aligned}
\end{equation}
Let \(v\in C(D)\cap W^{1,2}_{\rm loc}(D)\) be positive. Suppose that
\begin{align}
 &L_\omega v\le v/t \quad\text{weakly on }D,\label{eq:median-supersolution}\\
 &\nu(B\cap\{v\ge1/2\})\ge\tfrac12\nu(B).\label{eq:median-mass}
\end{align}
Then
\begin{equation}\label{eq:median-lower}
 \inf_{D_t(p,R_{\rm in})}v\ge c.
\end{equation}
\end{subequations}
\end{lemma}

\begin{proof}
The distance barrier \(G_{t,q}\) from Proposition~\ref{prop:localization} and Lemma~\ref{lem:fk} turn a small value at
\(q\) into a large sublevel set. The logarithmic test with \(\xi^2/v\),
the mixed volume estimate in Claim~\ref{eq:mixed} and the local Poincar\'e
inequality in Claim~\ref{cl:local-poincare} control the variation of \(\log v\).

\subsubsection{Step 1. A lower bound for the measure of a sublevel set.}
With \(C_0\) as in \eqref{eq:barrier} and $R_{\rm in}$ in Lemma \ref{lem:median}, we choose
\begin{equation}\label{eq:median-radius}
 R>R_{\rm in}+4C_0+1.
\end{equation}
Fix \(q\in D_t(p,R_{\rm in})\). By \eqref{sec3.3balls} and
\eqref{eq:median-balls}, for every \(x\in\overline D\),
\[
 d_{\omega_0}(q,x)\le Ct^{\eta/2}d_t(q,x)
 \le Ct^{\eta/2}(R_{\rm in}+L)<r_*
\]
once \(t\le t_*\) is sufficiently small. Thus \eqref{eq:hol-chart}
and \eqref{eq:barrier} in Proposition~\ref{prop:localization} give a smooth barrier on a neighborhood of
\(\overline D\).

\begin{claim}[Lower bound for the measure of a sublevel set]
\label{claim:sublevel}
\begin{equation}\label{eq:low}
 \nu(B\cap\{v\le4v(q)\})\ge c_R\nu(B),\qquad \forall q\in D_t(p,R_{\rm in}).
\end{equation}
\end{claim}
\begin{proof}
We define 
\begin{align}\label{eq:median-truncation}
 w=1-\frac{v}{4v(q)}-\frac{G_{t,q}}{4C_0}.
\end{align}
\begin{remark}
In the classical Euclidean setting, one could consider
$
w(x)=1-\frac{v(x)}{4v(q)}
-\frac{|x-q|^2}{R^2}.
$
Here \(G_{t,q}\) plays the role of the quadratic distance barrier. Its crucial advantage is that its Laplacian with respect to the operator \(L_\omega\) is controlled.
\end{remark}
By \eqref{eq:median-truncation} and \eqref{eq:barrier}, we have its lower bound
\begin{equation}\label{eq:median-pole}
 w(q)=\frac34-\frac{G_{t,q}(q)}{4C_0}\ge\frac12.
\end{equation}

If \(w(x)>0\), then \(v(x)>0\) and
\(0\le d_t(q,x)\le G_{t,q}(x)\) by \eqref{eq:barrier}.
It follows from \eqref{eq:median-truncation} that
\(d_t(q,x)<4C_0\) and \(v(x)<4v(q)\). Hence \eqref{eq:median-radius}
and the triangle inequality imply
\begin{equation}\label{eq:median-support}
 \begin{aligned}
 \{w>0\}&\subset D_t(q,4C_0)\Subset B,\\
 \{w>0\}&\subset B\cap\{v<4v(q)\}.
 \end{aligned}
\end{equation}

Applying \eqref{eq:median-supersolution} and \eqref{eq:barrier}
to \eqref{eq:median-truncation}, then using \eqref{eq:median-support},
we obtain weakly on \(\{w>0\}\)
\begin{equation}\label{eq:median-subsolution}
 -L_\omega w
 =\frac{L_\omega v}{4v(q)}+\frac{L_\omega G_{t,q}}{4C_0}
 \le\frac{v}{4tv(q)}+\frac1{4t}
 \le\frac{5}{4t}.
\end{equation}
Thus \eqref{eq:median-support} and \eqref{eq:median-subsolution}
verify \eqref{eq:fk-support} and \eqref{eq:fk-subsolution} with
\(A=5/4\).

If the smallness condition \eqref{eq:fk-positivity}
holds, \eqref{eq:median-pole} and the upper estimate \eqref{eq:stamp} give
\[
 \frac12\le w(q)\le C_R\left(\frac{\nu\{w>0\}}{\nu(B)}\right)^{1/N_*}.
\]
Otherwise \(\nu\{w>0\}>c_R\nu(B)\) already. In either case,
the second inclusion in \eqref{eq:median-support} implies \eqref{eq:low}, after
decreasing \(c_R\) if necessary.
\end{proof}
\subsubsection{Step 2. The logarithmic energy estimate.}
Now we prove the lower bound \eqref{eq:median-lower}. Put
\begin{equation}\label{eq:median-log}
 g=\log v.
\end{equation}
By \eqref{eq:median-balls} and
\eqref{eq:dilated-balls}, \(\overline{6B}\subset D\). Use the
profile in \eqref{eq:cutoff-profile} and the cutoff in
\eqref{eq:distance-cutoff} with center \(p\) and radius \(3R\).
By \eqref{eq:cutoff-support} and \eqref{sec2.3pxi},
\begin{equation}\label{eq:median-cutoff}
 0\le\xi\le1,\qquad \xi|_{3B}=1,\qquad
 \operatorname{supp}\xi\subset 6B,\qquad
 |\partial\xi|_{B_t}^2\le C_R/t .
\end{equation}

Since \(v\) has a positive minimum on \(\overline{6B}\),
\eqref{eq:median-cutoff} makes \(\xi^2/v\) an admissible nonnegative
test function in \eqref{eq:median-supersolution}.
Using \(\partial g=\partial v/v\) from \eqref{eq:median-log}
and integrating by parts as in the Dirichlet form \eqref{eq:form}, we obtain
\[
 \int_{6B}\xi^2|\partial g|_\omega^2\rho\,d\nu
 \le 2\int_{6B}\xi|\partial g|_\omega|\partial\xi|_\omega\rho\,d\nu
       +\frac1t\int_{6B}\xi^2\,d\nu .
\]

Using \(2ab\le a^2/2+2b^2\) and \eqref{eq:median-cutoff} gives
\begin{equation}\label{eq:median-test}
 \int_{3B}|\partial g|_\omega^2\rho\,d\nu
 \le 4\int_{6B}|\partial\xi|_\omega^2\rho\,d\nu
       +\frac{2\nu(6B)}t .
\end{equation}

To bound the cutoff term, we take the \(\omega\)-trace in
\eqref{eq:cutoff-form} at radius \(3R\) and use \eqref{eq:median-cutoff}.
By \eqref{eq:background-measure} and \eqref{eq:metric-density},
\(\rho\,d\nu=\omega^n/V\). Thus
\begin{equation}\label{eq:median-cutoff-energy}
 \begin{aligned}
 \int_{6B}|\partial\xi|_\omega^2\rho\,d\nu
 \le \int_{6B}(\tr_\omega B_t)|\partial\xi|_{B_t}^2\rho\,d\nu
 \le \frac{C_R n}{tV}\int_{6B} B_t\wedge\omega^{n-1}
 \le C_R\frac{\nu(B)}{t}.
 \end{aligned}
\end{equation}
In the last step we used Claim~\ref{eq:mixed} on \(6B\) with \(j=n-1\)
and \(\nu(6B)\le\nu(8B)\le C_R\nu(B)\) by Claim~\ref{local volume doubling}.

Combining \eqref{eq:median-test} and \eqref{eq:median-cutoff-energy},
we obtain
\begin{equation}\label{eq:median-energy}
 \int_{3B}|\partial g|_\omega^2\rho\,d\nu
 \le C_R\frac{\nu(B)}t.
\end{equation}

For the reverse comparison, \eqref{eq:normalized-aux-volume}
and \eqref{sec3.3volumeratio} give \(d\nu\le B_t^n/(\lambda V)\).
By Claim~\ref{eq:mixed} on \(3B\) with \(j=1\) and Claim~\ref{local volume doubling},
\begin{equation}\label{eq:median-trace}
 \int_{3B}\tr_{B_t}\omega\,d\nu
 \le\frac{n}{\lambda V}\int_{3B}\omega\wedge B_t^{n-1}
 \le C_R\nu(B).
\end{equation}

A similar comparison of gradients with respect to two
K\"ahler metrics appears in
\cite[proof of Lemma~3.6, Step~3]{LiWangZheng20262a}.
Using \(|\partial g|_{B_t}^2\le(\tr_{B_t}\omega)|\partial g|_\omega^2\)
and Cauchy--Schwarz, we deduce from \eqref{eq:median-trace},
\eqref{eq:window} and \eqref{eq:median-energy} that
\begin{equation}\label{eq:median-gradient}
 \begin{aligned}
 \int_{3B}|\partial g|_{B_t}\,d\nu
 \le \left(\int_{3B}\tr_{B_t}\omega\,d\nu\right)^{1/2}
       \left(\int_{3B}|\partial g|_\omega^2\,d\nu\right)^{1/2}
 \le C_R\frac{\nu(B)}{\sqrt t}.
 \end{aligned}
\end{equation}

Let \(g_B\) be the average in \eqref{eq:nu-ball-average}.
Applying the local Poincar\'e inequality in Claim~\ref{cl:local-poincare} with $p=1$ to
\eqref{eq:median-gradient}, we find
\begin{equation}\label{eq:median-deviation}
 \frac1{\nu(B)}\int_B|g-g_B|\,d\nu
 \le\frac{C_R\sqrt t}{\nu(B)}\int_{3B}|\partial g|_{B_t}\,d\nu
 \le C_R.
\end{equation}
For any measurable \(S\subset B\) of positive measure, write
\(g_S=\nu(S)^{-1}\int_S g\,d\nu\). So,
\begin{equation}\label{eq:median-averages}
 |g_S-g_B|\le \frac{1}{\nu(S)}\int_B|g-g_B|\,d\nu
 \le C_R\frac{\nu(B)}{\nu(S)} .
\end{equation}

Both \(S_+=B\cap\{v\ge1/2\}\) and \(S_-=B\cap\{v\le4v(q)\}\)
occupy a fixed fraction of \(B\) by \eqref{eq:median-mass} and
\eqref{eq:low}. Applying \eqref{eq:median-averages} to each set
and using \eqref{eq:median-log} yields
\[
 \log(1/2)\le g_{S_+}\le g_B+C_R
 \le g_{S_-}+2C_R\le\log(4v(q))+2C_R .
\]
Hence \(v(q)\ge e^{-2C_R}/8\) uniformly in
\(q\in D_t(p,R_{\rm in})\), which proves \eqref{eq:median-lower}.
\end{proof}

\subsection{Oscillation estimate}
We adapt the classical passage from the density theorem
to oscillation decay \cite[Theorem~4.10]{HL} to the
inhomogeneous equation \eqref{eq:linearized-equation}.
The main difficulty is that the weight
\(\rho\tr_\omega\omega_0\) in the second case of
\eqref{eq:osc-sources} need not be uniformly bounded.

To overcome this difficulty, we construct a barrier using
the auxiliary potential \(f_t\) in \eqref{eq:reaction-data}
and apply the maximum principle to obtain the pointwise
estimate Claim~\ref{eq:reaction} for the trace term.
The resulting correction in \eqref{eq:osc-data} allows us
to apply Lemma~\ref{lem:median} and establish the oscillation
estimate \eqref{eq:osc} in Proposition~\ref{prop:osc}.

Recall from Definition~\ref{def:resolvent-error} that for \(a>0\),
\begin{equation}\label{eq:resolvent}
 \mathcal R_a=(I-aL_\omega)^{-1}.
\end{equation}
By \eqref{eq:laplacians} and \eqref{eq:linearized-operator},
\(L_\omega 1=0\). The weak maximum principle and \eqref{eq:resolvent} give
\begin{equation}\label{eq:resolvent-order}
 \mathcal R_a f\ge0\quad(f\ge0),\qquad \mathcal R_a1=1,\qquad
 (b-L_\omega)^{-1}=b^{-1}\mathcal R_{1/b}\quad(b>0).
\end{equation}

Put
\begin{equation}\label{eq:trace-source}
 Z_\omega=\rho\tr_\omega\omega_0.
\end{equation}
\begin{claim}\label{eq:reaction}
$
 0\le(b-L_\omega)^{-1}Z_\omega\le C b^{-\eta},\quad b\ge1.
$
\end{claim}
\begin{proof}
With \(C_{\lambda,\Lambda}\) as in \eqref{lem3.2F}, set
\begin{equation}\label{eq:reaction-data}
 \begin{aligned}
 A=C_{\lambda,\Lambda}+n\Lambda+1,\quad
 t=b^{-1},\quad
 \zeta_t=t(A-f_t).
 \end{aligned}
\end{equation}
By \eqref{eq:implicit} and \eqref{eq:potential-difference},
\(t\,dd^cf_t=dd^c(\psi_t-\varphi)=B_t-\omega\).
Taking the \(\omega\)-trace and using \eqref{eq:laplacians} and
\eqref{eq:linearized-operator}, we obtain
\begin{equation}\label{eq:reaction-trace}
 tL_\omega f_t=\rho\tr_\omega B_t-n\rho .
\end{equation}
By \eqref{eq:reaction-data}, \eqref{lem3.2F} and \eqref{eq:window},
\begin{equation}\label{eq:reaction-bounds}
 \begin{aligned}
 A-f_t-n\rho\ge1,\quad
 0\le\zeta_t\le (A+C_{\lambda,\Lambda})t.
 \end{aligned}
\end{equation}
Combining \eqref{eq:reaction-trace} with the first inequality above, we compute from \eqref{eq:metric}
and \eqref{eq:trace-source} that
\begin{align}\label{eq:reaction-comparison}
 (b-L_\omega)\zeta_t
 =A-f_t-n\rho+\rho\tr_\omega B_t
 \ge c t^{1-\eta} Z_\omega .
 \end{align}

Applying the positive inverse in \eqref{eq:resolvent-order} to
this inequality and using the second inequality
in \eqref{eq:reaction-bounds} with \(t=b^{-1}\), we get
\[
 0\le (b-L_\omega)^{-1}Z_\omega
 \le \frac{\zeta_t}{c t^{1-\eta}}
 \le Ct^\eta=Cb^{-\eta}.
\]
This proves Claim~\ref{eq:reaction}.
\end{proof}
\begin{proposition}\label{prop:osc}
Let \(R_{\rm in}\) and \(L\) be as in Lemma~\ref{lem:median}.
Suppose that \(u\in W^{1,2}(M,\R)\) is a weak solution of
\eqref{eq:linearized-equation}. With \(Z_\omega\) as in
\eqref{eq:trace-source}, we consider the two cases
\begin{subequations}
\begin{equation}\label{eq:osc-sources}
 \begin{aligned}
 |H|&\le K_H             &&\text{with }\sigma=1,\\
 |H|&\le K_H Z_\omega    &&\text{with }\sigma=\eta.
 \end{aligned}
\end{equation}
There exist \(\theta_{\rm osc}\in(0,1)\), \(C>0\) and \(t_0>0\),
depending only on the fixed data and \(R_{\rm in}\), such that in both
cases,
\begin{equation}\label{eq:osc}
 \osc_{D_t(p,R_{\rm in})}u
 \le\theta_{\rm osc}\,\osc_{D_t(p,L)}u+C t^\sigma K_H,\qquad \forall\, 0<t\le t_0\text{ and }p\in M .
\end{equation}
\end{subequations}
\end{proposition}

\begin{proof}
We use the balls \(B,D\) in \eqref{eq:median-balls} and set
\begin{equation}\label{eq:osc-data}
 \begin{aligned}
 O=\osc_D u,\quad
 z=(t^{-1}-L_\omega)^{-1}|H|.
 \end{aligned}
\end{equation}
For each fixed smooth metric \(\omega\), \(L_\omega\) is elliptic with
smooth coefficients. In both cases of \eqref{eq:osc-sources},
\(H\in L^\infty(M)\), since \(Z_\omega\) is smooth for fixed \(\omega\).
By elliptic regularity applied to \eqref{eq:linearized-equation} and
\eqref{eq:osc-data}, for any finite \(s>2n\), we have
$
 u,z\in W^{2,s}(M)\subset C^1(M).
$

In the first case of \eqref{eq:osc-sources}, by \eqref{eq:resolvent-order},
\[0\le z=t\mathcal R_t|H|\le tK_H.\] In the second case, by positivity
and Claim~\ref{eq:reaction} with \(b=t^{-1}\),
\[0\le z\le K_H(t^{-1}-L_\omega)^{-1}Z_\omega\le Ct^\eta K_H.\]
Thus in both cases
\begin{equation}\label{eq:osc-correction}
 0\le z\le Ct^\sigma K_H.
\end{equation}

If \(O=0\), then \eqref{eq:osc} is immediate. Otherwise put
\begin{equation}\label{eq:osc-halves}
 \begin{aligned}
 &h_+=u-\inf_D u,\qquad
 h_-=\sup_D u-u,\\
 &0\le h_\pm\le O,\qquad h_++h_-=O\quad\text{on }D.
 \end{aligned}
\end{equation}
So, the sets \(\{h_+\ge O/2\}\) and
\(\{h_-\ge O/2\}\) cover \(B\). Hence we can choose \(h=h_+\)
or \(h=h_-\) so that
\begin{equation}\label{eq:osc-half-mass}
 \nu(B\cap\{h\ge O/2\})\ge\tfrac12\nu(B).
\end{equation}

For \(\varepsilon>0\), we set
\begin{equation}\label{eq:osc-test}
 v=\frac{h+z+\varepsilon}{O}.
\end{equation}
By \eqref{eq:osc-correction} and \eqref{eq:osc-halves}, \(v>0\)
on \(D\) and \(v\ge1/2\) wherever \(h\ge O/2\).
Thus \eqref{eq:osc-half-mass} implies \eqref{eq:median-mass}.

By \eqref{eq:linearized-equation}, \eqref{eq:osc-halves} and
\eqref{eq:osc-data},
\begin{equation}\label{eq:osc-equations}
 \begin{aligned}
 L_\omega h_\pm=\mp H,\quad
 L_\omega z=t^{-1}z-|H|.
 \end{aligned}
\end{equation}
Substituting it into \eqref{eq:osc-test}
verifies \eqref{eq:median-supersolution} weakly on \(D\), since
\[
 L_\omega v
 \le\frac{|H|+t^{-1}z-|H|}{O}
 =\frac{z}{tO}\le\frac vt .
\]

We therefore apply the lower estimate \eqref{eq:median-lower} to \eqref{eq:osc-test}.
Letting \(\varepsilon\downarrow0\) and using \eqref{eq:osc-correction},
\begin{equation}\label{eq:osc-inner}
 h\ge cO-z\ge cO-Ct^\sigma K_H
 \qquad\text{on }D_t(p,R_{\rm in}).
\end{equation}
Since \(\osc u=\osc h\) on every subset of \(D\), we combine the upper bound
in \eqref{eq:osc-halves} and the lower bound in \eqref{eq:osc-inner} 
\[
 \osc_{D_t(p,R_{\rm in})}u
 \le O-\inf_{D_t(p,R_{\rm in})}h
 \le (1-c)O+Ct^\sigma K_H .
\]
By \eqref{eq:osc-data} and \eqref{eq:median-balls}, this is
\eqref{eq:osc} with \(\theta_{\rm osc}=1-c\), after decreasing \(c\)
to at most \(1/2\) if necessary.
\end{proof}

\section{LCMA: comparison of scales and the global estimate}\label{sec:iteration}
To iterate the oscillation estimate \eqref{eq:osc}, we need
the outer ball at a smaller scale to be contained in the
inner ball at the preceding scale.
The difficulty is that the radius \(K(R)\) in
Claim \ref{eq:heat-adjacent-balls} depends on \(R\), whereas
the outer radius \(L\) in Proposition~\ref{prop:osc}
itself depends on the inner radius \(R_{\rm in}\).
We overcome this difficulty by establishing a ball inclusion
with a uniform outer radius in Lemma~\ref{lem:nesting} using
the heat estimates of Section~\ref{sec:heat-comparison}.

\subsection{Uniform ball comparison at different scales}\label{sec:scale-comparison}
At the dyadic scales \(r_j=2^js\le t\), we apply successive heat
averages to the truncated distance barriers. If the desired ball inclusion
fails, the Li--Yau inequality \eqref{eq:heat-harnack} yields a
uniform positive gain \(c_R\) at each intermediate scale, as shown
in Claim~\ref{eq:heat-gain}. The terms of order \(r_j/t\) arising
from Claim~\ref{eq:heat-drift} have a uniformly bounded sum since
\(\sum_{j=1}^N r_j/t=2(r_N-s)/t\le2\) whenever \(r_N\le t\).
Summing \eqref{eq:heat-increment} then contradicts the bound
\(E_j\le2\) in Definition~\ref{eq:heat-average-sum} when \(s/t\) is
sufficiently small.

For a proof using resolvent kernels, see Chen, Cheng and Xu
\cite[\S7.1]{ChenChengXu}.
\begin{lemma}[Uniform ball comparison]\label{lem:nesting}
There is a uniform \(R_0\ge1\) such that for each \(R\ge1\) there
exist \(a_R\in(0,1)\) and \(t_R>0\) satisfying
\[
 D_s(x,R)\subset D_t(x,2R_0)
 \qquad (x\in M,\quad 0<s\le a_Rt,\quad 0<t\le t_R).
\]
\end{lemma}

\begin{proof}
Suppose \(0<s\le t\le t_R\) and \(d_s(x,y)<R\).
 By the rough comparison 
Claim \ref{eq:heat-adjacent-balls} with \(a=s\), 
\begin{equation}\label{eq:heat-center}
 d_r(x,y)<K(R)\qquad (s\le r\le t).
\end{equation}  This lemma aims to improve this rough bound.
We prove by contradiction method. We assume that 
\begin{equation}\label{eq:heat-center contradiction}
d_t(x,y)\ge 2R_0=A=16C_*,\quad C_*=C_G+C_1.
\end{equation}
These constants are independent of \(R\).

For \(R\ge1\) choose \(0<t_R\le\min\{t_*,\delta_R\}\)
so that \[C_d t_R^{\eta/2}(A+1)<r_*.\]
This ensures that the truncated barriers \(H_{r,q}^A\)
in Definition~\ref{defn:truncated barrier} are well defined
for every \(0<r\le t_R\), so that
Claim~\ref{eq:heat-drift} applies at all these scales.

\begin{definition}\label{Vqj}
For each such \(j\), we use $P_{r_j}$ from \eqref{heat semigroup defn} to define the heat averages of the squared functions
\[
 V_{q,j}(z)=P_{r_j}\big[(u_q-u_q(z))^2\big](z),\quad u_q=H_{t,q}^A/A\text{ for }q=x,y.
\]
\end{definition}
\begin{definition}
For \(q\in\{x,y\}\), we define the auxiliary cutoff function
\[
 F_q=(1-u_q)^2.
\]
By \eqref{HKCG}, we have \(0\le F_q\le1\) and
\(F_q=0\) outside \(D_t(q,A)\).
\end{definition}
We compute
$
F_q(w)-F_q(z)
=(u_q(w)-u_q(z))^2
-2(1-u_q(z))(u_q(w)-u_q(z)).
$
Applying \(P_{r_j}\) in \(w\) and evaluating at \(z\), using Definition \ref{Vqj}, we obtain
\begin{align}\label{PFvsV}
P_{r_j}F_q-F_q
=V_{q,j}-2(1-u_q)(P_{r_j}u_q-u_q).
\end{align}

\begin{definition}
We set \(r_j=2^js\) for \(j\ge0\) and define the successive heat averages
\[
 Q_j=P_{r_0}P_{r_1}\cdots P_{r_{j-1}},\quad j\ge1,\quad  r_{j-1}\le t,
\] here we use the operators \(P_{a,\tau}\), \(P_a\) in Section \ref{sec:heat-comparison}.
\end{definition}
\begin{claim}\label{eq:heat-gain}
For each \(j\ge1\) with \(r_j\le t\), there exists
\(q=q(j)\in\{x,y\}\) such that
\[
 (Q_jV_{q,j})(q)\ge\frac{1}{8C_R'}=:c_R,\qquad C_R'=C(K(R)+A),
\]
where \(C(D)\) is the
constant in \eqref{eq:heat-harnack}.
\end{claim}
\begin{proof}
For \(q\in\{x,y\}\) and \(r_j\le r\le t\), applying
Claim~\ref{eq:heat-drift} successively from right to left
and using the preservation of order and constants in
Lemma~\ref{lem:heat-semigroup}\textup{(i)}, we obtain
\begin{equation}\label{eq:heat-sum}
 (Q_jH_{r,q}^A)(q)
 \le H_{r,q}^A(q)+C_1\sum_{i=0}^{j-1}\frac{r_i}{r}
 \le C_G+C_1=C_*,
\end{equation}
where the last inequality follows from \eqref{HKCG}
and \(\sum_{i=0}^{j-1}r_i=r_j-s\le r\).

Since \(u_q\ge\min\{d_t(q,\cdot)/A,1\}\) from \eqref{HKCG}, by \eqref{eq:heat-sum} with \(r=t\) and the triangle inequality,
\begin{align*}
 &0\le u_q\le1,\qquad 
 (Q_ju_q)(q)\le C_*/A=1/16,\quad j\ge1 \text{ with }r_j\le t,\\
 & u_x(z)+u_y(z)
 \ge \frac1A\min\{d_t(x,z)+d_t(y,z),A\}
 \ge \frac1A\min\{d_t(x,y),A\}=1,\quad \forall z\in M.
\end{align*}
So, Lemma~\ref{lem:heat-semigroup}
\textup{(i)} implies that
\[
 (P_{r_j,1/2}u_x)(x)+(P_{r_j,1/2}u_y)(x)\ge1.
\]
Hence we may choose \(q=q(j)\in\{x,y\}\) such that
\begin{align}\label{m12}
 m:=(P_{r_j,1/2}u_q)(x)\ge\frac12.
\end{align}

For \(z\in D_{r_j}(q,A)\), by \eqref{eq:heat-center},
\[
d_{r_j}(x,z)
\le d_{r_j}(x,q)+d_{r_j}(q,z)
\le K(R)+A.
\]
Taking
$
h(w)=(u_q(w)-u_q(z))^2\ge0
$
and \(\tau=1/2\) in the Harnack inequality \eqref{eq:heat-harnack},
\[
P_{r_j,1/2}h(x)
\le C(K(R)+A)P_{r_j,1}h(z)
=C_R'V_{q,j}(z).
\]
By Lemma~\ref{lem:heat-semigroup}
\textup{(i)} and Jensen's inequality,
\[
\begin{aligned}
P_{r_j,1/2}h(x)=P_{r_j,1/2}\big[(u_q-u_q(z))^2\big](x)
\ge\big(P_{r_j,1/2}u_q(x)-u_q(z)\big)^2
=(m-u_q(z))^2.
\end{aligned}
\]
Using \eqref{m12} and
$
a^2\ge a-\frac14,
$ we obtain
$
(m-u_q(z))^2
\ge m-u_q(z)-\frac14
\ge\frac14-u_q(z).
$
Combining these three inequalities
\[
C_R'V_{q,j}(z)\ge\frac14-u_q(z).
\]
Since \(H_{r_j,q}^A\ge0\) on \(M\) and  \(H^A_{r_j,q}=A\) outside \(D_{r_j}(q,A)\), we could extend this inequality to the whole \(M\),
\[
 C_R' V_{q,j}\ge \tfrac14-u_q-\frac{H^A_{r_j,q}}{4A}.
\]

We apply \(Q_j\) and evaluate at \(q\), by Lemma~\ref{lem:heat-semigroup}
\textup{(i)}, 
\[
C_R'(Q_jV_{q,j})(q)
\ge\frac14-(Q_ju_q)(q)
-\frac1{4A}(Q_jH_{r_j,q}^A)(q).
\]
Now apply \eqref{eq:heat-sum} twice.
At \(r=t\) and \(r=r_j\):
\[
(Q_ju_q)(q)
=\frac1A(Q_jH_{t,q}^A)(q)
\le\frac{C_*}{A}=\frac1{16},\qquad
\frac1{4A}(Q_jH_{r_j,q}^A)(q)
\le\frac{C_*}{4A}=\frac1{64}.
\]
Combining these estimates, we have
$
 (Q_j V_{q,j})(q)\ge \frac{1}{C_R'}
 \left(\frac14-\frac1{16}-\frac1{64}\right)
 \ge \frac{1}{8C_R'}=:c_R .
$
\end{proof}

\begin{claim}\label{claim:PFV}
$
P_{r_j}F_q-F_q
\ge V_{q,j}-\frac{2C_1r_j}{At}
$ and $\big[Q_j(P_{r_j}F_q-F_q)\big](q)
\ge 
(Q_jV_{q,j})(q)-\frac{2C_1r_j}{At} $.
\end{claim}
\begin{proof}
Applying Claim \ref{eq:heat-drift} with \(a=r_j\), \(r=t\) and \(\tau=1\), we have
\[
P_{r_j}H_{t,q}^A-H_{t,q}^A
\le C_1\frac{r_j}{t}.
\]
Divided by \(A\),
$
P_{r_j}u_q-u_q\le\frac{C_1r_j}{At}.
$
Since \(0\le1-u_q\le1\),
\[
P_{r_j}F_q-F_q
-V_{q,j}
=
-2(1-u_q)(P_{r_j}u_q-u_q)
\ge-\frac{2C_1r_j}{At}.
\]
Consequently, inserting it into \eqref{PFvsV} we prove the first inequality, and the second one follows from Lemma~\ref{lem:heat-semigroup}
\textup{(i)}.
\end{proof}

\begin{definition}[The sum \(E_j\) of the two heat averages]\label{eq:heat-average-sum}
Since the endpoint \(q\) in Claim \ref{eq:heat-gain} may vary with \(j\),
we set
we have
\begin{equation*}
E_j=\sum_{q\in\{x,y\}}(Q_jF_q)(q)
=\sum_{q\in\{x,y\}}Q_j\big[(1-u_q)^2\big](q),
 \qquad 0\le E_j\le2.
\end{equation*}
\end{definition}
At last, we derive the contradiction to the assumption~\ref{eq:heat-center contradiction} and prove Lemma~\ref{lem:nesting}.
By definition, Claim \ref{claim:PFV} and Claim \ref{eq:heat-gain},
\begin{equation}\label{eq:heat-increment}
\begin{split}
E_{j+1}-E_j
&=\sum_{q\in\{x,y\}}\big[Q_j(P_{r_j}F_q-F_q)\big](q)
\ge\sum_{q\in\{x,y\}}
\left((Q_jV_{q,j})(q)-\frac{2C_1r_j}{At}\right)\\
&=\sum_{q\in\{x,y\}}(Q_jV_{q,j})(q)
-\frac{4C_1r_j}{At}
 \ge c_R-\frac{4C_1r_j}{At}.
\end{split}
\end{equation}
If \(2^Ns\le t\), then \(\sum_{j=1}^Nr_j\le2t\).
Summing \eqref{eq:heat-increment} yields
\[
 2\ge E_{N+1}-E_1\ge N c_R-\frac{8C_1}{A}.
\]
Choose an integer \(N_R\ge1\) with \(N_Rc_R>2+8C_1/A\) and set
\(a_R=2^{-N_R}\). If \(s\le a_Rt\), the last inequality with \(N=N_R\)
is impossible. Hence \(d_t(x,y)<A=2R_0\), as required.
\end{proof}

\subsection{Proof of Theorem~\ref{thm:linear}}\label{sec:criterion}

We use the decomposition \(u=v_t+z_t\). To bound the H\"older norm
of \(v_t\), we combine the oscillation estimate \eqref{eq:osc} with
the uniform ball comparison in Lemma~\ref{lem:nesting}.
To prove the approximation estimate
\eqref{eq:aux-approximation} for continuous functions,
we use the trace bound Claim~\ref{eq:reaction}. Together these estimates give
\eqref{eq:main-modulus}.

\medskip
\noindent\textbf{Step 1. The equation for \(v_t\).}
Fix \(0<t\le1\). By \eqref{eq:linearized-equation} and \eqref{eq:form},
\(H=-\rho f=-L_\omega u\) acts on \(W^{1,2}(M)\) by
\[
 \langle H,\xi\rangle=q_\omega(u,\xi),\qquad
 |\langle H,\xi\rangle|\le q_\omega(u)^{1/2}q_\omega(\xi)^{1/2}.
\]
For a fixed metric \(\omega\), by \eqref{eq:dirichlet-energy},
\(H\in W^{-1,2}(M)\) and that the symmetric form
\[
 \mathfrak b_t(v,\xi)=t^{-1}\int_M v\xi\,d\nu+q_\omega(v,\xi)
\]
is continuous and coercive on \(W^{1,2}(M)\). Thus the Lax--Milgram
theorem gives a unique \(z_t\) with
\(\mathfrak b_t(z_t,\xi)=\langle H,\xi\rangle\) for every \(\xi\in W^{1,2}(M)\).
We write
\[
 A_t=(t^{-1}-L_\omega)^{-1},\qquad z_t=A_tH,\qquad
 A_t=t\mathcal R_t\quad\text{on }L^2(\nu).
\]
We will use the symmetry of \(A_t\) on \(L^2(\nu)\)
\(\mathfrak b_t\) 
\[
 \int_M g A_th\,d\nu
 =\mathfrak b_t(A_tg,A_th)=\int_M h A_tg\,d\nu,\quad \forall g,h\in L^2(\nu) .
\]
Choose \(\xi=1\), we have
\(t^{-1}\nu(z_t)=\nu(H)=0\). Compare \(u\) and \(z_t\), we obtain
\[
 (t^{-1}-L_\omega)(u-z_t)=t^{-1}u.
\]
By uniqueness and the normalization of \(u\),
\[
 v_t=\mathcal R_tu=u-z_t,\qquad
 \nu(v_t)=0,\qquad -L_\omega v_t=t^{-1}z_t.
\]
By \eqref{eq:form}, the weak formulation of the equation for \(v_t\) is
\begin{equation}\label{eq:vt-weak}
 q_\omega(v_t,\xi)=t^{-1}\int_M z_t\xi\,d\nu
 \qquad\text{for every }\xi\in W^{1,2}(M).
\end{equation}
If \(E_f(t)<\infty\), then
\(\|t^{-1}z_t\|_\infty=t^{-1}E_f(t)=:K_t\) by Definition \ref{def:resolvent-error}, even when \(f\) is unbounded.
For the fixed
metric, by elliptic regularity, \(v_t\in W^{2,p}(M)\) for every
\(1<p<\infty\), hence \(v_t\) is continuous. We now derive a
H\"older estimate with constants uniform in \(\omega\).

\medskip
\noindent\textbf{Step 2. Oscillation decay for \(v_t\).}
We keep \(t\) fixed and
vary the scale \(r\) of the balls. Let \(R_0\) be the uniform
constant in Lemma~\ref{lem:nesting}. In Proposition~\ref{prop:osc}
take \(R_{\rm in}=2R_0\) and use \(L\) and \(t_0\). Apply
Lemma~\ref{lem:nesting} with \(R=L\), and set
\[
 a=a_L,\qquad r_0=\min\{1,t_L,t_0\},\qquad
 O(r)=\sup_{p\in M}\osc_{D_r(p,2R_0)}v_t .
\]
For \(0<r\le r_0\) we have \(ar\le t_0\) and
\(D_{ar}(p,L)\subset D_r(p,2R_0)\). Thus by \eqref{eq:osc} at scale
\(ar\), with \(\sigma=1\) and \(K_H=K_t\) in \eqref{eq:osc-sources},
\[
 \begin{aligned}
 \osc_{D_{ar}(p,2R_0)}v_t
 \le \theta_{\rm osc}\osc_{D_{ar}(p,L)}v_t+CarK_t
 \le \theta_{\rm osc}\osc_{D_r(p,2R_0)}v_t+CarK_t .
 \end{aligned}
\]
Taking the supremum over \(p\), we obtain
\begin{equation}\label{eq:global-recurrence}
 O(ar)\le\theta_{\rm osc}O(r)+CarK_t .
\end{equation}

We follow the oscillation argument of Caffarelli and
Guti\'errez \cite[\S4, corollary to Theorem~5]{CG}.
Put \(\kappa=(1+b_*)/2\), where \(b_*\) is given by
\eqref{eq:metric-exponent}. Since \(\theta_{\rm osc}<1\), we can
choose \(0<\gamma<\min\{1,\kappa\}\) so that
\(\delta:=\theta_{\rm osc}a^{-\gamma}<1\).
For \(Y(r)=r^{-\gamma}O(r)\), \eqref{eq:global-recurrence} becomes
\[
 Y(ar)\le\delta Y(r)+C(ar)^{1-\gamma}K_t .
\]
Write \(r=a^jR\) with \(j\ge0\) and \(ar_0<R\le r_0\).
Iterating from \(R\) to \(r\) and using \(a^iR\le1\),
\[
 \begin{aligned}
 Y(r)\le\delta^jY(R)
       +CK_t\sum_{i=1}^j\delta^{j-i}(a^iR)^{1-\gamma}
 \le 2(ar_0)^{-\gamma}\|v_t\|_\infty+\frac{C}{1-\delta}K_t .
 \end{aligned}
\]
Here we use \(Y(R)\le 2R^{-\gamma}\|v_t\|_\infty\) and
$
 \sum_{i=1}^j\delta^{j-i}(a^iR)^{1-\gamma}
 \le\sum_{k=0}^{j-1}\delta^k
 =\frac{1-\delta^j}{1-\delta}
 \le\frac1{1-\delta}.
$
Multiplying by \(r^\gamma\) yields
\begin{equation}\label{eq:global-decay}
 O(r)\le Cr^\gamma(\|v_t\|_\infty+K_t),\qquad 0<r\le r_0 .
\end{equation}

\medskip
\noindent\textbf{Step 3. The uniform H\"older estimate.}
We first translate \eqref{eq:global-decay} into an estimate for
the fixed distance \(d_{\omega_0}\). By \eqref{sec3.3balls},
$
 B_{\omega_0}(p,cr^\kappa)\subset D_r(p,1)\subset D_r(p,2R_0).
$
If \(0<d=d_{\omega_0}(p,y)\le cr_0^\kappa/2\), choose
\(r=(2d/c)^{1/\kappa}\). Then \(cr^\kappa=2d\), so
\[
 |v_t(y)-v_t(p)|\le O(r)
 \le C d^{\gamma/\kappa}(\|v_t\|_\infty+K_t).
\]
For \(d>cr_0^\kappa/2\), the same bound follows from
\(|v_t(y)-v_t(p)|\le2\|v_t\|_\infty\).
Thus 
\begin{equation}\label{eq:global-seminorm}
 [v_t]_{C^\alpha(\omega_0)}\le C(\|v_t\|_\infty+K_t),\quad \alpha=\gamma/\kappa\in(0,1).
\end{equation}

\begin{claim}
There is a uniform constant \(C\) such that
\(M_t:=\|v_t\|_\infty\le CK_t\).
\end{claim}
\begin{proof}
Taking \(\xi=v_t\) in the weak equation \eqref{eq:vt-weak} and applying the Poincar\'e
inequality \eqref{eq:global-poincare} to \(v_t\) with $ \nu(v_t)=0$,
\begin{equation}\label{eq:global-l2}
 \|v_t\|_2^2\le Cq_\omega(v_t)
 =Ct^{-1}\int_M v_tz_t\,d\nu\le CK_tM_t .
\end{equation}
Suppose \(M_t>K_t\), we take \(p\) with \(|v_t(p)|=M_t\).
By \eqref{eq:global-seminorm}, \([v_t]_{C^\alpha(\omega_0)}\le2CM_t\).
Choose a uniform \(0<\varepsilon\le1\) with
\(2C\varepsilon^\alpha\le1/2\). Then
\[
 |v_t(y)|\ge M_t-2CM_t\varepsilon^\alpha\ge M_t/2
 \qquad\text{on }B_{\omega_0}(p,\varepsilon).
\]
Integrating over this ball and using \eqref{eq:background-ball-volume}
and \eqref{eq:global-l2}, we find
\[
 c\varepsilon^{2n}M_t^2/4\le\|v_t\|_2^2\le CK_tM_t .
\]
It follows that \(M_t\le CK_t\), which also holds when \(M_t\le K_t\).
\end{proof}
Combining this claim with \eqref{eq:global-seminorm}, we obtain
\[
 \|v_t\|_{C^\alpha(\omega_0)}
 \le M_t+C(M_t+K_t)\le CK_t=Ct^{-1}E_f(t),
\]
which is \eqref{eq:aux-holder}.
If \(n=1\), then \(\omega=\rho\omega_0\), so
\(L_\omega=\Delta_{\omega_0}\). It is simply the Sobolev embedding 
\[
 \|v_t\|_{C^{1/2}(\omega_0)}
 \le C\|v_t\|_{W^{2,2}(\omega_0)}
 \le C\|t^{-1}z_t\|_2\le CK_t .
\]
Thus \eqref{eq:aux-holder} holds also in this case with \(\alpha=1/2\).

\medskip
\noindent\textbf{Step 4. Approximation of continuous functions.}
Fix \(x\in M\) and write \(d_x(y)=d_{\omega_0}(x,y)\).
We first estimate \((\mathcal R_t d_x^2)(x)\) uniformly in \(x\).
For \(g\in C^0(M)\), the function \(w=\mathcal R_tg\) solves
\((I-tL_\omega)w=g\). For the fixed smooth metric, elliptic regularity
gives \(w\in W^{2,p}(M)\) for every \(1<p<\infty\). Taking \(p>n\),
we obtain \(w\in C^0(M)\) by Sobolev embedding. Thus we may evaluate
\(\mathcal R_tg\) at \(x\).

By \eqref{eq:resolvent-order}, \(A_t=t\mathcal R_t\) preserves order and \(A_t1=t\).
By Claim~\ref{eq:reaction} with \(b=t^{-1}\)
\begin{subequations}
\begin{equation}\label{1.4bAZ}
 0\le A_tZ_\omega\le Ct^\eta ,\quad Z_\omega=\rho\tr_\omega\omega_0.
\end{equation}
If \(n=1\), the same order
properties follow from the maximum principle for \(I-t\Delta_{\omega_0}\).
Since \(Z_\omega=1\), we have \(A_tZ_\omega=t\le t^{1/2}\), so
\eqref{1.4bAZ} holds with \(\eta=1/2\).

To apply \(L_\omega\) to a smooth function comparable to \(d_x^2\), choose
\(0<\varepsilon_0<\operatorname{inj}(M,\omega_0)\) and a smooth
nondecreasing function \(\chi\) on \([0,\infty)\) equal to the identity
near zero and constant on \([\varepsilon_0^2,\infty)\).
Then \(b_x=\chi(d_x^2)\) is smooth on \(M\) and
\[
 b_x(x)=0,\qquad b_x(y)\ge c\,d_x(y)^2,\qquad
 -C\omega_0\le\ddc b_x\le C\omega_0 .
\]
Taking the \(\omega\)-trace and multiplying by \(\rho\) gives
\(|L_\omega b_x|\le CZ_\omega\). We compute
\[
 A_tL_\omega b_x=t^{-1}A_tb_x-b_x=\mathcal R_tb_x-b_x.
\]
By \(b_x(x)=0\), \eqref{eq:resolvent-order} and \eqref{1.4bAZ} 
\[
 0\le c(\mathcal R_t d_x^2)(x)
 \le(\mathcal R_tb_x)(x)
 =(A_tL_\omega b_x)(x)\le C(A_tZ_\omega)(x)\le Ct^\eta .
\]
So,
\begin{equation}\label{eq:approx-distance-squared}
 0\le(\mathcal R_t d_x^2)(x)\le Ct^\eta
 \qquad (x\in M,\ 0<t\le1).
\end{equation}
\end{subequations}

Let \(v\in C^0(M)\) and \(r>0\). For each \(y\in M\), divide a minimizing
\(\omega_0\)-geodesic from \(x\) to \(y\) into at most \(1+d_x(y)/r\)
segments of length at most \(r\). The values of \(v\) at the endpoints
of each segment differ by at most \(\Omega_v(r)\). Summing over the
segments 
\[
 |v(y)-v(x)|
 \le \left(1+\frac{d_x(y)}r\right)\Omega_v(r)
 \le 2\left(1+\frac{d_x(y)^2}{r^2}\right)\Omega_v(r).
\]
By \eqref{eq:resolvent-order},
\(\mathcal R_t(v(y)-v(x))=\mathcal R_tv-v(x)\). By \(|\mathcal R_tg_x|\le\mathcal R_t|g_x|\) and 
\eqref{eq:approx-distance-squared},
\[
 \begin{aligned}
 |(\mathcal R_tv)(x)-v(x)|
 &\le \big(\mathcal R_t|v-v(x)|\big)(x)\\
 &\le 2\left((\mathcal R_t1)(x)+\frac{(\mathcal R_t d_x^2)(x)}{r^2}\right)\Omega_v(r)
 \le C\left(1+\frac{t^\eta}{r^2}\right)\Omega_v(r).
 \end{aligned}
\]
Set \(r=t^{\eta/2}\), so that \(t^\eta/r^2=1\). We prove \eqref{eq:aux-approximation}.

\medskip
\noindent\textbf{Step 5. Estimates for \(u\).}
We use \(u=v_t+z_t\) and \(\|z_t\|_\infty=E_f(t)\).

\smallskip
\noindent\emph{Boundedness.}
If \(E_f(1)<\infty\), then \eqref{eq:aux-holder} at \(t=1\) gives
\[
 \|u\|_\infty\le\|v_1\|_\infty+E_f(1)\le CE_f(1).
\]
Conversely, \(\mathcal R_t\) preserves order and constants by
\eqref{eq:resolvent-order}. If \(u\) is bounded, applying \(\mathcal R_t\)
to \(-\|u\|_\infty\le u\le\|u\|_\infty\) yields
\(\|\mathcal R_tu\|_\infty\le\|u\|_\infty\).
Thus \[
E_f(t)
=\|u-\mathcal R_tu\|_\infty
\le\|u\|_\infty+\|\mathcal R_tu\|_\infty
\le2\|u\|_\infty,
\] proving \eqref{eq:main-sup} at \(t=1\).

\smallskip
\noindent\emph{Continuity and the modulus of continuity.}
Suppose \(E_f(t)\to0\). For sufficiently small \(s,t\), both
\(v_s\) and \(v_t\) are continuous by \eqref{eq:aux-holder}. Hence
\[
 \sup_M|v_s-v_t|=\|v_s-v_t\|_\infty\le\|v_s-u\|_\infty+\|u-v_t\|_\infty
=E_f(s)+E_f(t).
\]
It follows that \(v_t\) converges uniformly to a continuous function.
Since \(\|u-v_t\|_\infty\to0\), this limit agrees with \(u\) almost
everywhere. We identify \(u\) with this limit.
Conversely, if \(u\) is continuous, \eqref{eq:aux-approximation} gives
\(E_f(t)\le C\Omega_u(t^{\eta/2})\to0\).

To obtain the other inequality in \eqref{eq:main-modulus}, let
\(d_{\omega_0}(x,y)\le d\). By \eqref{eq:aux-holder},
\[
 \begin{aligned}
 |u(x)-u(y)|
 &\le |z_t(x)|+|v_t(x)-v_t(y)|+|z_t(y)|\\
 &\le 2E_f(t)+d^\alpha[v_t]_{C^\alpha(\omega_0)}
 \le (2+Ct^{-1}d^\alpha)E_f(t).
 \end{aligned}
\]
Taking the supremum over these pairs and choosing \(d=t^{1/\alpha}\), \(\Omega_u(t^{1/\alpha})\le CE_f(t)\).

\smallskip
\noindent\emph{H\"older continuity.}
If \(E_f(t)\le At^\sigma\) for \(0<t\le1\), then \(E_f(t)\to0\),
so \(u\) is continuous. With \(t=d^\alpha\), \eqref{eq:main-modulus}
yields
\[
 \Omega_u(d)\le CE_f(d^\alpha)\le CAd^{\alpha\sigma},
 \qquad 0<d\le1 .
\]
For \(d>1\), \eqref{eq:main-sup} gives
\(\Omega_u(d)\le2\|u\|_\infty\le CE_f(1)\le CA\).
Together these bounds prove \eqref{eq:main-power}.

To prove \eqref{eq:main-holder-equiv}, suppose first that
\(u\in C^\gamma(\omega_0)\) for some \(0<\gamma\le1\).
By \eqref{eq:main-modulus},
\[
 E_f(t)\le C\Omega_u(t^{\eta/2})
 \le C[u]_{C^\gamma(\omega_0)}t^{\gamma\eta/2}.
\]
Conversely, suppose \(E_f(t)=O(t^\sigma)\) as \(t\downarrow0\)
for some \(\sigma>0\). Decreasing \(\sigma\) if necessary, we may
assume \(\sigma\le1\). Since \(E_f(t)\to0\), \(u\) is continuous.
By \eqref{eq:main-modulus},
\(\Omega_u(d)\le CE_f(d^\alpha)=O(d^{\alpha\sigma})\) as \(d\downarrow0\).
Thus \(u\in C^{\alpha\sigma}(\omega_0)\).

\subsubsection{Proof of Corollary~\ref{cor:pointwise-data}}
By positivity of \(A_t\) and \(H=-\rho f\),
\[
 |z_t|=|A_tH|\le A_t(\rho |f|).
\]
If \(|f|\le K\), then \(\rho|f|\le\Lambda K\), by \(A_t1=t\),
\(E_f(t)\le\Lambda Kt\). If \(|f|\le K\tr_\omega\omega_0\),
then \(\rho|f|\le KZ_\omega\), and the trace bound in Step~4 gives
\[
 E_f(t)\le K\|A_tZ_\omega\|_\infty\le CKt^\eta .
\]
Applying \eqref{eq:main-power} with \(\sigma=1\) and \(\sigma=\eta\),
respectively, proves \eqref{eq:main-volume} and \eqref{eq:main-trace}.

\subsection{From Theorem~\ref{thm:linear} to mixed measure estimates}\label{sec:cap-data}
Throughout the rest of this section, \(\omega,f,u\) are as in
Theorem~\ref{thm:linear}. By this theorem, it suffices to
estimate \(E_f(t)\) under various assumptions on the
right-hand side \(f\).

\subsubsection{Testing the mixed Monge--Amp\`ere measure}
Let \(\psi\) be a bounded \(\omega_0\)-plurisubharmonic function as in
Theorem~\ref{thm:capacity-data}.
By \eqref{eq:metric-density} and \eqref{eq:background-measure},
\(\omega^n=\rho\,d\nu\). The trace formula for \((1,1)\)-forms,
\eqref{eq:linearized-operator} and \eqref{eq:trace-source} give
\[
 n\,\omega_0\wedge\omega^{n-1}=Z_\omega\,d\nu,\qquad
 n\,\ddc\xi\wedge\omega^{n-1}=(L_\omega\xi)\,d\nu
 \quad (\xi\in C^\infty(M)).
\]
Writing \(\omega_\psi=\omega_0+\ddc\psi\) and integrating by parts
in the sense of distributions, we obtain
\begin{subequations}
\begin{equation}\label{eq:mixed-test}
 n\int_M \xi\,\omega_\psi\wedge\omega^{n-1}
 =\int_M \xi Z_\omega\,d\nu+\int_M\psi L_\omega\xi\,d\nu .
\end{equation}
For \(0<t\le1\) and \(\chi\in C^\infty(M)\), \(A_t\chi\) is smooth by
elliptic regularity. By \eqref{eq:resolvent-order},
\[
 L_\omega A_t=t^{-1}A_t-I=\mathcal R_t-I .
\]
In \eqref{eq:mixed-test}, letting \(\xi=A_t\chi\) and using the
self-adjointness of \(A_t\) and \(\mathcal R_t\) on \(L^2(\nu)\)
from \eqref{eq:form} and Step~1 of Section~\ref{sec:criterion}, we obtain
\begin{equation}\label{eq:mixed-test-At}
 \begin{aligned}
 n\int_M (A_t\chi)\,\omega_\psi\wedge\omega^{n-1}
 &=\int_M Z_\omega A_t\chi\,d\nu
   +\int_M\psi(\mathcal R_t\chi-\chi)\,d\nu\\
 &=\int_M \chi\bigl(A_tZ_\omega+\mathcal R_t\psi-\psi\bigr)\,d\nu .
 \end{aligned}
\end{equation}
\end{subequations}

\subsubsection{Proof of Theorem~\ref{thm:capacity-data}}
We first estimate \(E_f(t)\) for a bounded potential \(\psi\).
The continuity of \(\psi\) is used only to estimate
\(\|\mathcal R_t\psi-\psi\|_\infty\) in terms of
its modulus of continuity.

\medskip
\noindent\textbf{Step 1. Comparison against smooth test functions.}
Fix \(0<t\le1\) and a smooth function \(\chi\ge0\).
The function \(\xi=A_t\chi\) is smooth and nonnegative by elliptic
regularity and \eqref{eq:resolvent-order}. Testing the equation for
\(z_t\) in Definition~\ref{def:resolvent-error} against \(\xi\) and
using \eqref{eq:form}, \((t^{-1}-L_\omega)\xi=\chi\) and
\(H=-\rho f\) from Definition~\ref{auxiliary function}, we obtain
\begin{subequations}
\begin{equation}\label{eq:zt-test}
 \begin{aligned}
 \int_M z_t\chi\,d\nu
 &=t^{-1}\int_M z_t\xi\,d\nu+q_\omega(z_t,\xi)\\
 &=\int_M H\xi\,d\nu=-\int_M \rho f A_t\chi\,d\nu .
 \end{aligned}
\end{equation}

Recall that \(\omega^n=\rho\,d\nu\) by \eqref{eq:metric-density}
and \eqref{eq:background-measure}.
By \eqref{eq:source-bound}, \eqref{eq:window}, \eqref{eq:trace-source}
and the mixed measure hypothesis of Theorem~\ref{thm:capacity-data},
\[
 \begin{aligned}
 \pm H\,d\nu
 &\le |f|\,\omega^n
 \le (\Lambda a+KZ_\omega)\,d\nu+|g|\,\omega^n\\
 &\le (\Lambda a+KZ_\omega)\,d\nu
        +nB\,\omega_\psi\wedge\omega^{n-1}.
 \end{aligned}
\]

By symmetry of \(A_t\) (Step~1 of Section~\ref{sec:criterion}) and
\(A_t1=t\) from \eqref{eq:resolvent-order}, we have
\[
 \int_M (\Lambda a+KZ_\omega)\xi\,d\nu
 =\int_M (\Lambda at+KA_tZ_\omega)\chi\,d\nu .
\]
Testing the two measure inequalities against \(\xi\) and using
\eqref{eq:zt-test} and \eqref{eq:mixed-test-At}, we obtain
\[
 \pm\int_M z_t\chi\,d\nu
 \le\int_M\bigl[\Lambda at+(K+B)A_tZ_\omega
              +B(\mathcal R_t\psi-\psi)\bigr]\chi\,d\nu .
\]
Since this holds for every smooth \(\chi\ge0\) and \(z_t=A_tH\),
\begin{equation}\label{eq:aux-comparison}
 |A_tH|\le \Lambda at+(K+B)A_tZ_\omega
                       +B(\mathcal R_t\psi-\psi)\quad\text{a.e.}
\end{equation}
\end{subequations}

By Definition~\ref{def:resolvent-error}, \(E_f(t)=\|A_tH\|_\infty\).
Taking the \(L^\infty\) norm in \eqref{eq:aux-comparison} and using
the trace estimate \eqref{1.4bAZ},
we obtain
\begin{equation}\label{eq:aux-reduction}
 E_f(t)\le C\big[at+(K+B)t^\eta\big]
                  +B\|\mathcal R_t\psi-\psi\|_\infty .
\end{equation}

\medskip
\noindent\textbf{Step 2. Boundedness.}
For bounded \(\psi\), by \eqref{eq:resolvent-order},
\(\inf_M\psi\le\mathcal R_t\psi\le\sup_M\psi\).
Hence \(\|\mathcal R_t\psi-\psi\|_\infty\le\osc_M\psi\).
Using
\eqref{eq:main-sup} and taking \(t=1\) in \eqref{eq:aux-reduction}, we obtain \eqref{eq:capacity-sup},
\[
 \|u\|_\infty\le CE_f(1)
 \le C\big[a+K+B(1+\osc_M\psi)\big].
\]

\medskip
\noindent\textbf{Step 3. Continuity and H\"older continuity.}
If \(\psi\) is continuous, \eqref{eq:aux-approximation} gives
\(\|\mathcal R_t\psi-\psi\|_\infty\le C\Omega_\psi(t^{\eta/2})\).
Inserting this in \eqref{eq:aux-reduction} proves \eqref{eq:aux-error}.
In particular \(E_f(t)\to0\), so Theorem~\ref{thm:linear} gives
continuity of \(u\). For \(0<d\le1\) put \(t=d^\alpha\), so that
\(t^{1/\alpha}=d\). The first inequality in \eqref{eq:main-modulus}
then gives \eqref{eq:capacity-modulus},
\[
 \Omega_u(d)\le CE_f(d^\alpha)
 \le C\big[ad^\alpha+(K+B)d^{\alpha\eta}
              +B\Omega_\psi(d^{\alpha\eta/2})\big].
\]
Finally, for \(\psi\in C^\gamma(\omega_0)\) with \(0<\gamma\le1\),
set \(\sigma=\eta\gamma/2\). Then \(t\le t^\eta\le t^\sigma\) and
\(\Omega_\psi(t^{\eta/2})\le [\psi]_{C^\gamma(\omega_0)}t^\sigma\).
Thus by \eqref{eq:aux-error}, 
\[
 E_f(t)\le C\big[a+K+B(1+[\psi]_{C^\gamma(\omega_0)})\big]t^\sigma .
\]
Applying \eqref{eq:main-power} proves
\(u\in C^{\alpha\eta\gamma/2}(\omega_0)\).

\subsubsection{Testing the approximation estimate on distance functions}
\begin{proposition}[Characterization of the uniform approximation estimate]
\label{prop:approx-trace}\label{lem:approx-trace}
Fix \(0<\eta<1\) and let \(\mathcal F\) be any family of smooth
K\"ahler metrics on \(M\). Write \(d_x(y)=d_{\omega_0}(x,y)\).
The following conditions are equivalent. In each condition there is a
constant \(C>0\) such that the estimate holds for all
\(\omega\in\mathcal F\) and \(0<t\le1\).
\renewcommand{\theenumi}{\roman{enumi}}
\renewcommand{\labelenumi}{\textup{(\theenumi)}}
\begin{enumerate}
\setlength{\itemsep}{0.25em}
\item\label{item:uniform-trace}\textup{\textbf{Trace estimate.}}
\(\displaystyle \|A_tZ_\omega\|_\infty\le Ct^\eta.\)
\item\label{item:uniform-approximation}\textup{\textbf{Approximation estimate.}}
\(\displaystyle \|\mathcal R_t v-v\|_\infty\le C\Omega_v(t^{\eta/2})
\quad\text{for all }v\in C^0(M).\)
\item\label{item:distance-approximation}\textup{\textbf{Distance function estimate.}}
\(\displaystyle \sup_{x\in M}\|\mathcal R_t d_x-d_x\|_\infty\le Ct^{\eta/2}.\)
\end{enumerate}
\end{proposition}
\begin{proof}
\textbf{Step 1.} \textup{(\ref{item:uniform-trace})}
\(\Longrightarrow\) \textup{(\ref{item:uniform-approximation}).}
By \eqref{eq:resolvent-order} and \eqref{eq:trace-source},
\(A_tZ_\omega\ge0\), so \textup{(\ref{item:uniform-trace})} gives
\eqref{1.4bAZ}. Step~4 of Section~\ref{sec:criterion} deduces
\eqref{eq:aux-approximation} from this bound via the squared distance
estimate \eqref{eq:approx-distance-squared}. The constants are uniform
in \(\mathcal F\) since the only other inputs are
\eqref{eq:resolvent-order} and the fixed background geometry.

\medskip
\noindent\textbf{Step 2.} \textup{(\ref{item:uniform-approximation})}
\(\Longrightarrow\) \textup{(\ref{item:distance-approximation}).}
By the triangle inequality, \(|d_x(y)-d_x(z)|\le d_{\omega_0}(y,z)\),
so \(\Omega_{d_x}(s)\le s\) for every \(x\in M\). Taking \(v=d_x\) in
\textup{(\ref{item:uniform-approximation})} gives
\[
 \|\mathcal R_t d_x-d_x\|_\infty
 \le C\Omega_{d_x}(t^{\eta/2})\le Ct^{\eta/2}.
\]
Taking the supremum over \(x\) proves \textup{(\ref{item:distance-approximation})}.

\medskip
\noindent\textbf{Step 3.} \textup{(\ref{item:distance-approximation})}
\(\Longrightarrow\) \textup{(\ref{item:uniform-trace}).}
Assume \textup{(\ref{item:distance-approximation})} with constant
\(C_0\ge1\). Fix \(\omega\in\mathcal F\) and \(0<t\le1\), and put
\(U_t=A_tZ_\omega\ge0\).
As in Step~4 of Section~\ref{sec:criterion}, \(U_t=t\mathcal R_tZ_\omega\)
and \(\mathcal R_t d_x\) are continuous. Choose \(x\) with
\(U_t(x)=\max_M U_t=m\) and set \(w=\mathcal R_t d_x\).
By \eqref{eq:resolvent} and \eqref{eq:resolvent-order},
\begin{subequations}
\begin{equation}\label{eq:trace-equations}
 (t^{-1}-L_\omega)U_t=Z_\omega,\qquad
 (t^{-1}-L_\omega)w=t^{-1}d_x .
\end{equation}
Since \textup{(\ref{item:distance-approximation})} holds uniformly in
\(x\), it applies at this maximum point and gives
\[
 \|w-d_x\|_\infty\le C_0t^{\eta/2}=\frac r3,
 \qquad r=3C_0t^{\eta/2}.
\]
Put \(B=B_{\omega_0}(x,r)\).
At \(y=x\), the complex Hessian in \(y\) of \(d_x(y)^2\) is a positive
multiple of \(\omega_0\). By compactness, we can choose \(t_0\in(0,1]\)
independently of \(x\) and \(\omega\) so that for \(0<t\le t_0\),
\(r<\operatorname{inj}(M,\omega_0)\) and
\(\ddc d_x^2\ge c\omega_0\) on \(\overline B\).
For these \(t\), the bound on \(w-d_x\) gives
\begin{equation}\label{eq:trace-boundary}
 w(x)\le \frac r3,\qquad w\ge \frac{2r}3\quad\text{on }\partial B.
\end{equation}
Taking the \(\omega\)-trace of the Hessian bound and using
\eqref{eq:laplacians}, \eqref{eq:linearized-operator} and
\eqref{eq:trace-source}, we obtain
\begin{equation}\label{eq:trace-distance-hessian}
 L_\omega d_x^2=\rho\tr_\omega\ddc d_x^2
 \ge c\rho\tr_\omega\omega_0=cZ_\omega\quad\text{in }B .
\end{equation}

We define an auxiliary function
\[
 W=\frac{r^2-d_x^2}{c}+\frac{3m}{2r}w\quad\text{on }\overline B.
\]
By \eqref{eq:trace-boundary}, \(W\ge (3m/2r)(2r/3)=m\ge U_t\)
on \(\partial B\). In \(B\), by \eqref{eq:trace-equations} and
\eqref{eq:trace-distance-hessian},
\[
 (t^{-1}-L_\omega)W
 =\frac{r^2-d_x^2}{ct}+\frac{L_\omega d_x^2}{c}
      +\frac{3m}{2rt}d_x
 \ge Z_\omega=(t^{-1}-L_\omega)U_t .
\]
By the weak maximum principle, \(U_t\le W\) in \(B\).
Evaluating at \(x\) and using \eqref{eq:trace-boundary} again, we find
\[
 m=U_t(x)\le W(x)=\frac{r^2}{c}+\frac{3m}{2r}w(x)
 \le\frac{r^2}{c}+\frac m2 .
\]
Since \(r=3C_0t^{\eta/2}\), this yields
\begin{equation}\label{eq:trace-small-time}
 \|U_t\|_\infty=m\le\frac{2r^2}{c}
 =\frac{18C_0^2}{c}\,t^\eta,\qquad 0<t\le t_0 .
\end{equation}
\end{subequations}

\smallskip
\noindent\emph{The remaining range of \(t\).}
For \(t_0\le t\le1\), we compare the first equation in \eqref{eq:trace-equations}
at \(t\) and \(t_0\)
\[
 (t^{-1}-L_\omega)(U_t-U_{t_0})=(t_0^{-1}-t^{-1})U_{t_0}.
\]
Applying \(A_t\) yields
\(U_t=U_{t_0}+(t_0^{-1}-t^{-1})A_tU_{t_0}\).
Since \(t_0^{-1}-t^{-1}\ge0\), we use order preservation and \(A_t1=t\)
from \eqref{eq:resolvent-order}, then apply \eqref{eq:trace-small-time}
at \(t_0\) to obtain
\[
 \|U_t\|_\infty
 \le \bigl[1+(t_0^{-1}-t^{-1})t\bigr]\|U_{t_0}\|_\infty
 =\frac{t}{t_0}\|U_{t_0}\|_\infty
 \le C\,t_0^{\eta-1}t .
\]
Since \(t\le t^\eta\) and \(t_0\) is independent of \(\omega\), with \eqref{eq:trace-small-time}, we prove
\textup{(\ref{item:uniform-trace})} for all \(0<t\le1\).
\end{proof}

\subsubsection{Proof of Corollary~\ref{cor:source-data}\textup{(\ref{cor:aux-potential})}}
The condition \eqref{eq:aux-domination} allows us to choose the
auxiliary potential independently of \(\omega\) when \(g\) is fixed.
After normalization it has the form of the domination in
Ko{\l}odziej's subsolution problem \cite[Question~15]{DGZ2016}.
For the corresponding result for the complex Monge--Amp\`ere (CMA)
equation with a H\"older continuous subsolution, see
\cite[Theorem~B]{DDGHKZ2014}.

We show that \eqref{eq:aux-domination} implies the mixed measure bound
in Theorem~\ref{thm:capacity-data}. If \(B=0\), then \(g=0\)
almost everywhere and that bound holds with \(B=0\).
Suppose \(B>0\). With respect to the common measure \(d\nu\)
we have
\[
 \omega_\psi^n\ge (|g|/B)^n\,d\nu,\qquad
 \omega^n=\rho\,d\nu.
\]
For \(n\ge2\), we apply the mixed Monge--Amp\`ere inequality
\cite[Theorem~1.2]{Dinew2009} to bounded local potentials of
\(\omega_\psi\) and \(\omega\):
\begin{equation}\label{eq:aux-mixed}
 B\,\omega_\psi\wedge\omega^{n-1}
 \ge |g|\rho^{1-1/n}\,d\nu
 =|g|\rho^{-1/n}\,\omega^n
 \ge \Lambda^{-1/n}|g|\,\omega^n .
\end{equation}
For \(n=1\), the first inequality is \eqref{eq:aux-domination}
itself. In every dimension,
\[
 |g|\,\omega^n\le n\widetilde B\,\omega_\psi\wedge\omega^{n-1},
 \qquad \widetilde B=\Lambda^{1/n}B/n .
\]
Theorem~\ref{thm:capacity-data} now implies all three conclusions,
since \(\widetilde B\) is a fixed multiple of \(B\).

\subsubsection{Strictness of the mixed measure condition}\label{sec:mixed-strict}
For \(n\ge2\) the mixed measure hypothesis in Theorem~\ref{thm:capacity-data} does not imply
\eqref{eq:aux-domination}. We can see this from the following example. On a flat complex torus we take
\(\omega=\omega_0\) and let \(\chi\) be a nonnegative smooth cutoff
supported in a coordinate ball and equal to one near its center.

Put \(\psi=\varepsilon\chi|z_1|\), extended by zero.
Since \(\ddc |z_1|\ge0\) and the first derivatives of \(|z_1|\)
are bounded, by the product rule,
\(\ddc(\chi |z_1|)\ge-C\omega_0\). Hence \(\psi\) is
\(\omega_0\)-PSH for small \(\varepsilon>0\).

Set \(u=\psi-\nu(\psi)\) and \(f=\Delta_\varphi\psi\).
Near the center \(f=c\varepsilon/|z_1|\), with no mass on
\(\{z_1=0\}\).
In polar coordinates in \(z_1\), local integrability of
\(f^{p}\) is equivalent to the finiteness of
\(\int_0^\delta r^{1-p}\,dr\). Thus 
\begin{align}\label{f1n}
f\in L^1(\nu)\setminus L^n(\nu).\
\end{align}

The function \(u\) is Lipschitz and \(\int_M f\,\omega^n=0\)
by integration by parts. Since
\[
 0\le n\,\omega_\psi\wedge\omega^{n-1}=(n+f)\,\omega^n ,
\]
we have \(|f|\le n+(n+f)\). Theorem~\ref{thm:capacity-data} applies
with \(a=n\), \(K=0\), \(B=1\) and \(g=n+f\).

On the other hand, we assume \eqref{eq:aux-domination} holds, after integrating,
\(\|g\|_n^n\le B^n\int_M\omega_\psi^n=B^n\).
For a fixed smooth metric the trace is bounded, so any such
decomposition \eqref{eq:source-bound} would imply \[f\in L^n(\nu).\]
But, from construction \eqref{f1n}, it is a contradiction, So, the condition \eqref{eq:aux-domination} can not hold.

\subsubsection{Proof of Corollary~\ref{cor:source-data}\textup{(\ref{cor:kol-condition-a})}}
\begin{definition}\label{Condition A}
We recall Ko{\l}odziej's Condition~(A) \cite[(2.1.3)]{Kol98}.
A probability density \(F\) with respect to \(\nu\) satisfies
Condition~(A) if there are smooth positive \(F_j\to F\) in \(L^1(\nu)\),
a cover by strictly pseudoconvex coordinate patches \(V_s\), a constant
\(A>0\) and an increasing function \(h\colon(0,\infty)\to(1,\infty)\)
such that
\begin{equation}\label{eq:kol-condition-a}
 \int_1^\infty\frac{dy}{y h(y)^{1/n}}<\infty,\qquad
 \int_E F_j\,d\nu\le
 \frac{A\,\operatorname{cap}(E,V_s)}
 {h(\operatorname{cap}(E,V_s)^{-1/n})}
\end{equation}
for every \(j,s\) and every regular compact set \(E\Subset V_s\).
Here \(\operatorname{cap}\) denotes relative Bedford--Taylor capacity
and the right-hand side is zero for sets of zero capacity. A change
of normalization of \(\ddc\) is absorbed into \(A\) and \(h\).
\end{definition}

Set \(B=\|g\|_n>0\). Then \(F=|g|^n/B^n\) has integral one
with respect to \(\nu\). Since \(F\) satisfies Condition~(A), by
\cite[\S2.3 and Theorem~2.4.2]{Kol98}, there exists a continuous
\(\omega_0\)-PSH function \(\psi\) with
\[
 \omega_\psi^n=F\,d\nu,\qquad \osc_M\psi\le C ,
\]
where \(C\) depends only on the fixed data and the data in
Condition~(A). Multiplying by \(B^n\) shows that
\eqref{eq:aux-domination} holds with equality. Applying
Corollary~\ref{cor:source-data}\textup{(\ref{cor:aux-potential})}
with \(a=0\), we have continuity of \(u\) and
\[
 \|u\|_\infty\le C\big[K+B(1+\osc_M\psi)\big]
 \le C(K+\|g\|_n).\qedhere
\]

\begin{remark}[Alternatives to Condition~(A)]\label{rem:condition-a-alternatives}
In Corollary~\ref{cor:source-data}\textup{(\ref{cor:kol-condition-a})},
one may replace Condition~(A) by any hypothesis on
\(F=|g|^n/\|g\|_n^n\) that guarantees a solution
\(\psi\in C^0(M)\cap\operatorname{PSH}(M,\omega_0)\) satisfying
\[
 \omega_\psi^n=F\,d\nu,\qquad \osc_M\psi\le C_0 .
\]
Indeed, \eqref{eq:aux-domination} holds with equality for \(B=\|g\|_n\).
Even if \(\psi\) is only bounded,
Corollary~\ref{cor:source-data}\textup{(\ref{cor:aux-potential})}
and \eqref{eq:capacity-sup} give \(\|u\|_\infty\le C(K+\|g\|_n)\),
where \(C\) depends only on the fixed data and \(C_0\).
If \(\psi\) is continuous, then \eqref{eq:capacity-modulus} also
gives a modulus of continuity for \(u\).
\end{remark}

\subsubsection{Proof of Corollary~\ref{cor:source-data}\textup{(\ref{cor:lp-data})}}
\label{sec:lp-proof}

\begin{claim}[Truncation estimate]\label{cl:integrable-error}
Let \(\omega,f,u\) be as in Theorem~\ref{thm:linear} and fix \(K\ge0\).
Suppose that for each \(0<t\le1\) there are \(a=a(t)\ge0\),
\(B=B(t)\ge0\), a measurable function \(h_t\) and a bounded
\(\psi_t\in\operatorname{PSH}(M,\omega_0)\) such that \eqref{eq:source-bound} and \eqref{eq:aux-domination} hold with $g=h_t$
\[
 |f|\le a+K\tr_\omega\omega_0+|h_t|,\qquad
 |h_t|^n\,d\nu\le B^n\omega_{\psi_t}^n .
\]
Then
\begin{equation}\label{eq:integrable-error}
 E_f(t)\le C\big[at+Kt^\eta+B(1+\osc_M\psi_t)\big],\qquad 0<t\le1 .
\end{equation}
Only the oscillation of \(\psi_t\) is needed, even if \(\psi_t\) is discontinuous.
If
\[
 t\,a(t)\longrightarrow0,\qquad
 B(t)\bigl(1+\osc_M\psi_t\bigr)\longrightarrow0
 \qquad\text{as }t\downarrow0,
\]
then \(u\) is continuous and
\(\Omega_u(d)\le CE_f(d^\alpha)\) for \(0<d\le1\).
\end{claim}

\begin{proof}
As in the proof of Corollary~\ref{cor:source-data}\textup{(\ref{cor:aux-potential})},
the mixed measure inequality \eqref{eq:aux-mixed} gives
\[
 |h_t|\,\omega^n\le n\widetilde B\,\omega_{\psi_t}\wedge\omega^{n-1},
 \qquad \widetilde B=\frac{\Lambda^{1/n}}{n}B .
\]
Applying \eqref{eq:aux-reduction} with \(\widetilde B\) and \(\psi_t\),
we obtain
\[
 E_f(t)\le C\big[at+(K+\widetilde B)t^\eta\big]
       +\widetilde B\|\mathcal R_t\psi_t-\psi_t\|_\infty .
\]
By \eqref{eq:resolvent-order}, \(\mathcal R_t\) preserves order and
constants. Thus
\[
 \inf_M\psi_t\le\mathcal R_t\psi_t\le\sup_M\psi_t,\qquad
 \|\mathcal R_t\psi_t-\psi_t\|_\infty\le\osc_M\psi_t .
\]
Substituting this bound and using \(t^\eta\le1\), we get 
\eqref{eq:integrable-error}. Under the two limit assumptions,
\(E_f(t)\to0\). From Theorem~\ref{thm:linear}, we have continuity of \(u\),
and taking \(t=d^\alpha\) in \eqref{eq:main-modulus}, we prove the
modulus estimate.
\end{proof}

We use Claim~\ref{cl:integrable-error}, which follows from
\eqref{eq:aux-reduction} in the proof of Theorem~\ref{thm:capacity-data},
to establish the hypothesis \(E_f(t)\le At^\sigma\) of
\eqref{eq:main-power} in Theorem~\ref{thm:linear}.
To apply the claim, we verify
\eqref{eq:source-bound} and \eqref{eq:aux-domination} at each
scale \(t\), with \(g\) replaced by its truncation \(h_t\).

\medskip
\noindent\textbf{Step 1. Verification of \eqref{eq:source-bound}.}
Two cases in Corollary~\ref{cor:source-data}\textup{(\ref{cor:lp-data})} can be combined into the condition \[|f|\le K\tr_\omega\omega_0+|g|,\qquad g\in L^p(\nu),\qquad n<p<\infty.\] This includes \eqref{eq:lp-volume} by taking
\(K=0\) and \(g=f\). 

Fix \(n<q<p\).
For \(0<t\le1\), we set
\[
h_t(x)=
\begin{cases}
g(x),& |g(x)|>a,\\
0,& |g(x)|\le a.
\end{cases}\qquad
 B=at=Gt^{1-q/p},\qquad a=Gt^{-q/p},\qquad  G=\|g\|_p.
\]
Since \(|g|\le a+|h_t|\), we obtain the first inequality required
in Claim~\ref{cl:integrable-error},
\[
 |f|\le a+K\tr_\omega\omega_0+|h_t|.
\]
From this choice of \(a\), we have \(\|h_t\|_q\le at\), since \(q-p<0\) and
\[
 \|h_t\|_q^q
 =\int_{\{|g|>a\}}|g|^{q-p}|g|^p\,d\nu
 \le a^{q-p}G^p=(at)^q=B^q .
\]
If \(G=0\), then \(a=B=0\) and \(h_t=0\) almost everywhere.

\medskip
\noindent\textbf{Step 2. Verification of \eqref{eq:aux-domination}.}
For \(B>0\) set
\[
 F_t=\frac{|h_t|^n}{B^n}+1-\frac{\|h_t\|_n^n}{B^n}.
\]
Since \(\nu(M)=1\) and \(q>n\), we have
\(\|h_t\|_n\le\|h_t\|_q\le B\). Hence
\[
 F_t\ge\frac{|h_t|^n}{B^n},\qquad
 \int_M F_t\,d\nu=1,\qquad
 \|F_t\|_{q/n}\le\frac{\|h_t\|_q^n}{B^n}+1\le2 .
\]
Since \(q/n>1\), Ko{\l}odziej's existence theorem
and \(L^\infty\) estimate \cite[\S\S2.3--2.5]{Kol98} imply
\(\psi_t\in\operatorname{PSH}(M,\omega_0)\) satisfying
\[
 \omega_{\psi_t}^n=F_t\,d\nu,\qquad \osc_M\psi_t\le C_q .
\]
So,
\( B^n\omega_{\psi_t}^n=B^n F_t\,d\nu\geq |h_t|^n\,d\nu\), the second hypothesis of
Claim~\ref{cl:integrable-error}. For \(B=0\) take \(\psi_t=0\).

\medskip
\noindent\textbf{Step 3. Application of \eqref{eq:main-power}.}
We now apply \eqref{eq:integrable-error} of Claim~\ref{cl:integrable-error}.
By construction above,
\begin{equation}\label{eq:lp-inverse}
 \begin{aligned}
 E_f(t)\le C\big[at+Kt^\eta+B(1+\osc_M\psi_t)\big]
       \le C_q\big[Kt^\eta+\|g\|_p t^{1-q/p}\big] .
 \end{aligned}
\end{equation}
Since \(q<p\), both \(at\) and \(B(1+\osc_M\psi_t)\) tend to zero.
To obtain the exponents in Corollary~\ref{cor:source-data}\textup{(\ref{cor:lp-data})},
take \(q=(n+p)/2\), so that \[\theta=1-q/p=(1-n/p)/2\in(0,1).\]

For \(K=0\) and \(g=f\), \eqref{eq:lp-inverse} becomes
\[E_f(t)\le C_p\|f\|_p t^\theta.\] Applying \eqref{eq:main-power}
with \(\sigma=\theta\) proves \eqref{eq:lp-volume} since
\(\alpha\theta=\alpha_p\).

For general \(K\ge0\), take \(\sigma=\min\{\eta,\theta\}\).
Both \(t^\eta\) and \(t^\theta\) are at most \(t^\sigma\), so
\eqref{eq:lp-inverse} implies \[E_f(t)\le C_p(K+\|g\|_p)t^\sigma.\]
Now from \eqref{eq:main-power}, we get \eqref{eq:lp-mixed} with
\(\alpha\sigma=\beta_p\).

More generally, if \(0<\gamma<\alpha(1-n/p)\), take
\(q=p(1-\gamma/\alpha)\in(n,p)\) in \eqref{eq:lp-inverse}.
With \(K=0\) and \(g=f\), \eqref{eq:main-power} with
\(\sigma=1-q/p=\gamma/\alpha\) gives
\(\|u\|_{C^\gamma(\omega_0)}\le C_{p,\gamma}\|f\|_p\).

\subsection{Proof of Corollary~\ref{cor:source-data}\textup{(\ref{prop:log-data})}}\label{sec:log-data}

By \eqref{eq:main-sup} and \eqref{eq:main-modulus} in
Theorem~\ref{thm:linear}, it suffices to prove the decay estimate
\eqref{eq:log-tail} for \(E_f(t)\), which was defined in Definition~\ref{def:resolvent-error}. That is 
\[
E_f(t)\le C\big(\log(e/t)\big)^{-\delta}.
\]
For \(n\ge2\), we use the Bedford--Taylor capacity of projections
onto \(\C^{n-1}\) to prove the averaged volume estimate
\eqref{eq:averaged-volume}. This implies the \(L^{n/(n-1)}(\nu)\)
bound \eqref{eq:integrated-heat} for the time integral of the heat
kernel. For \(n=1\) we proceed directly to Claim~\ref{cl:log-band}.

\subsubsection{Averaged volume estimate}
\begin{lemma}\label{lem:averaged-volume}
Suppose \(n\ge2\). There are uniform constants \(0<a<1\),
\(0<r_0\le t_*\) and \(C>0\) such that
\begin{equation}\label{eq:averaged-volume}
 \sum_{j=0}^{J-1}
 \left(\frac{r_j^n}{V_{r_j}(x)}\right)^{1/(n-1)}
 \le CJ,\qquad r_j=a^jr_0, \qquad x\in M,\quad J\ge1 .
\end{equation}
\end{lemma}

\begin{proof}
\textbf{Step 1. A cutoff on the auxiliary ball.}
Fix \(x\in M\) and take \(0<r\le t_*\) sufficiently small throughout
this step. Write \(D(s)=D_r(x,s)\) and \(V_r=V_r(x)\).
Let \(R_0\) be as in Lemma~\ref{lem:nesting}. In Lemma~\ref{lem:median}, we take
\[
 p=x,\qquad t=r,\qquad R_{\rm in}=2R_0 .
\]
Write \(R_{\rm med}\) for the radius of \(B\) in \eqref{eq:median-balls}.
Following \eqref{eq:median-radius}, we choose
\[
R_{\rm in}+4C_0+1<R_{\rm med},\qquad D_{\rm med}=D(R_{\rm med}).
\]
Let \(r_*\) be the uniform background radius in
Proposition~\ref{prop:localization}, chosen in \eqref{eq:hol-chart}.
For the radius \(R>8R_{\rm med}\) fixed below, assume
\(CRr^{\eta/2}<r_*\) with \(C\) as in \eqref{sec3.3balls}. Then
\[
 D(R_{\rm in})\subset D_{\rm med}\subset D(8R_{\rm med})
 \subset D(R)\subset B_{\omega_0}(x,r_*).
\]

We first bound \(G=G_{r,x}\) on most of \(D_{\rm med}\).
By \eqref{eq:barrier}, we have
\begin{equation}\label{eq:av-barrier}
 W:=1+G/C_0\ge1,\qquad W(x)\le2,\qquad
 L_\omega W\le 1/r\le W/r ,\quad \text{on }D(8R_{\rm med}).
\end{equation}
By \eqref{eq:av-barrier}, \(W\) satisfies \eqref{eq:median-supersolution}, \eqref{eq:median-mass}. Taking \(q=x\) in \eqref{eq:low} and using
\(4W(x)\le8\), we get
\[\nu(S)\ge c\cdot \nu(D_{\rm med}),\qquad S=D_{\rm med}\cap\{W\le8\}.\]
Put \(g=\log W\ge0\). Using \(g_S\le\log 8\) and \eqref{eq:median-averages}, we obtain
\begin{subequations}
\begin{equation}\label{eq:av-cutoff-mean}
 g_{D_{\rm med}}=\frac{1}{\nu(D_{\rm med})}\int_{D_{\rm med}}g\,d\nu
 \le g_S+C\frac{\nu(D_{\rm med})}{\nu(S)}\le C_1 .
\end{equation}
Fix \(T\ge C_0(e^{8C_1}-1)\) and set \(\lambda_T=\log(1+T/C_0)\ge8C_1\).
To apply Chebyshev's inequality, integrate
\(\lambda_T\mathbf1_{\{g>\lambda_T\}}\le g\) over \(D_{\rm med}\).
By \eqref{eq:av-cutoff-mean},
\begin{equation}\label{eq:av-ball-mass}
 \begin{aligned}
 \nu(D_{\rm med}\cap\{G>T\})
 &=\nu(D_{\rm med}\cap\{g>\lambda_T\})\\
 &\le\frac1{\lambda_T}\int_{D_{\rm med}}g\,d\nu
 \le\frac{C_1}{\lambda_T}\nu(D_{\rm med})
 \le\tfrac18\nu(D_{\rm med}).
 \end{aligned}
\end{equation}
\end{subequations}

For use in Claim~\ref{cl:av-spectral}, we choose a
uniform \(M_0\ge1\) by Claim~\ref{eq:growth} so that
\[V_r(x)\le M_0^2 V_r(z)\text{ whenever }z\in D_r(x,R_{\rm in}).\]
We take $A=2(T+1)$ and fix
$
 R>\max\{A,8R_{\rm med},4C_0M_0\}.
$
We use \eqref{eq:unit-volume}, Claim~\ref{eq:growth}
and \eqref{eq:window} to get
\begin{subequations}
\begin{align}
 V_r&\le\nu(D_{\rm med})\le\nu(D(R))\le C_R V_r,\label{eq:av-measures}\\
 \int_{D(R)}\beta^n&=r^{-n}\int_{D(R)}\rho\,d\nu
 \le C_R V_r/r^n ,\quad \beta=\omega/r.\label{eq:av-form-volume}
\end{align}
\end{subequations}

\begin{claim}\label{cl:av-cutoff}
There exists a smooth \(0\le\chi\le A\) supported in
\(\overline{D(A)}\Subset D(R)\) such that
\begin{equation}\label{eq:av-cutoffs}
 \ddc(\chi^k)\ge-kC_0\chi^{k-1}\beta\quad(k=1,2,\ldots),\qquad
 \nu(D_{\rm med}\cap\{\chi\ge A/2\})\ge\tfrac78\nu(D_{\rm med}).
\end{equation}
\end{claim}
\begin{proof}
Choose a smooth convex \(\theta\) vanishing on \((-\infty,0]\) with
\(0\le\theta'\le1\) and \(\theta(s)\ge s-1\). Set \[\chi=\theta(A-G).\]
Since \(G\ge d_r(x,\cdot)\) by \eqref{eq:barrier}, \(\chi\) has the
stated support and extends smoothly by zero. By convexity and
\(\ddc G\le C_0\beta\),
\[\ddc(\chi^k)\ge k\chi^{k-1}\ddc\chi\ge-kC_0\chi^{k-1}\beta.\]
On \(\{G\le T\}\) we have \(\chi\ge A-T-1=A/2\), so the measure
bound follows from \eqref{eq:av-ball-mass}.
\end{proof}

\medskip
\noindent\textbf{Step 2. Capacity in the projected coordinates.}
Put \(N=n-1\). By \eqref{eq:hol-chart}, fix holomorphic coordinates
\(z=(z',w)\in\C^N\times\C\) centered at \(x\) on a neighborhood of
\(\overline{B_{\omega_0}(x,r_*)}\) and set \(\pi(z',w)=z'\).
Let \(\Omega\subset\C^N\) be a bounded hyperconvex domain with
\(\pi(D(R))\subset\Omega\). By Claim~\ref{cl:av-cutoff} and
\(R>\max\{A,8R_{\rm med}\}\), we have
\[
 \pi(\operatorname{supp}\chi)\Subset\Omega,\qquad
 \pi(D(8R_{\rm med}))\Subset\Omega .
\]
We use the Bedford--Taylor capacity
\cite[Definition~3.1]{BedfordTaylor1982}
\begin{equation}\label{eq:av-capacity}
 \operatorname{cap}(F,\Omega)=
 \sup\{
 \int_F(\ddc v)^N : v\in\operatorname{PSH}(\Omega),\quad 0\le v\le1\}.
\end{equation}
We extend \(\chi\) by zero in these coordinates. For \(z'\in\Omega\), we set
\[
 D_{z'}=\{w:(z',w)\in D(R)\},\qquad
 b(z')=\int_{\C}\chi^{n-2}|\partial_w\chi|^2\,dA_w ,
\]
where \(dA_w\) denotes planar area. Then \(b\ge0\) is smooth and
\(\operatorname{supp}b\subset\pi(\operatorname{supp}\chi)\Subset\Omega\).

\begin{claim}\label{cl:av-fiber-cap}
There is a uniform \(\tau>0\) such that \(F=\{b\ge\tau/2\}\Subset\Omega\)
satisfies
\begin{equation}\label{eq:av-fiber-cap}
 \nu(D_{\rm med}\cap\{b\circ\pi>\tau\})\ge\tfrac34\nu(D_{\rm med}),
 \qquad \operatorname{cap}(F,\Omega)\le C\frac{V_r}{r^n}.
\end{equation}
\end{claim}
\begin{proof}
On each fiber, we apply the planar Sobolev inequality to
\(\chi^{n/2}\), following by Cauchy--Schwarz, 
\[
 \int_\C\chi^n\,dA_w
 \le C\left(\int_{D_{z'}}|\nabla_w(\chi^{n/2})|\,dA_w\right)^2
 \le C|D_{z'}|\,b(z').
\]
Integrating over \(\{b\le\tau\}\) and using Fubini,
\eqref{eq:hol-measures} and \eqref{eq:av-measures}, we obtain
\begin{equation}\label{integral estimate chi n}
 \int_{D(R)\cap\{b\circ\pi\le\tau\}}\chi^n\,d\nu
 \le C\tau\nu(D(R))\le C_R\tau V_r .
\end{equation}
Fix \(\tau>0\) so small that \((2/A)^n C_R\tau\le1/8\).
On \(E_\tau=D_{\rm med}\cap\{b\circ\pi\le\tau\}\cap\{\chi\ge A/2\}\),
we use Chebyshev's inequality, \eqref{integral estimate chi n} and
\eqref{eq:av-measures}
\[
 \nu(E_\tau)
 \le (2/A)^n\int_{D(R)\cap\{b\circ\pi\le\tau\}}\chi^n\,d\nu
 \le (2/A)^n C_R\tau V_r
 \le\tfrac18\nu(D_{\rm med}).
\]
Subtracting this from the measure bound in \eqref{eq:av-cutoffs}, we get
the first inequality in \eqref{eq:av-fiber-cap}, since
\(7/8-1/8=3/4\).

To prove the capacity bound, we fix \(v\in\operatorname{PSH}(\Omega)\)
with \(0\le v\le1\). Choose an open set \(U\) with
\(\pi(\operatorname{supp}\chi)\subset U\Subset\Omega\).
The smooth radial regularizations \(v_\epsilon\downarrow v\) on \(U\)
are PSH and satisfy \(0\le v_\epsilon\le1\). Set
\[
 D_U=D(R)\cap\pi^{-1}(U),\qquad
 \Theta=\ddc(v_\epsilon\circ\pi),\qquad
 I_k=\int_{D_U}\chi^k\beta^{n-k}\wedge\Theta^k,\quad 0\le k\le N .
\]
Since \(\Theta^N=\pi^*((\ddc v_\epsilon)^N)\) has top degree in \(z'\),
\(dz_j\wedge\Theta^N=d\bar z_j\wedge\Theta^N=0\) for \(1\le j\le N\).
Thus only the \(w\)-derivative contributes, and \eqref{eq:laplacians} gives
\[
 d(\chi^N)\wedge d^c\chi\wedge\Theta^N
 =N\chi^{N-1}|\partial_w\chi|^2\sqrt{-1}\,dw\wedge d\bar w\wedge\Theta^N
 =2N\chi^{n-2}|\partial_w\chi|^2\,dA_w\wedge\Theta^N .
\]
As \(\operatorname{supp}\chi\Subset D_U\), Fubini, Stokes' theorem
and \eqref{eq:av-cutoffs} yield
\begin{equation}\label{step 2 IN}
 2N\int_U b\,(\ddc v_\epsilon)^N
 =-\int_{D_U}\chi^N\ddc\chi\wedge\Theta^N\le C_0 I_N .
\end{equation}

As in the Chern--Levine--Nirenberg inequality
\cite[Theorem~1.4]{BlockiVienna}, we integrate by parts using
\(-1\le v_\epsilon\circ\pi-1\le0\) and \eqref{eq:av-cutoffs} to get
\[
 I_k=\int_{D_U}(v_\epsilon\circ\pi-1)\ddc(\chi^k)
       \wedge\beta^{n-k}\wedge\Theta^{k-1}
 \le kC_0 I_{k-1}\qquad(1\le k\le N).
\]
Iterating in \eqref{step 2 IN} and using \eqref{eq:av-form-volume}
\[
 \int_U b\,(\ddc v_\epsilon)^N
 \le\frac{C_0}{2N}I_N\le C I_0
 \le C\int_{D(R)}\beta^n\le C V_r/r^n .
\]

Since \(b\in C^\infty_c(U)\) and \(b\ge\tau/2\) on \(F\),
Bedford--Taylor convergence \cite[Theorem~2.1]{BedfordTaylor1982} implies
\[
 \frac{\tau}{2}\int_F(\ddc v)^N
 \le\int_\Omega b\,(\ddc v)^N
 =\lim_{\epsilon\downarrow0}\int_U b\,(\ddc v_\epsilon)^N
 \le C V_r/r^n .
\]
Taking the supremum over \(v\) as in \eqref{eq:av-capacity} proves
the second inequality in \eqref{eq:av-fiber-cap}.
\end{proof}

\medskip
\noindent\textbf{Step 3. A smaller hyperconvex domain.}
For a compact set \(H\Subset\Omega\), set
\[
 \widetilde h_H=\sup\{v\in\operatorname{PSH}(\Omega):
                   v\le0,\ v|_H\le-1\},\qquad
 h_H=(\widetilde h_H)^* .
\]
Here \(h_H\) is the relative extremal function of \(H\) in \(\Omega\)
and the star denotes upper semicontinuous regularization.
By hyperconvexity, \(h_H\to0\) at \(\partial\Omega\).
Due to maximality off \(H\) and \cite{BedfordTaylor1982}, see also \cite[Theorems~3.11 and~4.2]{BlockiVienna}, we have
\begin{equation}\label{eq:av-extremal}
 \int_\Omega(\ddc h_H)^N=\int_H(\ddc h_H)^N
 =\operatorname{cap}(H,\Omega).
\end{equation}

Since the constant \(-1\) belongs to the defining family,
\(\widetilde h_H=-1\) on \(H\). Hence
\begin{align}\label{Z set}
 Z_H:=H\cap\{h_H>-1\}
 \subset\{\widetilde h_H<(\widetilde h_H)^*\}.
\end{align}
The set on the right is pluripolar by
\cite[Theorems~4.4 and~4.5]{BlockiVienna}, so \(Z_H\) has zero
capacity by \cite[Theorem~4.3]{BlockiVienna}. For every bounded
\(v\in\operatorname{PSH}(\Omega)\) we therefore have
\begin{equation}\label{eq:av-exceptional}
 \operatorname{cap}(Z_H,\Omega)=0,\qquad
 \int_{Z_H}(\ddc v)^N=0 .
\end{equation}
Actually, we choose \(C>0\) such that \(-C\le v\le C\) and set
\(w=(v+C)/(2C)\). Then
\[
 w\in\operatorname{PSH}(\Omega),\qquad 0\le w\le1,\qquad
 \ddc w=\frac{1}{2C}\ddc v .
\]
Applying the definition \eqref{eq:av-capacity} to \(w\) with \(F=Z_H\), we obtain
\[
 \int_{Z_H}(\ddc v)^N
 =(2C)^N\int_{Z_H}(\ddc w)^N
 \le (2C)^N\operatorname{cap}(Z_H,\Omega)=0 .
\]

\begin{claim}\label{cl:av-domain}
Let \(\Omega\subset\C^N\) be a bounded hyperconvex domain containing
\(\pi(D(R))\). Then there exists a hyperconvex domain \(\Omega'\) such that
\begin{equation*}
 \pi(D(R_{\rm in}))\subset\Omega'\Subset\Omega,\qquad
 \operatorname{cap}(\overline{\Omega'},\Omega)\le C\frac{V_r}{r^n}.
\end{equation*}
The constant \(C\) is independent of \(x\), \(r\) and \(\Omega\).
\end{claim}
\begin{proof}
Take \(\tau\) and \(F=\{b\ge\tau/2\}\) from Claim~\ref{cl:av-fiber-cap}
and put \(h=h_F\). Since \(b\in C^\infty_c(\Omega)\),
\[
 \{b\ge\tau\}\Subset\{b>\tau/2\}\subset F^\circ .
\]
The first inequality in \eqref{eq:av-fiber-cap} shows that
\(F^\circ\ne\varnothing\). Since \(h=-1\) there and
\(-1\le h\le0\), by the strong maximum principle, \(h<0\) on \(\Omega\).

Let \(c\) be as in \eqref{eq:median-lower} and put \(\gamma=c/3\).
Since \(h\to0\) at \(\partial\Omega\) and
\(\pi(D(8R_{\rm med}))\Subset\Omega\) by Step~2, we may choose
\(\epsilon>0\) so small that
\[
 \pi(D(8R_{\rm med}))\cup\{h<-2\gamma\}\Subset\Omega_\epsilon,
 \qquad
 \Omega_\epsilon=\{z'\in\Omega:\operatorname{dist}(z',\partial\Omega)>\epsilon\},
\]
and every \(\epsilon\)-ball centered in \(\{b\ge\tau\}\) lies in
\(F^\circ\). 

The smooth radial regularization \(h_\epsilon\) on
\(\Omega_\epsilon\) is PSH, satisfies \(h\le h_\epsilon<0\) and equals
\(-1\) on \(\{b\ge\tau\}\). Hence, by \eqref{eq:linearized-operator},
\[
 v_\epsilon=-h_\epsilon\circ\pi>0,\qquad
 L_\omega v_\epsilon\le0\quad\text{on }D(8R_{\rm med}).
\]
Since \(v_\epsilon=1\) wherever \(b\circ\pi>\tau\) on this ball,
\eqref{eq:av-fiber-cap} gives
\[
 \nu(D_{\rm med}\cap\{v_\epsilon\ge1/2\})
 \ge\nu(D_{\rm med}\cap\{b\circ\pi>\tau\})
 \ge\tfrac34\nu(D_{\rm med}).
\]
This verifies \eqref{eq:median-supersolution} and \eqref{eq:median-mass}.
By \eqref{eq:median-lower} in Lemma~\ref{lem:median},
\[
 h_\epsilon\le-c=-3\gamma\quad\text{on }\pi(D(R_{\rm in})).
\]

Let \(\Omega'\) be the connected component of \(\{h_\epsilon<-2\gamma\}\)
containing \(\pi(x)\). Since \(D(R_{\rm in})\) is connected and \(\pi\)
is continuous, 
\[
 \pi(D(R_{\rm in}))\subset\Omega'\subset\{h_\epsilon<-2\gamma\}
 \subset\{h<-2\gamma\}\Subset\Omega_\epsilon .
\]
By continuity, \(h_\epsilon=-2\gamma\) on \(\partial\Omega'\).
Thus \(h_\epsilon+2\gamma\) is negative and PSH on \(\Omega'\)
and vanishes on its boundary. It is therefore an exhaustion of \(\Omega'\),
so \(\Omega'\) is hyperconvex.

For any \(v\in\operatorname{PSH}(\Omega)\) with \(0\le v\le1\), we have
on \(\overline{\Omega'}\)
\[
 h\le h_\epsilon\le-2\gamma<-\gamma\le\gamma(v-1).
\]
Thus \(\overline{\Omega'}\subset E_v:=\{h<\gamma(v-1)\}\).
Since \(v\le1\), we have \(h-\gamma(v-1)\ge h\), whence
\[
 \liminf_{z'\to\partial\Omega}\bigl[h(z')-\gamma(v(z')-1)\bigr]
 \ge\lim_{z'\to\partial\Omega}h(z')=0 .
\]
We can therefore apply the Bedford--Taylor comparison principle
\cite[Theorem~3.2]{BlockiVienna} to the bounded PSH functions
\(h\) and \(\gamma(v-1)\) on \(\Omega\). Using \eqref{eq:av-extremal}
with \(H=F\), we obtain
\[
 \begin{aligned}
 \gamma^N\int_{\overline{\Omega'}}(\ddc v)^N
 \le\int_{E_v}\bigl(\ddc(\gamma(v-1))\bigr)^N
 \le\int_{E_v}(\ddc h)^N
 \le\int_\Omega(\ddc h)^N=\operatorname{cap}(F,\Omega).
 \end{aligned}
\]
Taking the supremum over \(v\) as in \eqref{eq:av-capacity} and using
the second inequality in \eqref{eq:av-fiber-cap}, we get
\[
 \operatorname{cap}(\overline{\Omega'},\Omega)
 \le\gamma^{-N}\operatorname{cap}(F,\Omega)
 \le C\frac{V_r}{r^n}.\qedhere
\]
\end{proof}

\medskip
\noindent\textbf{Step 4. Energy estimate.}
Let \(\mathbb B\subset\C^N\) be the unit ball and
\(\Omega_0=\tfrac12\mathbb B\). 
By \eqref{sec3.3balls}, choose \(r_0\le\min\{t_*,t_R\}\) small enough
for Steps~1--3 and for \(\pi(D_{r_0}(x,R))\subset\Omega_0\).

Take \(a=a_R\) from Lemma~\ref{lem:nesting} and \(r_j=a^jr_0\).
Since \(R_{\rm in}=2R_0\) and \(r_{j+1}=a r_j\), we have
\[
 D_{r_{j+1}}(x,R)\subset D_{r_j}(x,R_{\rm in}).
\]
Applying Claim~\ref{cl:av-domain} successively with \(r=r_j\) and
\(\Omega=\Omega_j\), we obtain hyperconvex domains
\(\Omega_{j+1}\Subset\Omega_j\) satisfying
\[
 \pi(D_{r_{j+1}}(x,R))\subset
 \pi(D_{r_j}(x,R_{\rm in}))\subset\Omega_{j+1},\qquad
 \operatorname{cap}(\overline{\Omega_{j+1}},\Omega_j)
 \le C V_{r_j}(x)/r_j^n .
\]

To estimate the increments of
\(b_j=\operatorname{cap}(\overline{\Omega_j},\mathbb B)^{-1/N}\), we set
\[
 \rho_{\mathbb B}(z')=|z'|^2-1,\qquad
 \mathcal E(u)=\int_{\mathbb B}(-u)(\ddc u)^N .
\]
\begin{claim}\label{cl:av-energy}
If \(u,v\in\operatorname{PSH}(\mathbb B)\) and
\(L\rho_{\mathbb B}\le u\le v\le0\) for some \(L>0\), then
\[
 0\le\mathcal E(u)-\mathcal E(v)
 \le (N+1)\int_{\mathbb B}(v-u)(\ddc u)^N .
\]
\end{claim}
\begin{proof}
First suppose that \(u,v\) are smooth PSH functions on
\(\overline{\mathbb B}\) with \(u\le v\) and \(u=v\) near
\(\partial\mathbb B\). Then \(w=v-u\in C_c^\infty(\mathbb B)\).
For \(0\le s\le1\), set
\[
 u_s=u+sw,\qquad T_s=(\ddc u_s)^{N-1},\qquad G(s)=\mathcal E(u_s).
\]
Since \(T_s\) is closed and \(w\) has compact support, by integration
by parts 
\[
 \int_{\mathbb B}u_s\,\ddc w\wedge T_s
 =-\int_{\mathbb B}du_s\wedge d^cw\wedge T_s
 =\int_{\mathbb B}w\,\ddc u_s\wedge T_s .
\]
Thus, differentiating under the integral and integrating by parts again,
\[
 \begin{aligned}
 G'(s)&=-(N+1)\int_{\mathbb B}w(\ddc u_s)^N\le0,\\
 G''(s)&=-N(N+1)\int_{\mathbb B}w\,\ddc w\wedge T_s
        =N(N+1)\int_{\mathbb B}dw\wedge d^cw\wedge T_s\ge0 .
 \end{aligned}
\]
Hence \(0\le G(0)-G(1)\le-G'(0)\), as claimed.

For general \(u,v\), write \(\mu_f=(\ddc f)^N\) and set
\[
 f_\epsilon=\max\{f-\epsilon,2L\rho_{\mathbb B}\},
 \qquad f\in\{u,v\},\quad 0<\epsilon<L .
\]
For \(q=f\) or \(f_\epsilon\), we have
\[3L\rho_{\mathbb B}<2L\rho_{\mathbb B}\le q\le0\text{ in }\mathbb B,\]
and both \(3L\rho_{\mathbb B}\) and \(q\) tend to zero at the boundary.
The Bedford--Taylor comparison principle
\cite[Theorem~3.2]{BlockiVienna}, applied on
\(\{3L\rho_{\mathbb B}<q\}=\mathbb B\), gives
\[
 \mu_q(\mathbb B)\le (3L)^N\int_{\mathbb B}(\ddc\rho_{\mathbb B})^N
 =:M_L .
\]

For fixed \(\epsilon\), \(u_\epsilon\le v_\epsilon\) and both equal
\(2L\rho_{\mathbb B}\) on the collar \(\{2L\rho_{\mathbb B}>-\epsilon\}\).
Choose a concentric ball \(B'\Subset\mathbb B\) with boundary in this
collar. Convolving on \(B'\) with the same nonnegative radial mollifier,
we have smooth PSH functions \[u_{\epsilon,\delta}\le v_{\epsilon,\delta}\text{
decreasing to }u_\epsilon,v_\epsilon\text{ as }\delta\downarrow0.\]

For all sufficiently small \(\delta\) they agree on a fixed neighborhood
of \(\partial B'\), so the smooth case applies on \(B'\).
The signed measures in the energy difference and on the right-hand
side vanish on this neighborhood. We may therefore insert a fixed
cutoff in \(C_c^\infty(B')\) equal to one outside this neighborhood
in \(B'\) and pass to the limit by the local
Bedford--Taylor convergence theorem \cite[Theorem~1.6]{BlockiVienna},
\[
 g_{\epsilon,\delta}\,d\mu_{f_{\epsilon,\delta}}
 \rightharpoonup g_\epsilon\,d\mu_{f_\epsilon},
 \qquad f,g\in\{u,v\}.
\]
Since \(u_\epsilon=v_\epsilon\) also outside \(B'\), this proves
the inequality for \(u_\epsilon,v_\epsilon\) on \(\mathbb B\).

On \(U_\epsilon=\{L\rho_{\mathbb B}<-\epsilon\}\) we have
\[f_\epsilon=f-\epsilon,\quad \mu_{f_\epsilon}=\mu_f\] by locality.
On its complement, \(|g|\le\epsilon\) and \(|g_\epsilon|\le2\epsilon\).
Splitting the integrals and using the mass bound above yields
\[
 \left|\int_{\mathbb B}g_\epsilon\,d\mu_{f_\epsilon}
       -\int_{\mathbb B}g\,d\mu_f\right|
 \le \epsilon\mu_f(\mathbb B)
    +2\epsilon\mu_{f_\epsilon}(\mathbb B\setminus U_\epsilon)
 \le3\epsilon M_L .
\]
Letting \(\epsilon\downarrow0\) proves the claim.
\end{proof}

\medskip
\noindent\textbf{Step 5. A single envelope and the capacity increment.}
Fix \(j\) and set
\[
 E=\Omega_j,\qquad F=\overline{\Omega_{j+1}},\qquad b=b_j,\qquad
 \ell=\operatorname{cap}(F,E)^{-1/N},\qquad
 t=(N+1)^{-1/N}\ell .
\]
Both capacities are finite by \eqref{eq:av-extremal}, since
\(F\Subset E\) and \(\overline E\Subset\mathbb B\). 

They are positive by \eqref{eq:av-capacity}
because both sets have nonempty interior and the function
$
v(z')=|z'|^2
$
is strictly PSH, satisfies \(0\le v\le1\) on both \(E\) and \(\mathbb B\),
and also
$
(dd^c|z'|^2)^N=2^NN!\,dV_{2N}.
$ By the choice of \(t\),
\[(N+1)t^N\operatorname{cap}(F,E)=1.\]

With relative extremal functions taken in \(\mathbb B\), we put
\[
 P_0=b h_{\overline E},\qquad
 P=\left(\sup\{v\in\operatorname{PSH}(\mathbb B):
                    v\le P_0,\ v\le(b+t)h_F\}\right)^* .
\]
Both upper bounds persist under upper semicontinuous regularization.
Since \(-1\le h_{\overline E}\le h_F\le0\),
\((b+t)h_{\overline E}\) lies below both obstacles $
P_0, (b+t)h_F$. Thus
\[
 P_0-t\le(b+t)h_{\overline E}\le P\le P_0 .
\]
Choose \(L\) so large that \(L\rho_{\mathbb B}\le-(b+t)\) on
\(\overline E\). By the definition of \(h_{\overline E}\),
\[L\rho_{\mathbb B}\le(b+t)h_{\overline E},\] so Claim~\ref{cl:av-energy}
applies to \(P\) and either obstacle.

\begin{claim}\label{cl:av-mass}
The envelope \(P\) satisfies
\[
 (N+1)\int_F(\ddc P)^N\le1,\qquad
 \int_{\{P<P_0\}\setminus F}(\ddc P)^N=0 .
\]
\end{claim}
\begin{proof}
On \(E\), \(h_{\overline E}=-1\), so \(-b-t\le P\le-b\).
Thus \(1+(P+b)/t\) is PSH on \(E\) with values in \([0,1]\).
By \eqref{eq:av-capacity} with \(\Omega=E\) and our choice of \(t\),
\[
 (N+1)\int_F(\ddc P)^N
 \le (N+1)t^N\operatorname{cap}(F,E)=1 .
\]

To locate the remaining mass, we take a domain
\[U\Subset\mathbb B\setminus\overline E\text{ or }
U\Subset\{P<-b\}\setminus F,\text{ and }w\in\operatorname{PSH}(U)\text{
with }w\le P\text{ near }\partial U.\]
In both cases \(U\Subset\mathbb B\setminus F\), so by maximality of
\(h_F\) off \(F\), \[w\le(b+t)h_F\text{ on }U.\]
In the first case by maximality of \(h_{\overline E}\), \(w\le P_0\).
In the second case \(w<-b\) near \(\partial U\), so by the maximum
principle, \(w\le-b\le P_0\) on \(U\).

Replacing \(P\) by \(\max\{P,w\}\) on \(U\), we get a PSH
function on \(\mathbb B\) bounded above by both \(P_0\) and
\((b+t)h_F\). By the definition of \(P\), we have \(w\le P\) on \(U\).
Hence \(P\) is maximal on both open sets, and by
\cite[Theorem~3.11]{BlockiVienna} 
\[
 (\ddc P)^N=0\quad\text{on }
 (\mathbb B\setminus\overline E)\cup(\{P<-b\}\setminus F).
\]
Since \(-b-t\le P\le0\), we get from \eqref{eq:av-exceptional} with
\(\Omega=\mathbb B\), \(H=\overline E\) and \(v=P\) that
\[
 \int_{Z_{\overline E}}(\ddc P)^N=0,
\] where $Z_{\overline E}$ is defined in \eqref{Z set}.
On \(\overline E\setminus Z_{\overline E}\) we have \(P_0=-b\),
so the preceding vanishing statements prove the second assertion.
\end{proof}

For \(H\in\{\overline E,F\}\), apply \eqref{eq:av-extremal} and
\eqref{eq:av-exceptional} with \(\Omega=\mathbb B\) and \(v=h_H\).
Since \(h_H=-1\) on \(H\setminus Z_H\) and \(P_0=b h_{\overline E}\),
we obtain
\[
 \begin{aligned}
 \mathcal E(h_H)
 &=\int_{H\setminus Z_H}(-h_H)(\ddc h_H)^N
 =\int_H(\ddc h_H)^N=\operatorname{cap}(H,\mathbb B),\\
 \mathcal E(P_0)
 &=b^{N+1}\mathcal E(h_{\overline E})
 =b^{N+1}\operatorname{cap}(\overline E,\mathbb B)=b .
 \end{aligned}
\]

Apply Claim~\ref{cl:av-energy} first to \(P\le(b+t)h_F\) and then to
\(P\le P_0\). Using both assertions of Claim~\ref{cl:av-mass} and
\(0\le P_0-P\le t\), we obtain
\[
 \begin{aligned}
 (b+t)^{N+1}\operatorname{cap}(F,\mathbb B)
 &=\mathcal E((b+t)h_F)\le\mathcal E(P)
 \le b+(N+1)\int_F(P_0-P)(\ddc P)^N\\
 &\le b+(N+1)t\int_F(\ddc P)^N\le b+t .
 \end{aligned}
\]
Thus,
\(b_{j+1}=\operatorname{cap}(F,\mathbb B)^{-1/N}\ge b+t\).
By the choice of \(t\) and the capacity bound in Claim~\ref{cl:av-domain},
\begin{equation}\label{eq:av-increment}
 b_{j+1}-b_j
 \ge (N+1)^{-1/N}\operatorname{cap}(\overline{\Omega_{j+1}},\Omega_j)^{-1/N}
 \ge c\left(\frac{r_j^n}{V_{r_j}(x)}\right)^{1/N}.
\end{equation}
By Step~4 and \eqref{sec3.3balls}, \(\Omega_J\) contains the projection
of \(B_{\omega_0}(x,c r_J^{(1+b_*)/2})\), hence a closed Euclidean
ball of radius \(c' r_J^{(1+b_*)/2}\) centered at zero.
By the monotonicity of capacity and the concentric ball formula
\cite[Exercise~6]{BlockiVienna},
\[b_J\le C(1+|\log r_J|)\le C'J\text{ for }J\ge1.\]
Summing \eqref{eq:av-increment}, we prove \eqref{eq:averaged-volume}
since \(N=n-1\).
\end{proof}

\subsubsection{Heat kernel estimate}
We next pass from the volumes of the auxiliary balls to the heat
kernel \(H_s(x,y)\) of \(e^{sL_\omega}\) with respect to \(\nu\).
The operator \(L_\omega\) is fixed as \(s\) varies. By \eqref{eq:form},
the maximum principle and \(L_\omega1=0\), the kernel is symmetric,
nonnegative and has unit mass.

\begin{lemma}[Time integral of the heat kernel]\label{lem:integrated-heat}
Let \(n\ge2\) and \(p_*=n/(n-1)\). For the scales of
Lemma~\ref{lem:averaged-volume}, we have
\begin{subequations}
\begin{align}
 H_r(x,x)&\le C/V_r(x),\qquad 0<r\le r_0,\label{eq:linear-heat-diagonal}\\
 \left\|\int_{r_J}^{r_0}H_s(x,\cdot)\,ds\right\|_{p_*}^{p_*}
 &\le CJ,\qquad J\ge1 .\label{eq:integrated-heat}
\end{align}
\end{subequations}
Both bounds are uniform in \(x\) and \(\omega\).
\end{lemma}

\begin{proof}
\textbf{Step 1. A bound for the spectral sum.}
Recall the choices in Steps~1 and~4 of Lemma~\ref{lem:averaged-volume},
\begin{subequations}
\begin{equation}\label{eq:av-scales}
 R_{\rm in}=2R_0,\qquad R>4C_0M_0,\qquad
 a=a_R,\qquad r_0\le\min\{t_*,t_R\}.
\end{equation}
By Lemma~\ref{lem:nesting} and \eqref{sec3.3balls},
\begin{equation}\label{eq:av-nesting}
 D_{ar}(x,R)\subset D_r(x,R_{\rm in})\subset B_{\omega_0}(x,r_*)
 \qquad(x\in M,\ 0<r\le r_0).
\end{equation}
\end{subequations}
By \eqref{eq:form} and \eqref{eq:dirichlet-energy}, the elliptic
operator \(-L_\omega\) is symmetric and nonnegative in \(L^2(\nu)\).
Choose a real orthonormal eigenbasis \(\{e_i\}_{i\ge0}\) with
\[
 -L_\omega e_i=\lambda_i e_i,\qquad
 0=\lambda_0\le\lambda_1\le\cdots,\qquad e_0\equiv1 .
\]
For \(0<r\le r_0\), set
\[
 S_r(z)=\sum_{\lambda_i\le1/r}e_i(z)^2\ge1 .
\]

\begin{claim}\label{cl:av-spectral}
There is a uniform constant \(C>0\) such that
\[
 S_r(x)V_r(x)\le C
 \qquad (x\in M,\ 0<r\le r_0).
\]
\end{claim}
\begin{proof}
For fixed \(r\), each sphere \(\{w:d_r(z,w)=1\}\) has
\(\nu\)-measure zero, since it lies in the image of the unit tangent
sphere under the exponential map of \(\widehat B_r\) at \(z\).
Thus \(V_r\) is continuous by \eqref{eq:unit-volume} and dominated
convergence. Choose \(x\) maximizing \(S_rV_r\) on \(M\) and set
\begin{equation}\label{claim 520 v}
 v(z)=\frac{1}{S_r(x)}\sum_{\lambda_i\le1/r}e_i(x)e_i(z).
\end{equation}
Then \(v(x)=1\), and orthonormality gives
\[
 \|v\|_2^2=\frac{1}{S_r(x)^2}\sum_{\lambda_i\le1/r}e_i(x)^2
 =\frac1{S_r(x)} .
\]
Since \(r\lambda_i\le1\) in \eqref{claim 520 v}, Cauchy--Schwarz gives
\[
 \max\{|v(z)|,r|L_\omega v(z)|\}
 \le\frac{\sum_{\lambda_i\le1/r}|e_i(x)e_i(z)|}{S_r(x)}
 \le\sqrt{\frac{S_r(z)}{S_r(x)}} .
\]
By maximality at \(x\) and the choice of \(M_0\) from
Claim~\ref{eq:growth} in Step~1 of Lemma~\ref{lem:averaged-volume},
\begin{equation}\label{eq:av-spectral}
 \max\{|v(z)|,r|L_\omega v(z)|\}
 \le\sqrt{\frac{V_r(x)}{V_r(z)}}\le M_0
 \qquad (z\in D_r(x,R_{\rm in})) .
\end{equation}

To bound the measure of \(\{v>1/2\}\) from below, set
\[
 s=ar,\qquad B=D_s(x,R),\qquad
 w=v-\tfrac12-\frac{G_{s,x}}{4C_0}\quad\text{on }B .
\]
By \eqref{eq:av-nesting}, both \eqref{eq:av-spectral} and the barrier
bounds \eqref{eq:barrier} apply on \(B\). Hence \(w(x)\ge1/4\).
Where \(w>0\), we have \(v>1/2\) and
\(d_s(x,\cdot)\le G_{s,x}<4C_0M_0\). Using
\eqref{eq:av-scales} and \(s\le r\), we obtain
\begin{equation}\label{eq:av-barrier-test}
 \begin{aligned}
 \{w>0\}&\subset D_s(x,4C_0M_0)\Subset B,\\
 -L_\omega w
 &=-L_\omega v+\frac{L_\omega G_{s,x}}{4C_0}
 \le\frac{M_0}{r}+\frac1{4s}\le\frac{M_0+1/4}{s}.
 \end{aligned}
\end{equation}
Thus \eqref{eq:av-barrier-test} verifies \eqref{eq:fk-support} and
\eqref{eq:fk-subsolution} in Lemma~\ref{lem:fk} at scale \(s\).
Put \(\mu_0=\nu\{w>0\}/\nu(B)\). If \eqref{eq:fk-positivity} holds,
Stampacchia's estimate \eqref{eq:stamp} gives
\[
 \tfrac14\le w(x)\le C_R(M_0+1/4)\mu_0^{1/N_*}.
\]
Otherwise \(\mu_0>c_R\). In either case
\(\nu\{w>0\}\ge c\nu(B)\) with a uniform \(c>0\).
Since \(v>1/2\) on this set, \eqref{eq:unit-volume} and
\eqref{eq:comparevol} give
\[
 \frac1{S_r(x)}=\|v\|_2^2\ge\tfrac14\nu\{w>0\}
 \ge c\nu(B)\ge cV_s(x)\ge c C_0^{-1}a^{N_*}V_r(x).
\]
The choice of \(x\) now proves the claim.
\end{proof}

\medskip
\noindent\textbf{Step 2. The diagonal bound \eqref{eq:linear-heat-diagonal}.}
By symmetry, the semigroup identity and the eigenfunction expansion
from Step~1,
\begin{align}\label{eq:on-diagonal heat kernel}
 H_s(x,x)=\int_M H_{s/2}(x,z)^2\,d\nu(z)
 =\sum_{i\ge0}e^{-s\lambda_i}e_i(x)^2 .
\end{align}
In particular \(H_s(x,x)\) is nonincreasing in \(s\).
Fix \(0<r\le r_0\). Since \(\lambda_i\ge0\),
\[
 \sum_{\lambda_i\le1/r}e^{-r\lambda_i}e_i(x)^2
 \le\sum_{\lambda_i\le1/r}e_i(x)^2=S_r(x).
\]
For each \(\ell\ge0\), on the dyadic interval
\(2^\ell/r<\lambda_i\le2^{\ell+1}/r\) we have
\(e^{-r\lambda_i}\le e^{-2^\ell}\). Hence
\[
 \sum_{2^\ell/r<\lambda_i\le2^{\ell+1}/r}e^{-r\lambda_i}e_i(x)^2
 \le e^{-2^\ell}\sum_{\lambda_i\le2^{\ell+1}/r}e_i(x)^2
 =e^{-2^\ell}S_{2^{-\ell-1}r}(x).
\]
Substituting in \eqref{eq:on-diagonal heat kernel} gives the first
inequality below. Claim~\ref{cl:av-spectral} at scales \(r\) and
\(2^{-\ell-1}r\) gives the second.
\[
 \begin{aligned}
 H_r(x,x)
 \le S_r(x)+\sum_{\ell\ge0}e^{-2^\ell}S_{2^{-\ell-1}r}(x)
 \le\frac C{V_r(x)}
   +C\sum_{\ell\ge0}\frac{e^{-2^\ell}}{V_{2^{-\ell-1}r}(x)} .
 \end{aligned}
\]
By \eqref{eq:comparevol} in Proposition \ref{prop:localization},
\(V_{2^{-\ell-1}r}(x)\ge C_0^{-1}2^{-(\ell+1)N_*}V_r(x)\).
It follows that
\[
 H_r(x,x)\le\frac C{V_r(x)}
 \left(1+\sum_{\ell\ge0}e^{-2^\ell}2^{(\ell+1)N_*}\right)
 \le\frac C{V_r(x)} ,
\]
which proves \eqref{eq:linear-heat-diagonal}.

\medskip
\noindent\textbf{Step 3. The time integral \eqref{eq:integrated-heat}.}
Fix \(x\in M\) and \(J\ge1\). Put
\[
 q=p_*-1=\frac1{n-1}\in(0,1],\qquad
 F_t(y)=\int_t^{r_0}H_s(x,y)\,ds,\qquad r_J\le t\le r_0 .
\]
Since \(F_{r_0}=0\), integrating
\(-\partial_t(F_t^{p_*})=p_*H_t(x,\cdot)F_t^q\) and applying Jensen's
inequality to the probability measure \(H_t(x,y)\,d\nu(y)\) gives
\[
 \|F_{r_J}\|_{p_*}^{p_*}
 =p_*\int_{r_J}^{r_0}\!\int_M H_t(x,y)F_t(y)^q\,d\nu(y)\,dt 
  \le p_*\int_{r_J}^{r_0}\left(\int_M H_t(x,y)F_t(y)\,d\nu(y)\right)^q\,dt  .
\]
By symmetry and the semigroup identity,
\[
 \int_M H_t(x,y)F_t(y)\,d\nu(y)
 =\int_t^{r_0}\!\int_M H_t(x,y)H_s(y,x)\,d\nu(y)\,ds
 =\int_t^{r_0}H_{s+t}(x,x)\,ds .
\]
Combining these formulas gives the following \emph{reduction to the diagonal}
\begin{align}\label{eq:FrJ}
 \|F_{r_J}\|_{p_*}^{p_*}\le p_*\int_{r_J}^{r_0}
 \left(\int_t^{r_0}H_{s+t}(x,x)\,ds\right)^qdt .
\end{align}

Take \(r_i=a^ir_0\) as in \eqref{eq:averaged-volume}.
For \(r_{i+1}\le s\le r_i\), monotonicity in
\eqref{eq:on-diagonal heat kernel}, the diagonal bound
\eqref{eq:linear-heat-diagonal} and \eqref{eq:comparevol} give
\[
 H_{s+t}(x,x)\le H_{r_{i+1}}(x,x)
 \le\frac C{V_{r_{i+1}}(x)}
 \le\frac{CC_0a^{-N_*}}{V_{r_i}(x)} .
\]
The interval \([r_{i+1},r_i]\) has length at most \(r_i\) and
contributes only when \(t\le r_i\). Thus
\[
 \int_t^{r_0}H_{s+t}(x,x)\,ds
 \le C\sum_{i=0}^{J-1}\mathbf1_{\{t\le r_i\}}
            \frac{r_i}{V_{r_i}(x)} .
\]
Substitute this bound in \eqref{eq:FrJ}. Since \(0<q\le1\),
\((\sum_i A_i)^q\le\sum_i A_i^q\) for \(A_i\ge0\). Using
\(1+q=nq\) and \eqref{eq:averaged-volume}, we obtain
\[
 \begin{aligned}
 \|F_{r_J}\|_{p_*}^{p_*}
 &\le C\sum_{i=0}^{J-1}\int_{r_J}^{r_i}
        \left(\frac{r_i}{V_{r_i}(x)}\right)^qdt
 \le C\sum_{i=0}^{J-1}\left(\frac{r_i^n}{V_{r_i}(x)}\right)^q
 \le CJ .
 \end{aligned}
\]
This proves \eqref{eq:integrated-heat}.
\end{proof}

\subsubsection{Logarithmic integrability}

We will use the notion
 \[L=\log(e+|f|),\quad h_b=|f|\mathbf1_{\{b<L\le2b\}}\text{ for }b\ge1,\quad A_t=(t^{-1}-L_\omega)^{-1}=t\mathcal R_t,\]
where \(A_t\) is from Step~1 of
Section~\ref{sec:criterion}.
For \(0<t\le1\), we set the partition \[R=1+\tfrac12\log(1/t),\quad b_j=2^jR.\]
\begin{claim}\label{eq:log-sum}
$
 E_f(t)=\|z_t\|_\infty
 \le\Lambda\left(te^R+\sum_{j\ge0}\|A_t h_{b_j}\|_\infty\right).
$
\end{claim}
\begin{proof}
The intervals \((b_j,2b_j]\) partition \((R,\infty)\), so
\[
 |f|=|f|\mathbf1_{\{L\le R\}}+\sum_{j\ge0}h_{b_j}
 \le e^R+\sum_{j\ge0}h_{b_j}.
\]
For every smooth \(\chi\ge0\), we have \(A_t\chi\ge0\) and \(A_t1=t\)
by \eqref{eq:resolvent-order}. Hence \eqref{eq:zt-test} and
\eqref{eq:window} give
\[
 \begin{aligned}
 \left|\int_M z_t\chi\,d\nu\right|
 &=\left|\int_M \rho f A_t\chi\,d\nu\right|
 \le\Lambda\int_M\left(e^R+\sum_{j\ge0}h_{b_j}\right)A_t\chi\,d\nu\\
 &=\Lambda\int_M\left(te^R+\sum_{j\ge0}A_t h_{b_j}\right)\chi\,d\nu .
 \end{aligned}
\]
The last equality follows from symmetry of \(A_t\) in Step~1 of
Section~\ref{sec:criterion} applied to finite sums, followed by
monotone convergence. Since this holds for every smooth \(\chi\ge0\),
by Definition~\ref{def:resolvent-error}, we prove Claim \ref{eq:log-sum}.
\end{proof}

We now complete the proof of \eqref{eq:log-modulus}.
We use \(m>n-1\) for \(n\ge2\) and \(m>1\) for \(n=1\).
In both cases \(\delta>0\), so \(e^{-b}\le C_\delta b^{-\delta}\)
for \(b\ge1\).
Applying Claim~\ref{cl:log-band} below with \(b=b_j\), we obtain
\[
 \begin{aligned}
 \sum_{j\ge0}\|A_t h_{b_j}\|_\infty
 &\le C\sum_{j\ge0}\bigl(e^{-b_j}+K^{1/n}b_j^{-\delta}\bigr)\\
 &\le C(C_\delta+K^{1/n})\sum_{j\ge0}(2^jR)^{-\delta}
 =\frac{C(C_\delta+K^{1/n})}{1-2^{-\delta}}R^{-\delta}.
 \end{aligned}
\]
Since \(te^R=e\sqrt t\), \(\sqrt t=e^{1-R}\le C_\delta R^{-\delta}\)
and \(R\ge\tfrac12\log(e/t)\), substitution in Claim \ref{eq:log-sum} gives
\begin{equation}\label{eq:log-tail}
 E_f(t)\le C_{m,K}\left(t^{1/2}+R^{-\delta}\right)
 \le C_{m,K}\bigl(\log(e/t)\bigr)^{-\delta}.
\end{equation}
By \eqref{eq:log-tail}, \(E_f(t)\to0\), so \(u\) is continuous by
Theorem~\ref{thm:linear}. Applying \eqref{eq:main-sup} at \(t=1\)
and \eqref{eq:main-modulus} at \(t=d^\alpha\) to \eqref{eq:log-tail}
proves \eqref{eq:log-modulus}, since
\(\log(e/d^\alpha)\ge\alpha\log(e/d)\) for \(0<d\le1\).

\begin{claim}\label{cl:log-band}
Assume \eqref{eq:log-data} for some \(m\ge0\). For \(b\ge1\) and
\(0<t\le1\),
\[
 \|A_t h_b\|_\infty\le C\bigl(e^{-b}+K^{1/n}b^{-\delta}\bigr),
 \qquad
 \delta=
 \begin{cases}
  (m-n+1)/n & \text{if }n\ge2,\\
  m-1 & \text{if }n=1 .
 \end{cases}
\]
\end{claim}
\begin{proof}
\textbf{Case \(n\ge2\).}
Take \(r_0\) from Lemma~\ref{lem:integrated-heat}.
We first derive a bound valid in every dimension for any \(0<r_0\le1\).
By \eqref{eq:form} and
\eqref{eq:dirichlet-energy}, \(-L_\omega\) is nonnegative and
self-adjoint on \(L^2(\nu)\). For bounded \(h\ge0\), the spectral
theorem and the semigroup identity give
\[
 \begin{aligned}
 A_th=\int_0^\infty e^{-s/t}e^{sL_\omega}h\,ds
 =\int_0^{r_0}e^{-s/t}e^{sL_\omega}h\,ds
   +e^{-r_0/t}e^{r_0L_\omega}A_th .
 \end{aligned}
\]
Indeed, in the integral over \(s\ge r_0\), we write \(s=r_0+\tau\)
and factor out \(e^{-r_0/t}e^{r_0L_\omega}\).

The heat kernel is nonnegative with unit mass, so \(e^{sL_\omega}\)
is an \(L^\infty\) contraction. Since \(0\le A_th\le t\|h\|_\infty\)
by \eqref{eq:resolvent-order}, we can take norms and absorb the last
term using \(e^{-r_0/t}\le e^{-r_0}\). Thus
\begin{subequations}
\begin{equation}\label{eq:log-heat-potential}
 (1-e^{-r_0})\|A_t h\|_\infty
 \le\sup_{x\in M}\int_0^{r_0}\!\int_M H_s(x,y)h(y)\,d\nu(y)\,ds .
\end{equation}

Apply \eqref{eq:log-heat-potential} to \(h_b\) and split at
\(0<\varepsilon<r_0\). Using unit mass up to \(\varepsilon\) and
Tonelli's theorem for the remaining times, we get
\begin{equation}\label{cl:Athb}
 \begin{aligned}
 (1-e^{-r_0})\|A_t h_b\|_\infty
 &\le\varepsilon\|h_b\|_\infty+\sup_{x\in M} I_\varepsilon(x),\\
 I_\varepsilon(x)
 &:=\int_M h_b(y)\left(\int_\varepsilon^{r_0}H_s(x,y)\,ds\right)d\nu(y).
 \end{aligned}
\end{equation}
\end{subequations}

Let \(J\) be the least integer with
\(r_J=a^Jr_0\le\varepsilon\), as in \eqref{eq:averaged-volume}.
Then \(J\le1+\log(r_0/\varepsilon)/|\log a|\).
By H\"older's inequality, positivity and \eqref{eq:integrated-heat}
in Lemma~\ref{lem:integrated-heat},
\begin{align}\label{Ivarepsilon}
 I_\varepsilon(x)
 \le\|h_b\|_n\left\|\int_{r_J}^{r_0}H_s(x,\cdot)\,ds\right\|_{n/(n-1)}
 \le C\|h_b\|_n J^{(n-1)/n}.
\end{align}

On \(\{b<L\le2b\}\) we have \(|f|\le e^{2b}\) and \(L^m\ge b^m\).
Thus \eqref{eq:log-data} gives \(b^m\|h_b\|_n^n\le K\), so
\begin{subequations}
\begin{equation}\label{hb bound}
 \|h_b\|_\infty\le e^{2b},\qquad \|h_b\|_n\le K^{1/n}b^{-m/n}.
\end{equation}

Now choose \(\varepsilon=r_0e^{-3b}\) in \eqref{cl:Athb}.
Then \(J\le1+3b/|\log a|\le Cb\). By \eqref{hb bound} and the
preceding estimate for \(I_\varepsilon\),
\[
 \varepsilon\|h_b\|_\infty\le e^{-b},\qquad
 I_\varepsilon(x)\le C K^{1/n}b^{-m/n}b^{(n-1)/n}
 =C K^{1/n}b^{-(m-n+1)/n}.
\]
Since \(r_0>0\) is uniform, \eqref{cl:Athb} implies the required estimate
\[
 \|A_t h_b\|_\infty
 \le C\bigl(e^{-b}+K^{1/n}b^{-(m-n+1)/n}\bigr).
\]

\medskip
\noindent\textbf{Case \(n=1\).}
Take \(r_0=1\) in \eqref{cl:Athb}. Since \(\omega=\rho\,\omega_0\),
\eqref{eq:linearized-operator} and \eqref{eq:laplacians} give
\(L_\omega=\Delta_{\omega_0}=\tfrac12\Delta_{\mathrm{Riem},\omega_0}\).
For \(0<s\le1\), the Li--Yau inequality \cite[Theorem~2.3]{LiYau1986}
gives \(H_s(x,y)\le C H_{2s}(z,y)\) for \(z\in B_{\omega_0}(x,\sqrt s)\).
Integrating in \(z\) and using \eqref{eq:background-ball-volume}
and unit mass gives \(H_s(x,y)\le C/s\). Hence \eqref{Ivarepsilon} becomes
\(I_\varepsilon(x)\le C\|h_b\|_1\log(1/\varepsilon)\).
Taking \(\varepsilon=e^{-3b}\) in \eqref{cl:Athb} and using
\eqref{hb bound} with \(n=1\), we obtain
\begin{equation}\label{eq:log-band-one}
 \|A_t h_b\|_\infty\le C\bigl(e^{-b}+b\|h_b\|_1\bigr).
\end{equation}
\end{subequations}
Finally, \eqref{hb bound} gives \(b\|h_b\|_1\le Kb^{1-m}\),
which proves the claim with \(\delta=m-1\).
\end{proof}

\begin{remark}[$n=1$]\label{rem:log-one-endpoint}
Let \(\omega,f,u\) be as in Theorem~\ref{thm:linear} with \(n=1\).
If \(\int_M |f|\log(e+|f|)\,d\nu<\infty\), then \(u\) is continuous.
Indeed, inserting \eqref{eq:log-band-one} from Claim~\ref{cl:log-band}
in Claim \ref{eq:log-sum}, we use
\(\sum_{j\ge0}e^{-b_j}\le e^{-R}/(1-e^{-1})\le C\sqrt t\)
since \(b_j\ge R+j\). The sets \(\{b_j<L\le2b_j\}\) are disjoint, so
\[
 E_f(t)\le C\left(\sqrt t+\sum_{j\ge0}b_j\|h_{b_j}\|_1\right)
 \le C\left(\sqrt t+\int_{\{L>R\}}|f|L\,d\nu\right).
\]
The last integral tends to zero as \(R\to\infty\) for each fixed \(f\).
Thus \(E_f(t)\to0\), and by Theorem~\ref{thm:linear}, we prove continuity.
\end{remark}

\subsubsection{Sharpness of the logarithmic threshold and exponent}\label{rem:log-obstruction}

\begin{proposition}\label{prop:log-sharpness}
Let \((M,\omega_0)\) be a flat complex torus of dimension \(n\ge2\)
and take \(\omega=\omega_0\). For each \(m\ge n-1\), there exist
\(f,u\) as in Definition~\ref{fLCMA} satisfying \eqref{eq:log-data}
for some \(K<\infty\) with the following properties.
\begin{enumerate}
\renewcommand{\labelenumi}{\textup{(\roman{enumi})}}
\item Failure of boundedness at \(m=n-1\): if \(m=n-1\), then \(u\notin L^\infty(M)\).
\item Sharpness of the logarithmic exponent \(\delta=\frac{m-n+1}{n}\): if \(m>n-1\), then \(u\in C^0(M)\) and
\[
 \lim_{d\downarrow0}\big(\log(e/d)\big)^\gamma\Omega_u(d)=+\infty
 \qquad\text{for every }\gamma>\delta.
\]
\end{enumerate}
\end{proposition}
\begin{proof}
Put \(\delta=(m-n+1)/n\ge0\).
Choose a Euclidean coordinate ball \(B=B_{\omega_0}(0,r_0)\) with
\(r_0<e^{-e}\) and a smooth cutoff \(\chi\in C_c^\infty(B)\) equal
to one near the origin. On \(B\setminus\{0\}\), we put
\[
 a(s)=\frac{1}{s^{1+\delta}\log s},\quad
 v(z)=\chi(z)\int_e^s a(\tau)\,d\tau,\quad s=\log(1/r),\quad r=d_{\omega_0}(z,0) .
\]
Extend \(v\) by zero outside \(B\) and set
\(f=\Delta_{\omega_0}v\) on \(M\setminus\{0\}\).
Near the origin, \(v_r=-a(s)/r\) and \(v_{rr}=(a'(s)+a(s))/r^2\).
By \eqref{eq:laplacians} and the radial Laplacian in real dimension \(2n\),
\[
 2f=2\Delta_{\omega_0}v=v_{rr}+\frac{2n-1}{r}v_r
    =\frac{a'(s)-(2n-2)a(s)}{r^2}.
\]
Since \(|a'(s)|\le C a(s)/s\), we have
\(|f|\le C r^{-2}a(s)\) and \(\log(e+|f|)\le Cs\).
Using \(m-n(1+\delta)=-1\) and polar coordinates, we obtain
\[
 \int_M |f|^n\log^m(e+|f|)\,d\nu
 \le C\left(1+\int_e^\infty s^m a(s)^n\,ds\right)
 = C\left(1+\int_e^\infty\frac{ds}{s(\log s)^n}\right)<\infty .
\]

Since \(n\ge2\), the bounds \(0\le v\le\log\log s\) and \(|v_r|\le1/r\)
imply \(v,\nabla v\in L^2\) near zero. We integrate by parts outside
\(B_{\omega_0}(0,\epsilon)\) and let \(\epsilon\downarrow0\).
The boundary terms for the gradient and the Laplacian vanish because
\[
 r^{2n-1}|v|\longrightarrow0,\qquad
 r^{2n-1}|v_r|=r^{2n-2}a(s)\longrightarrow0
 \qquad (r\downarrow0).
\]
Thus \[u=v-\nu(v)\in W^{1,2}(M),\quad \Delta_{\omega_0}u=f\text{ weakly on }M,\quad
\nu(f)=0.\]

If \(m=n-1\), then \(\delta=0\) and \(v=\log\log s\) near zero,
which proves \textup{(i)}.

If \(m>n-1\), then \(\delta>0\) and \(\int_e^\infty a(\tau)\,d\tau<\infty\),
so \(u\) extends continuously across the origin. For each sufficiently
small \(d=e^{-s}\), we choose \(z\) with \(d_{\omega_0}(z,0)=d\). Then
\[
 \Omega_u(d)\ge |u(0)-u(z)|
 =\int_s^\infty a(\tau)\,d\tau
 \ge\int_s^{2s}a(\tau)\,d\tau
 \ge c\,\frac{s^{-\delta}}{\log s}.
\]
Hence 
\[
 \big(\log(e/d)\big)^\gamma\Omega_u(d)
 \ge c\,\frac{s^{\gamma-\delta}}{\log s}\longrightarrow+\infty
 \qquad(d\downarrow0), \quad \forall \gamma>\delta.
 \qedhere
\]
\end{proof}

\subsection{The linearized super-potential}\label{sec:lcma-source-tests}

For the CMA equation \(\omega_\psi^n=\mu\), Dinh and Nguy\^en
\cite[Theorem~1.1 and Problem~1.4]{DinhNguyen2014} characterized
H\"older continuity of \(\psi\) by H\"older continuity of the
super-potential of \(\mu\). In dimension \(n\ge2\), boundedness or
continuity of the super-potential alone does not characterize the
corresponding regularity of \(\psi\). For LCMA, the linearized
super-potential \(F_f\) characterizes all three properties of \(u\).
It pairs the measure \(f\,\omega^n\) with test functions adapted
to \(L_\omega\).

\pagebreak[3]
\begin{definition}\label{def:linearized-superpotential}
Equip the test space
\[
 \mathcal P_\omega
 =\{v\in C^\infty(M,\R):\nu(v)=0,\ g_v=1+L_\omega v\ge0\}
\]
with the distance \(d_1(v,w)=\|v-w\|_{L^1(\nu)}\).
The linearized super-potential of \(f\) and its modulus are
\[
 F_f(v)=\int_M vf\,\omega^n,\qquad
 D_f(s)=\sup_{\substack{v,w\in\mathcal P_\omega\\ d_1(v,w)\le s}}
          |F_f(v)-F_f(w)|,\qquad s>0 .
\]
\end{definition}
\begin{lemma}\label{lem:lcma-densities}
The map \(v\mapsto g_v=1+L_\omega v\) is a bijection from
\(\mathcal P_\omega\) onto the set of smooth probability densities
with respect to \(\nu\),
\[
 \{g\in C^\infty(M,\R):g\ge0,\ \nu(g)=1\}.
\]
Its inverse is \(g\mapsto\mathcal G_\omega(1-g)\).
\end{lemma}
\begin{proof}
For \(v\in\mathcal P_\omega\), \(g_v\) is smooth and nonnegative
by Definition~\ref{def:linearized-superpotential}. By
\eqref{eq:background-measure} and \eqref{eq:form},
\[
 \int_M g_v\,d\nu=1+\int_M L_\omega v\,d\nu
 =1-q_\omega(1,v)=1 .
\]
Conversely, let \(g\ge0\) be smooth with \(\nu(g)=1\).
Then \(1-g\in L^2_0(\nu)\). Since \(-L_\omega\) is invertible on
\(L^2_0(\nu)\) by \eqref{eq:green-inverse}, the problem
$
 -L_\omega v=1-g$ with $\nu(v)=0
$
has the unique solution \(v=\mathcal G_\omega(1-g)\).
By elliptic regularity, \(v\in C^\infty(M,\R)\), and
\(1+L_\omega v=g\ge0\). Thus \(v\) is the unique element of
\(\mathcal P_\omega\) with \(g_v=g\).
\end{proof}
\begin{proposition}\label{prop:lcma-source-tests}
For \(f,u\) as in Definition~\ref{fLCMA}, 
\begin{equation}\label{eq:lcma-test-osc}
 \begin{aligned}
 \|u\|_\infty=\sup_{v\in\mathcal P_\omega}|F_f(v)|,\qquad
 \operatorname{ess\,osc}_M u
 =\sup_{v,w\in\mathcal P_\omega}|F_f(v)-F_f(w)|.
 \end{aligned}
\end{equation}
Moreover,
\begin{equation}\label{eq:lcma-test-res}
 E_f(t)\le D_f(2t)\le 4E_f(t),\qquad 0<t\le1 .
\end{equation}
\end{proposition}
\begin{proof}
\textbf{Step 1. Averages of \(u\) and proof of \eqref{eq:lcma-test-osc}.}
By \eqref{eq:metric-density} and \eqref{eq:background-measure},
\(\omega^n=\rho\,d\nu\). Testing \eqref{eq:linearized-equation} against
\(v\in\mathcal P_\omega\) and using \(H=-\rho f\), \eqref{eq:form}
and \(\nu(u)=0\), we get
\[
 F_f(v)=-\int_M vH\,d\nu=-q_\omega(u,v)
 =\int_M uL_\omega v\,d\nu=\int_M ug_v\,d\nu .
\]

Let \(b\in L^1(\nu)\) be real. By Lemma~\ref{lem:lcma-densities},
\(g_v\) ranges over all smooth probability densities, including the
standard mollifiers \(g_{x,\varepsilon}\) in normal coordinates at \(x\),
supported in \(B_{\omega_0}(x,\varepsilon)\) and normalized with respect
to \(\nu\). At every Lebesgue point \(x\) of \(b\), due to the Lebesgue
differentiation theorem
$
 \int_M b\,g_{x,\varepsilon}\,d\nu\longrightarrow b(x), \varepsilon\downarrow0.
$
Thus the averages \(\int_M bg_v\,d\nu\) lie between the essential bounds
of \(b\) and approximate \(b(x)\) for \(\nu\)-almost every \(x\).
Since \(v\) and \(w\) can be chosen independently, we obtain
\[
 \sup_{v\in\mathcal P_\omega}\left|\int_M bg_v\,d\nu\right|=\|b\|_\infty,
 \qquad
 \sup_{v,w\in\mathcal P_\omega}\left|\int_M b(g_v-g_w)\,d\nu\right|
 =\operatorname{ess\,osc}_M b.
\]
Taking \(b=u\), we get
\eqref{eq:lcma-test-osc}. We use the first identity again in Step~3
with \(b=z_t\).

\medskip
\noindent\textbf{Step 2. The upper bound in \eqref{eq:lcma-test-res}.}
Fix \(0<t\le1\) and \(v,w\in\mathcal P_\omega\).
The testing identity \eqref{eq:zt-test} uses only the weak equation
in Definition~\ref{def:resolvent-error} and \eqref{eq:form}.
It extends by linearity to every smooth real \(\chi\), since
\(\chi=(\chi+c)-c\) with both terms nonnegative for \(c\) large. Take
\[
 \chi=(t^{-1}-L_\omega)(v-w)
 =t^{-1}(v-w)-(g_v-g_w).
\]
By Lemma~\ref{lem:lcma-densities}, \(\|g_v\|_1=\|g_w\|_1=1\).
If \(d_1(v,w)\le2t\), by Definition~\ref{def:linearized-superpotential}
\[
 \|\chi\|_1\le t^{-1}d_1(v,w)+\|g_v\|_1+\|g_w\|_1
 \le 2+1+1=4 .
\]
By \eqref{eq:resolvent}, \eqref{eq:resolvent-order},
\(A_t=(t^{-1}-L_\omega)^{-1}=t\mathcal R_t\), so \(A_t\chi=v-w\).
Using \eqref{eq:zt-test}, Definition~\ref{def:resolvent-error}
\[
 \begin{aligned}
 F_f(v)-F_f(w)
 =\int_M \rho f A_t\chi\,d\nu=-\int_M z_t\chi\,d\nu\le\|z_t\|_\infty\|\chi\|_1\le4E_f(t).
 \end{aligned}
\]
By Definition~\ref{def:linearized-superpotential}, \(D_f(2t)\le4E_f(t)\).

\medskip
\noindent\textbf{Step 3. The lower bound in \eqref{eq:lcma-test-res}.}
For each \(v\in\mathcal P_\omega\), take \(w=\mathcal R_t v\).
We first verify that \(w\in\mathcal P_\omega\).
By \eqref{eq:resolvent}, \(w-tL_\omega w=v\), and by elliptic regularity, \(w\in C^\infty(M,\R)\). Integrating this equation and using
\eqref{eq:form}, we obtain \(\nu(w)=\nu(v)=0\).

By Definition~\ref{def:linearized-superpotential},
\(g_v=1+L_\omega v\ge0\). Put \(g_w=1+L_\omega w\).
Since \(L_\omega 1=0\) and \(w-tL_\omega w=v\), 
\[
 \begin{aligned}
 (I-tL_\omega)g_w
 &=(I-tL_\omega)(1+L_\omega w)
 =1+L_\omega w-tL_\omega^2w\\
 &=1+L_\omega(w-tL_\omega w)
 =1+L_\omega v=g_v .
 \end{aligned}
\]
Applying \(\mathcal R_t=(I-tL_\omega)^{-1}\) from \eqref{eq:resolvent}
and using positivity in \eqref{eq:resolvent-order}, we obtain
\(g_w=\mathcal R_t g_v\ge0\). Thus \(w\in\mathcal P_\omega\).

By Lemma~\ref{lem:lcma-densities},
\(\|g_w\|_1=1\). Since \(w-v=tL_\omega w=t(g_w-1)\), we obtain
\[
 d_1(v,w)=t\|g_w-1\|_1
 \le t\bigl(\|g_w\|_1+\|1\|_1\bigr)=2t .
\]
For this pair, the function \(\chi\) in Step~2 satisfies
\[
 -\chi=g_v-g_w-t^{-1}(v-w)=g_v-g_w+(g_w-1)=g_v-1 .
\]
Taking \(\xi=1\) in \eqref{eq:vt-weak},
\(t^{-1}\nu(z_t)=q_\omega(v_t,1)=0\) by \eqref{eq:form}. Hence
\[
 F_f(v)-F_f(\mathcal R_t v)=\int_M z_t(g_v-1)\,d\nu
 =\int_M z_tg_v\,d\nu .
\]
Applying Step~1 to \(b=z_t\in L^1(\nu)\) and using
Definitions~\ref{def:resolvent-error} and~\ref{def:linearized-superpotential},
we conclude that
\[
 \begin{aligned}
 E_f(t)=\|z_t\|_\infty
 =\sup_{v\in\mathcal P_\omega}\left|\int_M z_tg_v\,d\nu\right|
 =\sup_{v\in\mathcal P_\omega}|F_f(v)-F_f(\mathcal R_t v)|
 \le D_f(2t).
 \end{aligned}
 \qedhere
\]
\end{proof}

\begin{remark}[Modulus of the linearized super-potential]\label{rem:superpotential-modulus}
For continuous \(u\) as in Theorem~\ref{thm:linear},
\eqref{eq:main-modulus} and \eqref{eq:lcma-test-res} give
\begin{equation}\label{eq:superpotential-modulus}
 C^{-1}\Omega_u(t^{1/\alpha})\le E_f(t)
 \le D_f(2t)\le4E_f(t)\le C\Omega_u(t^{\eta/2}),\qquad 0<t\le1 .
\end{equation}
Under the hypotheses of Theorem~\ref{thm:capacity-data} with
continuous \(\psi\), \eqref{eq:lcma-test-res} and \eqref{eq:aux-error} give
\[
 D_f(2t)\le C\big[at+(K+B)t^\eta+B\Omega_\psi(t^{\eta/2})\big]
 \longrightarrow0\qquad(t\downarrow0).
\]
\end{remark}

\begin{corollary}\label{cor:superpotential-criteria}
Under the assumptions of Theorem~\ref{thm:linear}, the following
equivalences hold on \((\mathcal P_\omega,d_1)\).
\begin{enumerate}
\renewcommand{\labelenumi}{\textup{(\roman{enumi})}}
\item Boundedness:
$
 u\in L^\infty(M)
 \quad\Longleftrightarrow\quad
 \sup_{v\in\mathcal P_\omega}|F_f(v)|<\infty
 \quad\Longleftrightarrow\quad E_f(1)<\infty .
$
\item Continuity: The solution \(u\) is continuous
if and only if \(F_f\) is uniformly continuous. Equivalently,
$
 u\in C^0(M)
 \quad\Longleftrightarrow\quad
 \lim_{s\downarrow0}D_f(s)=0
 \quad\Longleftrightarrow\quad
 \lim_{t\downarrow0}E_f(t)=0 .
$
\item H\"older continuity: The solution \(u\) is H\"older
continuous if and only if \(F_f\) is H\"older continuous, possibly
with a different exponent. Equivalently,
\(E_f(t)=O(t^\sigma)\) as \(t\downarrow0\) for some \(0<\sigma\le1\).
More precisely, for \(0<\beta,\sigma\le1\),
\[
 \begin{aligned}
 u\in C^\beta(\omega_0)
 &\ \Longrightarrow\ D_f(s)\le C[u]_{C^\beta(\omega_0)}s^{\beta\eta/2}
                          \quad(0<s\le2),\\
 D_f(s)\le As^\sigma\ \ (0<s\le2)
 &\ \Longrightarrow\ \|u\|_{C^{\alpha\sigma}(\omega_0)}\le CA .
 \end{aligned}
\]
\end{enumerate}
\end{corollary}
\begin{proof}
Part~\textup{(i)} follows from \eqref{eq:lcma-test-osc} and \eqref{eq:main-sup}.

For \textup{(ii)}, \(F_f\) is uniformly continuous exactly when
\(D_f(s)\to0\) as \(s\downarrow0\). By \eqref{eq:lcma-test-res} and
Theorem~\ref{thm:linear}, this is equivalent to \(E_f(t)\to0\) as
\(t\downarrow0\) and hence to continuity of \(u\).

For \textup{(iii)}, the first estimate follows from \eqref{eq:superpotential-modulus}
with \(t=s/2\) and \(\Omega_u(r)\le [u]_{C^\beta(\omega_0)}r^\beta\).
Conversely, if \(D_f(s)\le As^\sigma\) for \(0<s\le2\), then
by \eqref{eq:lcma-test-res}, \(E_f(t)\le D_f(2t)\le2^\sigma At^\sigma\)
for \(0<t\le1\), so \eqref{eq:main-power} gives the second estimate.

By \eqref{eq:lcma-test-res}, the power bounds for \(D_f\) and \(E_f\)
near zero are equivalent. Either implies continuity of \(u\) by
\textup{(ii)}, so \(D_f(s)\le2\|u\|_\infty\) by \eqref{eq:lcma-test-osc}.
Thus the power bound for \(D_f\) extends to all \(s>0\) after increasing
the constant.
\end{proof}

\begin{remark}[A prescribed H\"older exponent]\label{rem:lcma-fixed-exponent}
For the distance \(d_1(v,w)=\|v-w\|_{L^1(\nu)}\),
Corollary~\ref{cor:superpotential-criteria}\textup{(iii)} gives, for
\(0<\beta,\sigma\le1\),
\[
 \begin{aligned}
 u\in C^\beta(\omega_0)
 &\quad\Longrightarrow\quad F_f\in C^{\beta\eta/2}(\mathcal P_\omega,d_1),\\
 F_f\in C^\sigma(\mathcal P_\omega,d_1)
 &\quad\Longrightarrow\quad u\in C^{\alpha\sigma}(\omega_0).
 \end{aligned}
\]
Since \(0<\alpha,\eta<1\), each estimate gives a smaller exponent.
In particular, starting with exponent \(\beta\) for \(u\) and applying
both estimates in succession, we have only \(\alpha\beta\eta/2\).

To characterize a prescribed exponent \(0<\gamma\le1\) for \(u\),
we equip \(\mathcal P_\omega\) with the distance
\[
 d_{\omega,\gamma}(v,w)
 =\sup_{[a]_{C^\gamma(\omega_0)}\le1}
    \left|\int_M a L_\omega(v-w)\,d\nu\right| .
\]
Then
$
 u\in C^\gamma(\omega_0)
 \quad\Longleftrightarrow\quad
 F_f\text{ is Lipschitz on }(\mathcal P_\omega,d_{\omega,\gamma}).
$
When these conditions hold, we have the exact identity
\begin{align}\label{holderLip}
 [u]_{C^\gamma(\omega_0)}=\operatorname{Lip}_{d_{\omega,\gamma}}(F_f).
\end{align}

Since \(L_\omega(v-w)=g_v-g_w\), we have
\[
 \int_M a L_\omega(v-w)\,d\nu
 =\int_{M\times M}\bigl(a(z)-a(z')\bigr)
     g_v(z)g_w(z')\,d\nu(z)\,d\nu(z').
\]
Thus \(d_{\omega,\gamma}(v,w)\le\operatorname{diam}_{\omega_0}(M)^\gamma\).
If \(d_{\omega,\gamma}(v,w)=0\), testing with a sufficiently small
positive multiple of \(v-w\), we get \(q_\omega(v-w)=0\) by \eqref{eq:form}.
Hence \(v=w\) by
\eqref{eq:dirichlet-energy} and the normalization \(\nu(v)=\nu(w)=0\).

Write \(K=\operatorname{Lip}_{d_{\omega,\gamma}}(F_f)\).
By Step~1 of the proof of Proposition~\ref{prop:lcma-source-tests},
\[
 F_f(v)-F_f(w)=\int_M uL_\omega(v-w)\,d\nu .
\]
Suppose \(u\in C^\gamma(\omega_0)\). If \([u]_{C^\gamma(\omega_0)}=0\),
then \(u\) is constant and hence vanishes by the normalization
\(\nu(u)=0\) in \eqref{eq:linearized-equation}. Thus \(F_f(v)=F_f(w)\)
for all \(v,w\in\mathcal P_\omega\), so \(K=0\).

If \([u]_{C^\gamma(\omega_0)}>0\), take
$
 a=\frac{u}{[u]_{C^\gamma(\omega_0)}}.
$
Then \([a]_{C^\gamma(\omega_0)}=1\), so by the definition of
\(d_{\omega,\gamma}\),
\[
 \begin{aligned}
 |F_f(v)-F_f(w)|
 =[u]_{C^\gamma(\omega_0)}
   \left|\int_M aL_\omega(v-w)\,d\nu\right|
\le [u]_{C^\gamma(\omega_0)}\,d_{\omega,\gamma}(v,w).
 \end{aligned}
\]
Taking the supremum over distinct \(v,w\in\mathcal P_\omega\), we obtain
\[
 K=\sup_{v\ne w}\frac{|F_f(v)-F_f(w)|}{d_{\omega,\gamma}(v,w)}
 \le [u]_{C^\gamma(\omega_0)} .
\]

Conversely, suppose \(K<\infty\) and let \(x,y\) be Lebesgue points of \(u\).
By Lemma~\ref{lem:lcma-densities}, choose \(v,w\in\mathcal P_\omega\)
with \(g_v=g_{x,\varepsilon}\) and \(g_w=g_{y,\varepsilon}\) as in
Step~1 of the proof of Proposition~\ref{prop:lcma-source-tests}.
On the support of \(g_v(z)g_w(z')\),
\(d_{\omega_0}(z,z')\le d_{\omega_0}(x,y)+2\varepsilon\).
The double integral above thus implies
\[
 |F_f(v)-F_f(w)|\le Kd_{\omega,\gamma}(v,w)
 \le K\bigl(d_{\omega_0}(x,y)+2\varepsilon\bigr)^\gamma .
\]
By Lebesgue differentiation, \(F_f(v)\to u(x)\) and \(F_f(w)\to u(y)\)
as \(\varepsilon\downarrow0\). Hence
\[
 |u(x)-u(y)|\le Kd_{\omega_0}(x,y)^\gamma .
\]
Extending from the dense set of Lebesgue points, we have
\([u]_{C^\gamma(\omega_0)}\le K\), proving \eqref{holderLip}.
\end{remark}

\section{Applications}\label{sec:applications}

We apply Corollary~\ref{cor:pointwise-data} to the pseudo-Calabi flow.
An $L^p$ bound for the volume ratio with $p>1$ gives two-sided
pointwise bounds after a positive waiting time by
\cite[Proposition~3.2]{TZ}. We then apply \eqref{eq:main-trace}
to the pressure and use the regularity estimates of Cheng and
Tian \cite{CT}.

\subsection{The pressure and the energy functionals}\label{sec:preliminaries}

Write $\omega=\omega_\varphi=\omref+\ddc\varphi>0$,
$F=\log(\omega^n/\omref^n)$ and
$R(\omega)=\tr_\omega\Ric(\omega)$. We use \eqref{eq:laplacians}
and normalize $\int_M\omref^n=1$. This is possible since
$(\omref,\varphi(t))\mapsto(c\omref,c\varphi(t/c))$ preserves
\eqref{eq:flow} for $c>0$. The average scalar curvature is
$\underline R=n\int_M\Ric(\omref)\wedge\omref^{n-1}$.
Define the pressure $P$ by
\begin{equation}\label{eq:P}
 \Delta_\varphi P=\underline R-\tr_\omega\Ric(\omref),\qquad
 \int_M P\,\omega^n=0.
\end{equation}
Let $\mathcal H$ be the space of smooth K\"ahler potentials in
$[\omref]$. We work on $\mathcal H_0=\{\varphi\in\mathcal H:E(\varphi)=0\}$,
where
\[
 E(\varphi)=\frac1{n+1}\sum_{k=0}^n
       \int_M\varphi\,\omega^k\wedge\omref^{n-k},\qquad
 dE_\varphi(u)=\int_M u\,\omega^n.
\]
Since $E(\varphi+a)=E(\varphi)+a$, this fixes the additive constant.
As in \cite[(2.4)--(2.6)]{TZ}, the normalized velocity of the flow is
\begin{equation}\label{eq:velocity}
 v:=\dot\varphi=F+P-\int_M F\,\omega^n,\qquad
 \int_M v\,\omega^n=0.
\end{equation}
If $\|F\|_{C^0}\le B$, then $\tr_\omega\omref\ge ne^{-B/n}$, so the
right-hand side of \eqref{eq:P} is bounded in absolute value by
$C_B\tr_\omega\omref$. Applying \eqref{eq:main-trace} to
$P-\int_M P\,\omref^n$ and using $\|P\|_{C^0}\le\osc_M P$ gives
\begin{equation}\label{eq:P-bound}
 \|F\|_{C^0}\le B\quad\Longrightarrow\quad
 \|P\|_{C^{\alpha\eta}(\omref)}\le C_B .
\end{equation}

Since $\Ric(\omega)=\Ric(\omref)-\ddc F$, \eqref{eq:velocity} is
equivalent on $\mathcal H_0$ to the pseudo-Calabi flow
\begin{equation}\label{eq:flow}
 \Delta_\varphi\dot\varphi=\underline R-R(\omega).
\end{equation}
The Mabuchi K-energy \cite{Mabuchi1986} is defined by $\mathcal M(0)=0$
and $d\mathcal M_\varphi(u)=\int_M u(\underline R-R(\omega))\,\omega^n$.
Along \eqref{eq:flow}, we have the dissipation identity of Chen and
Zheng \cite[Theorem~3.1]{CZ}
\begin{equation}\label{prop:flow-dissipation}
 \frac{d}{dt}\mathcal M(\varphi(t))=-\int_M|\partial v|_\omega^2\,\omega^n .
\end{equation}

Let $d_1$ be the path-length distance induced by
$\int_M|u|\,\omega^n$ on $T_\varphi\mathcal H$ \cite{Darvas}.
For $g\in G=\Aut_0(M)$, let $u_g\in\mathcal H_0$ satisfy
$\omega_{u_g}=(g^{-1})^*\omref$. The action
\begin{equation}\label{flow:action}
 g\cdot\varphi=u_g+\varphi\circ g^{-1},\qquad
 \omega_{g\cdot\varphi}=(g^{-1})^*\omega_\varphi
\end{equation}
preserves $E$ and path lengths by change of variables in $dE$ and
the tangent norm. In particular,
\begin{equation}\label{flow:action-distance}
 d_1(g\cdot\varphi,g\cdot\psi)=d_1(\varphi,\psi).
\end{equation}

\begin{definition}\label{def:properness}
Set $d_{1,G}(0,\varphi)=\inf_{g\in G}d_1(0,g\cdot\varphi)$.
The K-energy is \emph{proper modulo automorphisms} if it is bounded
below on $\mathcal H_0$ and $\mathcal M(\varphi_j)\to+\infty$
whenever $d_{1,G}(0,\varphi_j)\to+\infty$ for a sequence in $\mathcal H_0$.
\end{definition}
If $\mathcal M$ is bounded below, then by Chen and Cheng
\cite[Lemma~4.11]{CC} we have
\begin{equation}\label{prop:automorphisms}
 \mathcal M(g\cdot\varphi)=\mathcal M(\varphi),\qquad g\in G.
\end{equation}

For the functionals
\begin{equation}\label{flow:energies}
 I(\varphi)=\int_M\varphi\,(\omref^n-\omega^n),\qquad
 J(\varphi)=\int_M\varphi\,\omref^n-E(\varphi),
\end{equation}
integration by parts and comparison of the mixed terms give
\begin{equation}\label{flow:JK}
 0\le J\le n(I-J),\qquad 0\le I-J\le nJ,\qquad
 \int_M|\partial\varphi|_\omega^2\,\omega^n\le(n+1)(I-J).
\end{equation}
For $\varphi\in\mathcal H_0$, we use the standard estimates
\cite{Darvas}
\begin{equation}\label{prop:J-distance}
 0\le\sup_M\varphi\le J(\varphi)+C,\qquad
 C^{-1}J(\varphi)-C\le d_1(0,\varphi)\le CJ(\varphi)+C .
\end{equation}
Chen's formula \cite{Chen2000}, the calculation in
\cite[(5.13)--(5.16)]{TZ} and $E(\varphi)=0$ yield
\begin{equation}\label{lem:entropy-comparison}
 \left|\mathcal M(\varphi)-\int_M F\,\omega^n\right|=
 \left|
  -\sum_{k=0}^{n-1}\int_M\varphi\,\Ric(\omref)\wedge\omega^k\wedge\omref^{n-1-k}\right|
 \le C(1+J(\varphi)).
\end{equation}
Indeed, the middle integrals are bounded by $C\sup_M\varphi$
using $|\Ric(\omref)|_{\omref}\le C$,
then \eqref{prop:J-distance}.

\subsection{Finite-time estimates for the volume form}\label{sec:volume}

We extend the toric estimate of Tian and Zheng
\cite[Proposition~3.1]{TZ} to any compact K\"ahler manifold.
The decay of the initial term in \eqref{flow:moment-integrated}
will be essential in Section~\ref{sec:convergence}.

\begin{theorem}\label{flow:lp}
Let $\varphi(t)\in\mathcal H_0$ solve \eqref{eq:flow} smoothly on
$[0,T)$, $T<\infty$. For every $p>1$,
\begin{equation}\label{flow:finite-lp}
 \sup_{0\le t<T}\int_M e^{pF(t)}\,\omref^n\le C_{p,T},
\end{equation}
where the constant also depends on $(M,\omref)$ and $\varphi(0)$.
More precisely, there exists $A>0$ depending only on $(M,\omref)$
such that
\begin{equation}\label{flow:moment}
 I_p(t):=\int_M e^{p(F(t)-A\varphi(t))}\,\omref^n
\end{equation}
satisfies
\begin{equation}\label{flow:moment-integrated}
 \log I_p(t)\le e^{-A(t-s)}\log I_p(s)+C_{B,p}(1-e^{-A(t-s)})
\end{equation}
whenever $0\le s\le t<T$ and $J(\varphi)+\int_M F\,\omega^n\le B$
on $[s,t]$. Here $C_{B,p}$ depends only on $(M,\omref)$, $B$ and $p$.
\end{theorem}

\begin{lemma}\label{lem:flow-finite-energy}
Along the flow, for $0\le s\le t<T$,
\begin{equation}\label{flow:finite-energy}
 J(\varphi(t))+\int_M F(t)\,\omega(t)^n
 \le Ce^{C(t-s)}
 \left(1+J(\varphi(s))+\int_M F(s)\,\omega(s)^n\right),
\end{equation}
where $\omega(t)=\omega_{\varphi(t)}$ and $C$ depends only on $(M,\omref)$.
\end{lemma}
\begin{proof}
The entropy $\int_M F\,\omega^n$ is nonnegative by Jensen's inequality.
By \eqref{flow:JK} and \eqref{lem:entropy-comparison}, we can choose
$D,D_0>0$ depending only on $(M,\omref)$ so that
$Y=\mathcal M+D(I-J)+D_0$ satisfies
\begin{equation}\label{flow:energy-bound}
 1+J+\int_M F\,\omega^n\le Y\le C\left(1+J+\int_M F\,\omega^n\right).
\end{equation}
Since $I-J=-\int_M\varphi\,\omega^n$ on $\mathcal H_0$ and
$\partial_t\omega^n=(\Delta_\varphi v)\omega^n$, we obtain from
\eqref{eq:velocity} and \eqref{prop:flow-dissipation}
\begin{equation}\label{flow:energy-derivative}
 Y'=\int_M\left(-|\partial v|_\omega^2+
 D\operatorname{Re}\langle\partial\varphi,\partial v\rangle_\omega\right)\omega^n
 \le\frac{D^2}{4}\int_M|\partial\varphi|_\omega^2\,\omega^n\le CY
\end{equation}
by \eqref{flow:JK}. Gronwall's inequality gives \eqref{flow:finite-energy}.
\end{proof}

We next prove a weighted analogue of \cite[Proposition~4.12]{TZ}.

\begin{lemma}\label{lem:flow-envelopes}
There exists $A>0$ depending only on $(M,\omref)$ such that
$A\omref\pm\Ric(\omref)>0$ and, for every $\varphi\in\mathcal H_0$
with $J(\varphi)+\int_M F\,\omega^n\le B$,
\begin{equation}\label{flow:envelopes}
 \int_M e^{-p(P+A\varphi)}\,\omref^n\le C_{B,p}\qquad(p>1).
\end{equation}
\end{lemma}
\begin{proof}
For $A$ large set $\theta_\pm=A\omref\pm\Ric(\omref)>0$.
Let $w_\pm$ be the $\theta_\pm$-plurisubharmonic envelopes of
$A\varphi\pm P$ and $D_\pm=\{w_\pm=A\varphi\pm P\}$.
By \cite[Theorem~1.4]{DGL}, the forms
$A\omega\pm(\Ric(\omref)+\ddc P)$ are semipositive on $D_\pm$.
Their $\omega$-traces are $nA\pm\underline R$ by \eqref{eq:P}.
The contact set formula \cite[Corollary~2.5, (2.6)]{BD2012} and
the arithmetic--geometric mean inequality give
\begin{equation}\label{flow:contact}
 (\theta_\pm+\ddc w_\pm)^n
 =\mathbf 1_{D_\pm}\big(A\omega\pm(\Ric(\omref)+\ddc P)\big)^n
 \le (A\pm\underline R/n)^n\mathbf 1_{D_\pm}\,\omega^n .
\end{equation}
The envelopes are bounded and thus have full mass. Consequently,
\begin{equation}\label{flow:contact-volume}
 \int_{D_\pm}\omega^n\ge
 \frac{\int_M\theta_\pm^n}{(A\pm\underline R/n)^n}\longrightarrow1
 \qquad(A\to\infty).
\end{equation}
Fix $A$ so that $\int_{D_+\cap D_-}\omega^n\ge1/2$.

Put $s_\pm=\sup_M w_\pm$ and $z_\pm=w_\pm-s_\pm$.
The $\alpha$-invariant estimate
\cite[proof of Theorem~2.1]{DGL} gives
$\int_M e^{-\epsilon z_\pm}\,\omref^n\le C$ for some fixed $\epsilon>0$
(see also \cite{MR1857051}). Jensen's inequality yields
\begin{equation}\label{flow:entropy-duality}
 \epsilon\int_M(-z_\pm)\,\omega^n
 \le \int_M F\,\omega^n+\log\int_M e^{-\epsilon z_\pm}\,\omref^n\le C_B .
\end{equation}
Integrating $s_-+z_-\le A\varphi-P$ and using \eqref{eq:P} gives
$s_-\le -A(I-J)+C_B\le C_B$. On $D_+\cap D_-$ we have
$s_++s_-\ge2A\varphi$. Averaging over this intersection yields
\begin{equation}\label{flow:contact-sum}
 s_++s_-\ge -4A\int_M(\sup_M\varphi-\varphi)\,\omega^n
 =-4A(\sup_M\varphi+I-J)\ge-C_B
\end{equation}
by \eqref{flow:JK} and \eqref{prop:J-distance}. Thus $s_+\ge-C_B$.

By \eqref{flow:contact} and \eqref{flow:entropy-duality},
\begin{equation}\label{flow:envelope-energy}
 \int_M(-z_+)(\theta_++\ddc z_+)^n
 \le (A+\underline R/n)^n\int_M(-z_+)\,\omega^n\le C_B.
\end{equation}
In our $\ddc$ convention, set $c=(\int_M\theta_+^n)^{-1/n}$,
$\widehat\theta=c\theta_+$ and $u=cz_+-1$.
Then $\int_M\widehat\theta^n=1$, $\sup_M u=-1$ and
\[
 \int_M(-u)(\widehat\theta+\ddc u)^n
 =1+c^{n+1}\int_M(-z_+)(\theta_++\ddc z_+)^n\le C_B.
\]
The Moser--Trudinger inequality of Di Nezza, Guedj and Lu
\cite[Corollary~2.2]{DGL}, with energy exponent one and an integer
$k\ge p/c$, gives
$\int_M e^{-pz_+}\,\omref^n\le C\int_M e^{-ku}\,\widehat\theta^n\le C_{B,p}$.
Since $P+A\varphi\ge s_++z_+$, this proves \eqref{flow:envelopes}.
\end{proof}

\begin{proof}[Proof of Theorem~\ref{flow:lp}]
Assume $J(\varphi)+\int_M F\,\omega^n\le B$ on $[s,t]$.
Take $A$ from Lemma~\ref{lem:flow-envelopes} and set
$\lambda_p=pA/(p-1)$ and $G_p=F-\lambda_p\varphi$.
We introduce the probability measure
\[
 d\mu_p:=I_p^{-1}e^{p(F-A\varphi)}\,\omref^n
 =I_p^{-1}e^{(p-1)G_p}\,\omega^n ,
\]
where the second equality follows from $\omega^n=e^F\omref^n$.
We follow \cite[(5.31)--(5.36)]{TZ} in fixed coordinates, where
$\partial_t F=\Delta_\varphi v$. Differentiating \eqref{flow:moment}
and using \eqref{eq:velocity}, we obtain
\[
 \frac{d}{dt}\log I_p
 =p\int_M\Delta_\varphi v\,d\mu_p
 -pA\int_M(F+P)\,d\mu_p+pA\int_M F\,\omega^n .
\]
By \eqref{eq:P}, \eqref{eq:velocity} and
$\Delta_\varphi\varphi=n-\tr_\omega\omref$,
\[
 \Delta_\varphi v
 =\Delta_\varphi G_p+\underline R+n\lambda_p
   -\tr_\omega\bigl(\Ric(\omref)+\lambda_p\omref\bigr)
 \le\Delta_\varphi G_p+\underline R+n\lambda_p ,
\]
since $\lambda_p>A$ and $\Ric(\omref)+A\omref>0$.
Using the second expression for $d\mu_p$, we integrate by parts to obtain
\[
 \int_M\Delta_\varphi G_p\,d\mu_p
 =-(p-1)\int_M|\partial G_p|_\omega^2\,d\mu_p\le0 .
\]
For the term involving $F+P$, Jensen's inequality and the first
expression for $d\mu_p$ give
\[
 -p\int_M(F+P)\,d\mu_p
 \le\log\int_M e^{-p(F+P)}\,d\mu_p
 =\log\int_M e^{-p(P+A\varphi)}\,\omref^n-\log I_p .
\]
Combining these bounds with \eqref{flow:envelopes} and
$\int_M F\,\omega^n\le B$, we obtain
\begin{equation}\label{flow:moment-derivative}
 \begin{aligned}
 \frac{d}{dt}\log I_p
 &\le p(\underline R+n\lambda_p)+pA\int_M F\,\omega^n
     +A\log\int_M e^{-p(P+A\varphi)}\,\omref^n-A\log I_p\\
 &\le C_{B,p}-A\log I_p .
 \end{aligned}
\end{equation}
Multiplying \eqref{flow:moment-derivative} by $e^{At}$ and integrating
from $s$ to $t$ yields \eqref{flow:moment-integrated} after absorbing
$1/A$ into $C_{B,p}$.
With $s=0$, Lemma~\ref{lem:flow-finite-energy} bounds $J$ and the
entropy on $[0,T)$. Thus \eqref{prop:J-distance} gives
$\int_M e^{pF(t)}\,\omref^n\le e^{pA\sup_M\varphi(t)}I_p(t)\le C_{p,T}$.
\end{proof}

\subsection{Long-time existence and convergence}\label{sec:convergence}

Chen, Cheng and Xu \cite[Theorems~1.1 and~1.2]{ChenChengXu}
also proved the following results.

\begin{theorem}\label{thm:existence}
For every initial K\"ahler metric in $[\omref]$, the pseudo-Calabi
flow \eqref{eq:flow} has a unique smooth solution in $[\omref]$
for all $t\ge0$.
\end{theorem}

\begin{theorem}\label{thm:convergence}
If the K-energy is proper modulo automorphisms in the sense of
Definition~\ref{def:properness}, then the pseudo-Calabi flow converges
smoothly and exponentially to a cscK metric in $[\omref]$.
More precisely, there exist $\varphi_\infty\in\mathcal H_0$ and
$\delta>0$ such that for every integer $k\ge0$,
\[
 \|\varphi(t)-\varphi_\infty\|_{C^{k+2}(\omref)}
 +\|\omega_{\varphi(t)}-\omega_{\varphi_\infty}\|_{C^k(\omref)}
 \le C_k e^{-\delta t}.
\]
\end{theorem}

\begin{proof}[Proof of Theorem~\ref{thm:existence}]
Let $[0,T)$ be the maximal interval of the unique smooth solution
given by Chen and Zheng \cite[Theorems~4.1 and~4.43]{CZ}.
Suppose $T<\infty$. For $T/2\le t<T$, apply
\cite[Proposition~3.2]{TZ} on $[t-T/2,t]$ with waiting time $T/4$,
using \eqref{flow:finite-lp} with $p=2$. Together with smoothness
on $[0,T/2]$ and \eqref{eq:velocity}, this gives
\begin{equation}\label{flow:finite-c0}
 \sup_{0\le t<T}
 \left(\|\varphi(t)\|_{C^0}+\|F(t)\|_{C^0}+
       \|P(t)\|_{C^0}+\|\dot\varphi(t)\|_{C^0}\right)\le C_T .
\end{equation}
By \eqref{eq:P-bound}, $P$ itself has the common spatial modulus
$C_T r^{\alpha\eta}$ required in \cite[Definition~4.3]{CT}.
Adding $\int_0^t\int_M F(a)\,\omega(a)^n\,da$ to $\varphi(t)$
recovers the normalization of \cite[(1.4)]{CT} without changing
$\omega$, $F$ or $P$. Thus \cite[Corollary~4.7]{CT} extends the
flow past $T$, a contradiction.
\end{proof}

A fixed pullback preserves \eqref{eq:flow} and $E=0$.
We choose one automorphism on each interval $[j,j+2]$ and compare
the weighted moments at $j+1$.

\begin{proposition}\label{flow:intervals}
Under the assumption of Theorem~\ref{thm:convergence}, there exist
$\sigma_j\in G$, $j=0,1,\ldots$, such that, writing
$\varphi_j(t)=\sigma_j\cdot\varphi(t)$ and
$F_j(t)=\log(\omega_{\varphi_j(t)}^n/\omref^n)$, we have
\[
 \sup_{j\ge0}\ \sup_{j\le t\le j+2}\int_M e^{pF_j(t)}\,\omref^n
 \le C_p\qquad(p>1).
\]
\end{proposition}
\begin{proof}
Properness and \eqref{prop:flow-dissipation} give
$d_{1,G}(0,\varphi(j))\le C$. Choose $\sigma_j$ so that
$d_1(0,\varphi_j(j))\le C$, taking $\sigma_0$ to be the identity.
By \eqref{prop:automorphisms},
$\mathcal M(\varphi_j(j))=\mathcal M(\varphi(j))\le\mathcal M(\varphi(0))$.
Thus \eqref{prop:J-distance} and \eqref{lem:entropy-comparison} bound
$J$ and the entropy at $j$. By \eqref{flow:finite-energy}, uniformly in $j$,
\begin{equation}\label{flow:interval-energy}
 J(\varphi_j(t))+\int_M F_j(t)\,\omega_{\varphi_j(t)}^n\le B
 \qquad(j\le t\le j+2).
\end{equation}

Set $h=\sigma_{j+1}\sigma_j^{-1}$. Since
$h\cdot\varphi_j=\varphi_{j+1}$, the isometry \eqref{flow:action-distance}
and \eqref{prop:J-distance} give
\begin{equation}\label{flow:transition}
 d_1(0,h\cdot0)\le d_1(0,\varphi_{j+1}(j+1))
                     +d_1(0,\varphi_j(j+1))\le C .
\end{equation}
The same holds for $h^{-1}$. By \eqref{prop:J-distance} and
$u_{h^{-1}}=-u_h\circ h$, we have $\|u_h\|_\infty\le C$.
For $\ell_h=\log((h^{-1})^*\omref^n/\omref^n)$, we have
\begin{equation}\label{flow:jacobian}
 \ddc(\ell_h+A u_h)=\Ric(\omref)-A\omref
       +(h^{-1})^*(A\omref-\Ric(\omref))\ge-2A\omref .
\end{equation}
Since $\int_M e^{\ell_h}\,\omref^n=1$, Jensen's inequality gives
$\int_M\ell_h\,\omref^n\le0$. The Green function estimate for
$\omref$ applied to $\ell_h+A u_h$ therefore gives $\sup_M\ell_h\le C$.

Write $I_{p,j}$ for \eqref{flow:moment} evaluated at $\varphi_j$.
At $t=j+1$, we have $F_{j+1}=\ell_h+F_j\circ h^{-1}$. By
\eqref{flow:action} and a change of variables,
\begin{equation}\label{flow:change-identity}
 I_{p,j+1}(j+1)=\int_M e^{((p-1)\ell_h-pA u_h)\circ h}
               e^{p(F_j-A\varphi_j)}\,\omref^n
 \le C_p I_{p,j}(j+1).
\end{equation}
Applying \eqref{flow:moment-integrated} on $[j,j+1]$ now gives
\[
 \log I_{p,j+1}(j+1)\le e^{-A}\log I_{p,j}(j)+C_p .
\]
Since $e^{-A}<1$, iteration bounds $I_{p,j}(j)$ uniformly.
Applying \eqref{flow:moment-integrated} again bounds $I_{p,j}$ on $[j,j+2]$.
The result follows as in the proof of Theorem~\ref{flow:lp}, using
\eqref{prop:J-distance} and \eqref{flow:interval-energy}.
\end{proof}

\begin{proof}[Proof of Theorem~\ref{thm:convergence}]
By Proposition~\ref{flow:intervals} and \cite[Proposition~3.2]{TZ},
$\varphi_j$ and $F_j$ are uniformly bounded on $[j+1,j+2]$.
We follow the proof of \cite[Proposition~5.3]{TZ}, using
\eqref{eq:P-bound} for the common spatial modulus of $P_j$.
As above, the normalization in \cite[(1.4)]{CT} adds a uniformly
bounded function of time on each unit interval. After a waiting time
of $1/4$, \cite[Theorem~4.3]{CT} bounds
$\|\nabla_{\varphi_j}F_j\|_{L^p(\omega_{\varphi_j}^n)}$ for the exponent
in \cite[Lemma~4.6]{CT}. Applying that lemma with a further waiting
time of $1/4$ and using the determinant lower bound, we obtain
\begin{equation}\label{flow:pullback-potentials}
 \|\varphi_j(t)\|_{C^k(\omref)}\le C_k,\qquad
 C^{-1}\omref\le\omega_{\varphi_j(t)}\le C\omref
 \qquad(j+3/2\le t<j+2)
\end{equation}
for every $k$, with constants independent of $j$.

As in \cite[proof of Theorem~1.2]{TZ}, the lower bound for
$\mathcal M$ and \eqref{prop:flow-dissipation} give
$t_j\in[j+3/2,j+2)$ with $\int_M|\partial v(t_j)|_{\omega(t_j)}^2
\,\omega(t_j)^n\to0$. At these times, testing \eqref{eq:flow}
against $R-\underline R$ gives
\begin{equation}\label{flow:small-dissipation}
 \int_M (R-\underline R)^2\,\omega^n
 \le\left(\int_M|\partial R|_\omega^2\,\omega^n\right)^{1/2}
     \left(\int_M|\partial v|_\omega^2\,\omega^n\right)^{1/2}
 \longrightarrow0 ,
\end{equation}
since the first factor is bounded by pullback invariance and
\eqref{flow:pullback-potentials}. Thus a subsequence of $\varphi_j(t_j)$
converges smoothly to $\varphi_*\in\mathcal H_0$ with $\omega_{\varphi_*}$
cscK.

Since $\omega_{\varphi_j(t_j)}^n/\omega_{\varphi_*}^n\to1$ uniformly,
fix $j$ large enough to apply \cite[Theorem~1.2]{CT} with background
$\omega_{\varphi_*}$. By uniqueness and the stability theorem of
Chen and Zheng \cite{CZ} used there, $(\sigma_j^{-1})^*\omega(t_j+t)$
converges smoothly and exponentially to a cscK metric. Pulling back by
this fixed $\sigma_j$ gives the limit $\omega_{\varphi_\infty}$ in
the original coordinates. Elliptic estimates give the same convergence
for potentials modulo constants. The normalization $u\mapsto u-E(u)$
preserves the rate since $|E(u)-E(w)|\le\|u-w\|_{C^0}$. Interpolating
the $C^0$ rate $e^{-\delta_0 t}$ with the $C^{2k+4}$ bounds from smooth
convergence gives the common rate $\delta=\delta_0/2$ in $C^{k+2}$.
\end{proof}

\noindent{\bf Funding} Kai Zheng was partially  supported by NSFC grant No. 12571091.

\medskip
\noindent\textbf{AI Declaration.}
The authors developed the ideas for this paper and prepared the initial draft.
They used ChatGPT to assist with the proof, to check the
mathematical arguments throughout the manuscript, and to review and refine
the English writing. The authors checked ChatGPT's contributions for
accuracy and take full responsibility for the contents of the paper.

\end{document}